\documentclass[11pt,reqno]{amsart}
\usepackage[a4paper,margin=28mm,top=26mm,bottom=28mm]{geometry}
\usepackage[T1]{fontenc}
\usepackage{needspace}
\usepackage{lmodern,amsmath,amssymb,amsthm,mathtools,mathrsfs,booktabs,microtype,xcolor}
\definecolor{link}{RGB}{26,65,108}
\usepackage[colorlinks=true,linkcolor=link,citecolor=link,urlcolor=link]{hyperref}
\hypersetup{pdftitle={N\"orlund operators on weighted Bergman and Dirichlet-type spaces},pdfauthor={Georgios Stylogiannis}}
\newtheorem{mainthm}{Theorem}

\newtheorem{theorem}{Theorem}[section]
\newtheorem{proposition}[theorem]{Proposition}
\newtheorem{lemma}[theorem]{Lemma}
\newtheorem{corollary}[theorem]{Corollary}
\theoremstyle{definition}
\newtheorem{example}[theorem]{Example}
\newtheorem{question}[theorem]{Question}
\newcommand{\D}{\mathbb D}
\newcommand{\T}{\mathbb T}
\newcommand{\Z}{\mathbb Z}
\newcommand{\one}{\mathbf 1}
\newcommand{\ArcTest}{\mathcal C}
\newcommand{\norm}[1]{\left\lVert#1\right\rVert}
\DeclareMathOperator{\dist}{dist}
\newcommand{\N}{N_a}
\newcommand{\A}{A^p_\alpha}
\newcommand{\E}{\mathbb E}
\newcommand{\dd}{\,d}
\newcommand{\dm}{\dd\mu}
\newcommand{\hp}[1]{\norm{#1}_{H^p}}
\newcommand{\ap}[1]{\norm{#1}_{\A}}
\newcommand{\eps}{\varepsilon}
\newcommand{\K}{\mathcal K_{G,\alpha}}
\newcommand{\W}{\mathcal Q}
\newcommand{\B}{\mathcal B}
\newcommand{\op}[1]{\norm{#1}_{\A\to\A}}
\newcommand{\ind}{\mathbf 1}
\newcommand{\R}{\mathbb R}
\newcommand{\Ia}{\mathcal I(a)}
\newcommand{\supp}{\operatorname{supp}}
\newcommand{\low}{b_p}
\newcommand{\high}{B_p}
\newcommand{\dy}{2^{\mathbb N_0}}
\newcommand{\normop}{\|\N\|_{\A\to\A}}
\numberwithin{equation}{section}
\title[N\"orlund operators on Bergman and Dirichlet spaces]{N\"orlund operators on weighted Bergman\\ and Dirichlet-type spaces}
\author{Georgios Stylogiannis}
\date{December 13, 2026}
\begin{document}
\begin{abstract}
We study nonnegative N\"orlund matrices acting on Taylor coefficients.
For $1<p<\infty$ and $\alpha>-1$, every such matrix is bounded on
$A^p_\alpha$ precisely when $\alpha+1>\max\{p/2,p-1\}$. A fixed matrix
is bounded on the entire Bergman scale exactly when its truncated
column sums grow more slowly than every positive power. At $p=2$
a weighted sum of these same quantities determines boundedness on
each space. A test on unions of disks uses the kernel generated by
the first column. Its density powers are sharp. One nested family of
squares suffices at $p=2$. For all $p$ we obtain a test by interval
lengths when the first column is nonincreasing or has a bounded
number of constant pieces per dyadic block.
On the Dirichlet-type spaces with squared monomial norms
$(n+1)^\gamma$, $\gamma>0$, boundedness is equivalent to that of
the Volterra operator whose symbol is the first column. We classify
the possible intervals of boundedness and characterize compactness
on the Hilbert scale.
\end{abstract}
\maketitle
\section{Introduction}

How much can an average of Taylor coefficients change an analytic
function? Arithmetic means give the Ces\`aro operator. Now place half
the mass of every row except the first in column zero. The constant
function $1$ then becomes $(1-z/2)/(1-z)$, with a pole at $1$.
Even averages that preserve the limit of every convergent sequence
can take $1$ outside the ordinary Bergman space.

For N\"orlund averages the first column determines the entire matrix.
Which properties of that column govern boundedness? The answer changes
as we move from area norms through the Hardy norm to norms that measure
smoothness. The case $p=2$ connects these questions. On the Bergman
side we can read boundedness from weighted column sums. On the
Dirichlet side the derivative of the first column gives a Carleson
measure criterion.

\subsection{The N\"orlund matrix and its analytic action}
Let $a=(a_n)_{n\ge0}$ be a sequence with $a_n\ge0$ and $a_0>0$. Put
\[
 A_n=\sum_{m=0}^n a_m\quad(n\ge0),\qquad A_n=0\quad(n<0).
\]
The N\"orlund matrix $N_a=(P_n(k))_{n,k\ge0}$ has entries
\begin{equation}\label{matrixentries}
 P_n(k)=
 \begin{cases}
 a_{n-k}/A_n, & 0\le k\le n,\\
 0, & k>n.
 \end{cases}
\end{equation}
Thus its first rows are
\[
 N_a=
 \begin{pmatrix}
  1          & 0          & 0          & 0          & \cdots\\
  a_1/A_1    & a_0/A_1    & 0          & 0          & \cdots\\
  a_2/A_2    & a_1/A_2    & a_0/A_2    & 0          & \cdots\\
  a_3/A_3    & a_2/A_3    & a_1/A_3    & a_0/A_3    & \cdots\\
  \vdots     & \vdots     & \vdots     & \vdots     & \ddots
 \end{pmatrix}.
\]
Since $A_n\ge a_0>0$, all entries are defined, and each row has sum one. For a sequence $x=(x_k)_{k\ge0}$, its N\"orlund transform is given by
\begin{equation}\label{defN}
 (N_ax)_n=\frac{1}{A_n}\sum_{k=0}^n a_{n-k}x_k.
\end{equation}
Writing $\D=\{z\in\mathbb C:|z|<1\}$, we use the same notation for the operator on analytic functions
\[
 f(z)=\sum_{k\ge0}x_kz^k
 \quad\longmapsto\quad
 (N_af)(z)=\sum_{n\ge0}(N_ax)_nz^n .
\]
For $0<r<1$, put $M_r(f)=\max_{|z|=r}|f(z)|$. Cauchy's estimate and the row-sum identity give
\[
 |(N_ax)_n|\le\max_{0\le k\le n}|x_k|
 \le M_r(f)r^{-n}.
\]
In particular, for $0<\rho<r<1$,
\[
 \max_{|z|\le\rho}|(\N f)(z)|\le \frac{M_r(f)}{1-\rho/r}.
\]
Thus $\N$ is well defined and continuous on the space of analytic
functions with the topology of locally uniform convergence. This
argument imposes no growth restriction on the weights.

Write $c_n=a_n/A_n$ and
\[
 G_a(z)=(\N 1)(z)=\sum_{n\ge0}c_nz^n .
\]
Thus $c_0=1$, and the opening example has $c_n=1/2$ for every $n\ge1$.
In general, $0\le c_n<1$ and $1-c_n=A_{n-1}/A_n$ for $n\ge1$. Hence
\begin{equation}\label{renew}
 P_n(k)=c_{n-k}\prod_{j=n-k+1}^n(1-c_j)\qquad(0\le k\le n).
\end{equation}
Conversely, any sequence satisfying these constraints determines a
N\"orlund matrix. Multiplying the weights by a positive constant
does not change the matrix, so we may recover them from
\begin{equation}\label{hi:rec}
 A_0=a_0=1,\qquad A_n=A_{n-1}/(1-c_n),\qquad a_n=c_n A_n\quad(n\ge1).
\end{equation}
Write $A_\infty=\lim_{n\to\infty}A_n$. Taking logarithms in
\eqref{hi:rec} shows that $A_\infty=\infty$ exactly when
$\sum_{n\ge1}c_n=\infty$. Indeed $t\le-\log(1-t)$ for every
$0\le t<1$. If the series converges then $c_n\le1/2$ eventually,
and on this smaller interval $-\log(1-t)\le2t$.

For $a_n=1$ the entries in row $n$ are $1/(n+1)$ for $0\le k\le n$. This gives the classical Ces\`aro operator
\[
 (N_af)(z)=\frac{1}{z}\int_0^z\frac{f(u)}{1-u}\,du\quad(z\ne0),
 \qquad (N_af)(0)=f(0),
\]
as follows by integrating the Taylor series of $f(u)/(1-u)$.
Taking $a_0=1$ and $a_n=0$ for $n\ge1$ gives the identity.

\subsection{From summability to operators}
In the original question $x_k$ was the $k$th partial sum of a series.
Hardy traces the general definition of these means to a 1902
publication of Voronoi \cite[Chapter~IV, \S4.1 and notes]{DivergentSeries}.
They bear the name of N\"orlund, who studied them in his 1920
paper on permutable functions \cite{Norlund}.
Applications to Fourier series include the work of Hille and Tamarkin
in 1932 and of Sahney in 1963 \cite{HilleTamarkin,Sahney}.

The classical regularity criterion for nonnegative weights has a
particularly simple form \cite[Theorem~16]{DivergentSeries}. The means
preserve ordinary limits exactly when $c_n\to0$. Necessity follows by
applying the matrix to $(1,0,0,\ldots)$. For sufficiency, each fixed
column tends to zero by \eqref{renew}, and the row sums are one.
Subtract the limit from each term of the sequence and split the
difference into a finite initial segment and a uniformly small tail.

This observation gives a useful warning. Take
$c_n=(\log(n+2))^{-1/2}$ for $n\ge1$ and define $a$ by \eqref{hi:rec}.
The method is regular, yet
\[
   \int_\D |G_a|^2\,dA=\sum_{n\ge0}\frac{c_n^2}{n+1}=\infty,
\]
where $dA$ is area divided by $\pi$. Conversely, the nonregular
choice $a_n=2^n$ will give a compact operator on every $A^2_\alpha$
with $\alpha>0$.

The order of the weights matters for norm estimates. Reversing the
first $n+1$ entries of a N\"orlund row gives the weighted mean row
$(a_0,\dots,a_n)/A_n$. For classical inequalities concerning weighted
means see Bennett \cite{Bennett}. For N\"orlund matrices on sequence
spaces, Borwein and Cass proved that
$\sup_{n\ge1}nc_n<\infty$ suffices for boundedness on $\ell^p$,
$1<p<\infty$ \cite[Theorem~2]{BC}. Cass and Kratz obtained a converse
for weights eventually given by a positive logarithmico-exponential
function \cite{CK}. Borwein showed that the condition is necessary if
$\lim nc_n$ exists in $[0,\infty]$ and exhibited bounded examples with
$\sup nc_n=\infty$ \cite[Theorem~1 and \S4]{Borwein}.
For nonincreasing weights, Johnson, Mohapatra and Ross
\cite{JMR} obtained the bound $p/(p-1)$ for the operator norm.
Borwein \cite[\S4]{Borwein98} recovered this estimate as part of
a more general result on triangular matrices. Weighted sequence
estimates appear in \cite[Corollary~4.4]{LF}.
Sinnamon used N\"orlund inequalities in the study of weighted Hardy
spaces and Laplace representations \cite{Sinnamon}.

On analytic function spaces the classical Ces\`aro matrix has been
studied in considerable detail. Siskakis investigated its Bergman
norm \cite{SiskakisBergman}, and Galanopoulos proved its boundedness
on the Dirichlet-type spaces strictly between $H^2$ and the classical
Dirichlet space \cite{GalanopoulosCesaro}. For general nonnegative
N\"orlund matrices the Hardy-space theorem of \cite{Hardy} gives a
single test independent of $p$. Passing to area norms changes the
question. Even on the unweighted disk, every matrix works for $1<p<2$,
whereas some fail at $p=2$.

There is a second change that is harder to detect from the matrix
alone. In a Hilbert space, positivity of the entries allows us to
compare Taylor coefficients one at a time. For other exponents, the
relative positions of the coefficients influence the integral of the
modulus. We will exhibit matrices with the same order of growth of
their truncated column sums but different ranges of boundedness for
$1<p<2$. The geometric test below retains information about position
through the analytic kernel of the matrix.

\subsection{Spaces and conventions}
Let $dm$ be normalized arc length on $\T=\partial\D$. We use
$\zeta=e^{2\pi i\theta}$, $\theta\in\R/\Z$, for arcs and
$\zeta=e^{it}$, $-\pi\le t\le\pi$, for trigonometric estimates.
Thus $dm=d\theta=dt/(2\pi)$.
For $1<p<\infty$ the Hardy and weighted Bergman spaces consist of
the analytic functions with the respective finite norms
\[
 \norm f_{H^p}^p=\sup_{0<r<1}\int_\T |f(r\zeta)|^p\dd m(\zeta),
 \qquad
 \ap f^p=\int_\D |f(z)|^p\dd\mu(z),
\]
where $\dd\mu(z)=\dd\mu_\alpha(z)=(\alpha+1)(1-|z|^2)^\alpha\dd A(z)$.
This is a probability measure. We suppress the index $\alpha$ when it
is fixed.
For $\alpha=0$ we write $A^p=A^p_0$.
Throughout the paper $\alpha>-1$. We use $\sigma=\alpha+1$,
$\beta=\alpha+2$ and $p'=p/(p-1)$. The number $\sigma$ describes
radial mass and $\beta$ describes the mass of a square at the boundary.
Indeed $\mu\{|z|\ge r\}=(1-r^2)^\sigma$.
Integral means increase with $r$, so $H^p$ embeds contractively
in $\A$. Both spaces are Banach spaces with dense polynomials and
continuous point evaluations \cite{Duren,HKZ}. For $\A$ the evaluation
bound follows by taking a disk of radius $(1-|z|)/2$ around $z$,
\begin{equation}\label{point}
 |f(z)|\lesssim_{p,\alpha}(1-|z|)^{-\beta/p}\ap f.
\end{equation}
This also proves completeness by local uniform convergence. For density,
approximate $f$ first by $f(r\,\cdot)$ as $r\uparrow1$ using dominated
convergence of the radial means of the difference, then by Taylor
polynomials. The same local argument makes every Taylor coefficient a
continuous functional.

For $\gamma\in\mathbb R$ let $D_\gamma$ be the Hilbert space of analytic functions $f(z)=\sum_{k\ge0}x_kz^k$ on $\D$ with
\[
 \|f\|_\gamma^2=\sum_{k\ge0}(k+1)^\gamma|x_k|^2<\infty .
\]
Identifying $f$ with its Taylor coefficients gives an isometry of
$D_\gamma$ onto $\ell^2((k+1)^\gamma)$. We write $\|x\|_\gamma$ for
the corresponding sequence norm and $\|N_a\|_\gamma$ for the operator
norm on $D_\gamma$, allowing the value $+\infty$. The reproducing
kernel at $w\in\D$ in this norm is
\[
 K_{\gamma,w}(z)=\sum_{k\ge0}(k+1)^{-\gamma}\overline w^{\,k}z^k.
\]

In the area norm, polar integration and the beta integral give
\begin{equation}\label{mom}
 \|z^k\|_{A^2_\alpha}^2
   =\sigma\int_0^1t^k(1-t)^{\sigma-1}\dd t
   =\frac{k!}{(\beta)_k}\asymp_\alpha(k+1)^{-\sigma},
\end{equation}
where $(\beta)_k$ is the rising factorial. The comparison follows
from the gamma ratio asymptotics \cite[\S5.11(iii)]{DLMF}.
Thus $A^2_\alpha=D_{-\sigma}$ with equivalent norms, and $A^2=D_{-1}$
and $H^2=D_0$ isometrically. In the range $0<\gamma\le1$,
\begin{equation}\label{derivative}
 \|f\|_\gamma^2\asymp_\gamma |f(0)|^2+
 \int_\D |f'(z)|^2(1-|z|^2)^{1-\gamma}\dd A(z).
\end{equation}
Indeed, for $z^n$ with $n\ge1$ the integral is
$n^2\int_0^1 t^{n-1}(1-t)^{1-\gamma}\dd t\asymp_\gamma n^\gamma$,
and different powers are orthogonal. At $\gamma=1$ this gives the
classical Dirichlet space \cite[Chapter~1]{DirichletPrimer}.

We write $X\lesssim Y$ if $X\le C Y$ with a constant independent of
the varying indices and test functions, and $X\asymp Y$ for comparison
in both directions. Constants may depend on the fixed space parameters.
We allow infinite values in norm characterizations. A uniform estimate
on polynomials suffices throughout, since the Taylor coefficients of
the extension agree with \eqref{defN}. For the classical convolution
and Fourier inequalities used below we refer to \cite{Grafakos}.

\subsection{Which spaces, and which matrices?}
Our starting point is the Hardy-space result of
\cite[Theorems~1.1 and~2.1]{Hardy}. With $p_J(z)=\sum_{k=0}^{J-1}z^k$,
the $n$th coefficient of $\N p_J$ is $1-A_{n-J}/A_n$. The condition
\begin{equation}\label{tau}
 \sup_{J\ge1}\frac{1}{J}\sum_{n\ge0}
       \left(1-\frac{A_{n-J}}{A_n}\right)^2<\infty
\end{equation}
characterizes boundedness on any one, hence every, $H^p$ with
$1<p<\infty$. The first two results describe what replaces this
exponent independence for area norms. Put
\[
  \high=\max\{p/2,p-1\}.
\]
\begin{mainthm}\label{th:automatic}
Every nonnegative N\"orlund matrix acts boundedly on $\A$ if and only if
\begin{equation}\label{automatic}
                 \alpha+1>\high.
\end{equation}
In this open region the norms are bounded in terms of $p$ and $\alpha$
alone. One sequence works as a counterexample for every pair with
$\alpha+1\le\high$.
\end{mainthm}
The second question fixes the sequence and allows all spaces. For positive
integers $K,R$ define
\begin{equation}\label{S}
 S_a(K,R)=\sum_{m=0}^{RK-1}\frac{a_m}{A_{m+K-1}},
 \qquad S_a(R)=\sup_{K\ge1} S_a(K,R).
\end{equation}
Thus $S_a(K,R)$ sums column $K-1$ over its first $RK$ potentially
nonzero entries, in rows $K-1\le n<(R+1)K-1$. Each group of $K$
successive terms contributes at most one, since its denominators
are at least the partial sum at the end of the group. Taking $K=1$
for the lower bound gives $1\le S_a(R)\le R$.
\begin{mainthm}\label{th:simultaneous}
The following are equivalent, with bounds allowed to depend on the space.
\begin{enumerate}
\item[(i)] $\N$ is bounded on $\A$ for every $1<p<\infty$ and $\alpha>-1$.
\item[(ii)] For some fixed $p\in(1,\infty)$ it is bounded for all $\alpha>-1$.
\item[(iii)] For some fixed $\alpha>-1$ it is bounded for all $1<p<\infty$.
\item[(iv)] For every $\varepsilon>0$ there is $C_\varepsilon<\infty$ such that
$S_a(R)\le C_\varepsilon R^\varepsilon$ for every integer $R\ge1$.
\end{enumerate}
\end{mainthm}

Theorem~\ref{th:simultaneous} allows the norm to grow as the weight
approaches the Hardy limit. In fact, for each fixed $p$,
\begin{equation}\label{limitintro}
  \sup_{\alpha>-1}\op{\N}
  =\lim_{\alpha\downarrow-1}\op{\N}=\norm{\N}_{H^p\to H^p}.
\end{equation}
Thus a \emph{uniform} bound in the weight is exactly the Hardy
condition. Section~\ref{sec:scale} proves these assertions and gives
a lacunary example separating the two requirements.

\subsection{A geometric test for a fixed pair}
Truncated column sums do not record how the different columns add
on the disk. For a fixed space we retain this information by applying
the matrix to the weighted Bergman kernel. We first give the general
testing principle behind this construction.

Fix $1<p<\infty$ and $\alpha>-1$. Throughout the test, $\mu$ is the
normalized weighted area measure on the disk,
\[
  \dd\mu(w)=\dd\mu_\alpha(w)
    =(\alpha+1)(1-|w|^2)^\alpha\,\frac{\dd x\dd y}{\pi},
  \qquad w=x+iy.
\]
Write $k_w^\alpha(u)=(1-\bar w u)^{-\beta}$, where $\beta=\alpha+2$.
For a continuous linear map $T:\mathcal H(\D)\to\mathcal H(\D)$,
with the topology of locally uniform convergence, set
\begin{equation}\label{generalK}
 K_T(z,w)=(T k_w^\alpha)(z),\qquad
 \mathfrak m_T(E)(z)=\int_E K_T(z,w)\dd\mu(w).
\end{equation}
Equivalently, $\mathfrak m_T(E)=T(P_\alpha\ind_E)$, where $P_\alpha$
is the Bergman projection for $\mu_\alpha$ (see \eqref{repr}).
The measure $\mu_\alpha$ is fixed by the space. The dependence on
the operator is entirely in $K_T$.

For $z$ in a compact subdisk, continuity of $T$ bounds $|K_T(z,w)|$
by a constant times $\sup_{|u|\le r}|k_w^\alpha(u)|$ for some $r<1$.
This is bounded uniformly in $w$. Thus $\mathfrak m_T(E)$ is defined
for every measurable $E\subseteq\D$, even before we know whether
$T$ is bounded on $\A$.

A natural first test would require
$\ap{\mathfrak m_T(E)}^p\lesssim\mu(E)$.
To see the refinement that gives an equivalence, subdivide $\T$
into dyadic arcs, including the full circle. For each such $I$ write
$S_I=\{r\zeta:\zeta\in I,\ 1-|I|\le r<1\}$, with normalized length $|I|$.
For $1<q<\infty$ put
\begin{equation}\label{B}
 \B_q(E)=\sum_I \mu(S_I)
       \left(\frac{\mu(E\cap S_I)}{\mu(S_I)}\right)^q .
\end{equation}

\begin{mainthm}[A set formulation of atomic testing]\label{geometric}
Let $T$ be a continuous linear map on $\mathcal H(\D)$. For every
$1<p<\infty$ and $\alpha>-1$,
\begin{equation}\label{one}
 \op{T}^p\asymp_{p,\alpha}
    \sup_E\frac{\ap{\mathfrak m_T(E)}^p}{\B_p(E)} .
\end{equation}
Equivalently,
\begin{equation}\label{two}
 \op{T}\asymp_{p,\alpha}
  \sup_{E,F}\frac{\left|\int_F \mathfrak m_T(E)(z)\dd\mu(z)\right|}
  {\B_p(E)^{1/p}\B_{p'}(F)^{1/p'}} .
\end{equation}
Take the suprema over relatively compact measurable sets of positive
measure. In either formula it suffices to use finite unions of disks,
each compactly contained in the interior of a region
$Q_I=\{z\in S_I:1-|z|>|I|/2\}$, with at most one disk per region.
\end{mainthm}

This is a way of writing an atomic estimate using sets. A disk inside
$Q_I$ can occupy any sufficiently small fraction of that region.
Shrinking several disks in prescribed proportions recovers arbitrary
positive coefficients in a finite sum of kernels. We explain the
relation to classical atomic decomposition in
Section~\ref{sec:geometry}.

\subsection{The test in terms of the first column}
Given $G=G_a$, form the following functions using only $G$.
Here $*$ denotes the Hadamard product, which multiplies Taylor
coefficients of equal degree.
\[
 V_0=G,\qquad V_{k+1}=zV_k-G*(zV_k).
\]
Equation \eqref{renew} shows by induction that $V_k=\N(z^k)$.
Consequently
\begin{equation}\label{K}
 K(z,w):=K_{N_a}(z,w)=\K(z,\bar w)
 =\sum_{k\ge0}\frac{(\beta)_k}{k!}V_k(z)\bar w^k .
\end{equation}
The coefficients in \eqref{K} are nonnegative as a series in $z$ and
$\bar w$. For $|w|\le1$ the sum of the absolute contributions to
degree $n$ in $z$ is at most $C_\alpha(n+1)^\sigma$ by \eqref{mom}
and the row sums. Write $\mathfrak m_G=\mathfrak m_{N_a}$.

\begin{corollary}[A test using $G_a$]\label{Gtest}
Fix $1<p<\infty$ and $\alpha>-1$. Then $N_a$ is bounded on $\A$
if and only if there is a constant $C$ such that
\begin{equation}\label{Gcondition}
 \int_\D\left|\int_E\K(z,\bar w)\dd\mu_\alpha(w)\right|^p
             \dd\mu_\alpha(z)
  \le C\sum_I\frac{\mu_\alpha(E\cap S_I)^p}{\mu_\alpha(S_I)^{p-1}}
\end{equation}
for every finite union $E$ of disks as in Theorem~\ref{geometric}.
The least $C$ is comparable to $\normop^p$, with constants depending
only on $p$ and $\alpha$.
\end{corollary}
\begin{proof}
Substitute \eqref{K} into \eqref{one} and expand \eqref{B}.
\end{proof}

How far can one reduce the family of sets? At $p=2$ one nested
sequence of squares with a common vertex at $1$ suffices for every matrix.
For general $p$ these squares still detect long intervals on which
the coefficients of $G_a$ have comparable size. Section~\ref{sec:levels}
turns this observation into a numerical criterion for a class that
allows repeated jumps. The appendix proves the same reduction for
nonincreasing coefficients.

For unrestricted sequences the small fractions in \eqref{Gcondition}
matter. When $p\ne2$ and $\sigma\le\high$, Theorem~\ref{sharp} gives
an unbounded N\"orlund matrix satisfying the weighted area estimate
for \emph{all} measurable sets, together with the corresponding
estimate for the adjoint kernel. Even replacing the density power
$t^p$ by $t^p\log(e/t)$ can destroy sufficiency.

\subsection{The Hilbert scale}
On crossing $\gamma=0$, a different feature of the first column
becomes decisive. The following table summarizes the criteria.
Here $\Phi_\gamma$ is the column sum in \eqref{phi} and
$T_G f(z)=\int_0^z f(u)G'(u)\dd u$.
\begin{center}
\begin{tabular}{@{}ll@{}}
\toprule
Exponent & Necessary and sufficient condition on $D_\gamma$\\
\midrule
$\gamma<-1$ & No further condition\\
$-1\le\gamma<0$ & $\Phi_\gamma(a)<\infty$\\
$\gamma=0$ & The Hardy test \eqref{tau}\\
$0<\gamma\le1$ & $T_{G_a}$ is bounded on $D_\gamma$\\
$\gamma>1$ & $G_a\in D_\gamma$\\
\bottomrule
\end{tabular}
\end{center}
Theorem~\ref{berg} recovers a linear column sum from quadratic
tests for $\gamma<0$. Its expression in terms of $S_a(K,R)$ links
the full-scale criterion of Theorem~\ref{th:simultaneous} to the
geometry of Theorem~\ref{geometric}. For $\gamma>0$,
Theorem~\ref{dir} and Proposition~\ref{large} identify the Volterra
condition and show that boundedness forces $A_{2n}=O(A_n)$.
The estimates in Theorem~\ref{dir} are independent of the doubling
constant. Theorem~\ref{hi:intervals} determines exactly which intervals
can occur as the set of boundedness exponents $\gamma$, including
whether the right endpoint belongs to the interval. The appendix gives
an explicit level-set test when the normalized coefficients $c_n$
are nonincreasing. In particular, on $A^p_{p-2}$ one need only record
the first and last indices where $c_n$ lies in each dyadic interval.

Section~\ref{sec:scale} establishes the two assertions about the
whole Bergman scale. Sections~\ref{sberg} and~\ref{sdir} follow the
Hilbert scale through the Hardy exponent. We return to a fixed
Bergman space in Section~\ref{sec:geometry}, where we prove the
geometric criterion and its compactness analogue. The constructions in
Section~\ref{sec:sharp} explain the sharpness of the density powers.
Section~\ref{examples} concludes with examples and a question about
reproducing kernels on Dirichlet-type spaces.

\section{The full weighted Bergman scale}\label{sec:scale}

The two exponents in Theorem~\ref{th:automatic} have different origins.
A polynomial with $K$ consecutive coefficients equal to one has
$H^p$ norm of order $K^{1-1/p}$. A suitable choice of signs gives
order $K^{1/2}$. The first task is to bound the effect of an arbitrary
row distribution by the larger of these two orders.

\subsection{Blocks and finite sections}
Throughout, a dyadic integer is a member of $\dy=\{1,2,4,\dots\}$.
Write $\Delta_K$ for the projection onto $I(K)=[K,2K)$ if $K\ge2$,
and $I(1)=[0,2)$, with integer degrees understood. Put $S_L f=\sum_{k<L}
\widehat f(k)z^k$ for every positive integer $L$. Projections onto any
interval of degrees are uniformly bounded on $H^p$ by the M.~Riesz
theorem \cite{Duren,Zygmund}, by taking differences of modulated half-line
projections. Radial integration gives the same conclusion on $\A$.
Consequently a multiplier on an interval is bounded, up to a constant
depending on $p$, by the sum of its supremum and total variation.
Indeed, writing its coefficients as successive differences expresses it
as a sum of initial interval projections.

We will use the estimates
\begin{equation}\label{dirnorm}
 \hp{p_L}\asymp_p L^{1-1/p},
 \qquad
 |p_L(e^{it})|\lesssim\min(L,1/|t|)\quad(0<|t|\le\pi).
\end{equation}
The geometric sum formula gives the pointwise estimate and hence the
upper norm estimate. On $|t|\le1/(2L)$ every summand has real part at
least $\cos(1/2)$, giving the lower estimate.

The following dyadic description belongs to the classical theory of
integral means and mixed norms developed by Mateljevi\'c and
Pavlovi\'c \cite{MP,Pavlovic}. We include a proof for completeness
and record the consequence for overlapping frequency intervals.

\begin{lemma}\label{lem:block}
For every analytic $f$, with infinite values allowed,
\begin{equation}\label{blocks}
 \ap f^p\asymp_{p,\alpha}\sum_{K\in\dy}K^{-\sigma}
                \hp{\Delta_K f}^p .
\end{equation}
\end{lemma}
\begin{proof}
Put $f_r(z)=f(rz)$. The annulus $1/(4K)\le 1-r\le1/(2K)$ has
weighted area comparable to $K^{-\sigma}$. On it, the multiplier
$r^{-k}$ on $I(K)$ has bounded size and variation. The M. Riesz theorem
on Fourier projections and summation by parts therefore give
$\norm{\Delta_K f}_{H^p}\lesssim_p\norm{f_r}_{H^p}$. Integrate over these
disjoint annuli.

For the other direction, on $1/(2L)\le 1-r\le1/L$ factor out
$z^{K-1}$ to obtain
$\norm{(\Delta_Kf)_r}_{H^p}\lesssim e^{-K/(4L)}\norm{\Delta_K f}_{H^p}$,
also for $K=1$ after adjusting the constant. These annuli cover the disk
and have weighted areas comparable to $L^{-\sigma}$. Sum over $K$,
multiply by $L^{-\sigma/p}$ and apply Young's inequality on the dyadic
indices. The convolution kernel $2^{h\sigma/p}e^{-2^h/4}$ is summable
over $h\in\mathbb Z$. This argument also bounds the norm of
$\sum_K g_K$ by $C(\sum_K K^{-\sigma}\hp{g_K}^p)^{1/p}$ if the
spectrum of $g_K$ is contained in $[K,4K)$.
\end{proof}

There is a useful finite-dimensional consequence. For $K\in\dy$ write
$l_K=|I(K)|$ and let $L_J$ be the leading $2^{J+1}\times 2^{J+1}$
section of $\N$. Define an invertible block Fourier transform by
\begin{equation}\label{fft}
 (U_Jx)_{K,l}=K^{-\sigma/p}l_K^{-1/p}
   \sum_{k\in I(K)}x_k e^{2\pi i lk/l_K},
 \qquad K\le2^J,\quad 0\le l<l_K .
\end{equation}
Each block uses all residues modulo $l_K$ once. Removing its initial
monomial and applying the Marcinkiewicz--Zygmund inequalities
\cite[Vol.~II, Ch.~X, Theorem~7.5]{Zygmund} (see also \cite{MZ})
shows that the $\ell^p$ norm of $U_Jx$
is comparable to the Bergman norm of the polynomial with coefficients
$x$, uniformly in $J$, by \eqref{blocks}.

\begin{corollary}\label{th:matrix}
For each fixed pair $(p,\alpha)$,
\[
  \normop\asymp_{p,\alpha}\sup_{J\ge0}
       \norm{U_JL_JU_J^{-1}}_{\ell^p\to\ell^p}.
\]
\end{corollary}
\begin{proof}
Boundedness controls all leading sections by the interval projection
bound. Conversely, triangularity gives $S_L\N f=S_L\N(S_L f)$
for $L=2^{J+1}$. Thus a uniform bound
controls the partial sums on the right of \eqref{blocks} for $\N f$.
Let $J$ tend to infinity.
\end{proof}

\subsection{Combining groups of shifts}
We next use the form of the N\"orlund entries. The key is to group the
shifts $m=n-k$ into intervals of length $K$ when $f$ is supported
in frequency on $I(K)$. We first give
the elementary estimate used to put these groups together.

\begin{lemma}\label{lem:synthesis}
Let $s=\min\{2,p'\}$. If $K\ge1$ and the analytic polynomials $g_j$ have
degree at most $3K$, then for a finite set of distinct nonnegative
integers $j$,
\begin{equation}\label{synthesis}
 \left\|\sum_j z^{jK}g_j\right\|_{H^p}
 \lesssim_p
 \left\|\left(\sum_j |g_j|^s\right)^{1/s}\right\|_{L^p(\T)}.
\end{equation}
\end{lemma}
\begin{proof}
Write $G(t)=(g_j(e^{it}))_j$ and equip this vector with the $\ell^s$
norm. The angular derivative satisfies
\[
  \norm{G^{(h)}}_{L^p(\ell^s)}
    \le (C K)^h\norm{G}_{L^p(\ell^s)} .
\]
For clarity, the first derivative estimate follows by convolution with
a smooth Fourier cutoff equal to one on $[-3K,3K]$. If
$\eta\in C_c^\infty(\mathbb R)$ equals one on $[-3,3]$, the derivative
kernel $\sum_n in\eta(n/K)e^{int}$ is bounded by
$C K^2(1+K|t|)^{-2}$ for $|t|\le\pi$. This follows from the trivial
bound and two summations by parts, since the absolute second differences
of $n\eta(n/K)$ sum to $O(1)$. Its $L^1$ norm is $O(K)$, and iteration
gives the derivative bound.

Translate $t$ to $t+u/K$ and average in $u\in[-\pi,\pi]$ with normalized
measure. The $L^p$ norm in $(t,u)$ is unchanged. Taylor expansion gives
\[
 \sum_{h\ge0}\frac{u^h}{K^h h!}\sum_j
                 e^{ijKt}e^{iju}G_j^{(h)}(t).
\]
For fixed $t$, the $L^p$ norm in $u$ of the inner sum is bounded by
$\norm{G^{(h)}(t)}_{\ell^s}$ by Parseval when $p\le2$, and by
Hausdorff--Young when $p\ge2$. Take the $L^p$ norm in $t$, use the
derivative estimate, and sum $\sum_{h\ge0}(C\pi)^h/h!$.
\end{proof}

\begin{proposition}\label{prop:upper}
For $K,N\in\dy$, $K\le N$, and $\supp\widehat f\subset I(K)$,
\begin{equation}\label{key}
  \norm{\Delta_N\N f}_{H^p}
  \lesssim_p S_a(K,2N/K)^{\high/p}\norm{f}_{H^p}.
\end{equation}
In particular a sufficient condition for boundedness on $\A$ is
\begin{equation}\label{scalar_suff}
 \sum_{h\ge0} 2^{-h\sigma/p} S_a(2^{h+1})^{\high/p}<\infty .
\end{equation}
\end{proposition}
\begin{proof}
Write $R=2N/K$. Only $m<2N$ can contribute to $\Delta_N\N f$. Set
\[
 d_m=\frac{a_m}{A_{m+K-1}},\quad
 F_m(z)=\sum_{k\in I(K)}\frac{A_{m+K-1}}{A_{m+k}}\widehat f(k)z^k,
 \qquad J_j=[jK,(j+1)K)\cap\mathbb Z .
\]
With $w_j=\sum_{m\in J_j}d_m$ and
$g_j(z)=\sum_{m\in J_j} d_m z^{m-jK} F_m(z)$, we have
\[
 \Delta_N\N f=\Delta_N\left(\sum_{j=0}^{R-1}z^{jK}g_j\right),\quad
 \deg g_j\le 3K,\quad 0\le w_j\le1,\quad
 \sum_{j=0}^{R-1}w_j=S_a(K,R).
\]
The multipliers defining $F_m$ are nonincreasing and at most one, so summation by parts
expresses each $F_m$ as a convex combination of zero and the initial projections
$S_{t+1}f$ with $t\in I(K)$. In particular
$\norm{g_j}_{H^p}\lesssim_p w_j\norm{f}_{H^p}$.

For $p\ge2$ we have $s=p'\le p$. Minkowski's inequality bounds the right
side of \eqref{synthesis} by
$\big(\sum_j\norm{g_j}_{H^p}^{s}\big)^{1/s}\lesssim_p
\norm{w}_{\ell^s}\norm f_{H^p}$. For $1<p<2$ we use $s=2$ and the
vector estimate
\begin{equation}\label{vec}
 \left\|\left(\sum_j w_j^2|S_{t_j+1} f|^2\right)^{1/2}\right\|_p
 \lesssim_p \norm{w}_{\ell^2}\norm{f}_{H^p}
\end{equation}
for arbitrary $t_j$. Indeed, apply the nonpositive Fourier projection
componentwise to $(w_j z^{-t_j}f)_j$ and undo the modulations.
To see that this projection is bounded on $L^p(\ell^2)$, multiply the
components by independent standard complex Gaussians and add. For any
scalars $u_j$, the resulting sum has the law of one such Gaussian
times $(\sum|u_j|^2)^{1/2}$. Apply the scalar projection bound before
taking the expected $p$th power and use Fubini.
For $w_j>0$, $g_j/w_j$ is a convex combination of
zero and $z^{m-jK}S_{t+1}f$. Take the product of these probability distributions
over $j$ and average \eqref{vec} using Minkowski in $L^p(\ell^2)$.
The individual modulations have modulus one, and zero weights can be
omitted. This bounds the right side of \eqref{synthesis} by
$C_p\norm{w}_{\ell^2}\norm{f}_{H^p}$.

In both cases $\norm{w}_{\ell^s}\le S_a(K,R)^{1/s}$ and
$1/s=\high/p$. The uniform bound for $\Delta_N$ proves \eqref{key}.
By triangularity, only $K\le N$ enter the $N$th block. Multiply by
$N^{-\sigma/p}$, sum the contributions using \eqref{key}, and apply
Young's inequality to the sequence $K^{-\sigma/p}\norm{\Delta_K f}_{H^p}$.
The kernel has sum \eqref{scalar_suff}, so \eqref{blocks} finishes the proof.
\end{proof}

\begin{corollary}\label{cor:suff}
If $S_a(R)\lesssim R^\delta$ with $0\le\delta\le1$, then $\N$ is bounded
whenever $\sigma>\high\delta$. In particular, $S_a(R)\le R$ gives
the sufficiency in Theorem~\ref{th:automatic}. Condition (iv) of
Theorem~\ref{th:simultaneous} gives (i).
\end{corollary}
\begin{proof}
In \eqref{scalar_suff} the terms are bounded by a constant times
$2^{-h(\sigma-\high\delta)/p}$.
\end{proof}

\subsection{Why the threshold is strict}
\begin{proof}[Completion of the proof of Theorem~\ref{th:automatic}]
We prescribe one sequence of first-column coefficients by \eqref{hi:rec}.
Use the Rudin--Shapiro recursion \cite{Rudin}
\[
 R_0=Y_0=1,\quad R_{h+1}=R_h+z^{2^h}Y_h,\quad
 Y_{h+1}=R_h-z^{2^h}Y_h .
\]
For $N=2^h$, $R_h$ has $N$ coefficients in $\{-1,1\}$, and on $\T$
one has $|R_h|^2+|Y_h|^2=2N$ by induction. On $[N,2N)$ set
\[
  c_{N+k}=\frac12+\frac14\widehat R_h(k),\qquad 0\le k<N .
\]
Write $G=\N 1$ and let $Q_N$ project onto $[N,2N)$. Then
\[
   Q_NG=z^N\left(\tfrac12p_N+\tfrac14 R_h\right).
\]
For $1<p<2$, $\norm{R_h}_{H^2}^2=N$ and
$\norm{R_h}_\infty\le\sqrt{2N}$ imply
$\norm{R_h}_{H^p}\gtrsim_p\sqrt N$ by integrating
$|R_h|^2\le(2N)^{1-p/2}|R_h|^p$. Meanwhile
$\norm{p_N}_{H^p}\lesssim_p N^{1-1/p}=o(\sqrt N)$.
Consequently $\norm{Q_NG}_{H^p}\gtrsim_p\sqrt N$ for all sufficiently
large $N$. For $p\ge2$, all coefficients in this block are at least
$1/4$. For $|t|\le1/(4N)$ the real part of $e^{-iNt} Q_NG(e^{it})$
is bounded below by a constant times $N$. Thus
$\norm{Q_NG}_{H^p}\gtrsim_p N^{1-1/p}$.

Each $[N,2N)$ meets just the corresponding block $I(N)$ for $N\ge2$.
Uniform interval projections and \eqref{blocks} therefore give
\[
 \norm{G}_{\A}^p\gtrsim_{p,\sigma}
    \sum_{N\in\dy}N^{-\sigma}\norm{Q_NG}_{H^p}^p
    \gtrsim_{p,\sigma}\sum_{\substack{N\in\dy\\N\text{ large}}}
       N^{\high-\sigma}.
\]
This diverges also at $\sigma=\high$, so $\N 1\notin\A$ throughout the
claimed range. Corollary~\ref{cor:suff} proves the other direction.
\end{proof}

Corollary~\ref{th:matrix} requires a uniform bound as $J$ increases.
Each individual matrix in the test uses only $c_0,\dots,c_{2^{J+1}-1}$
by \eqref{renew}. If $\sigma\le\high$, no finite initial segment
can decide boundedness. Indeed, completing it by zeros makes
$S_a(R)$ bounded independently of $R$, so Corollary~\ref{cor:suff}
applies. Completing it by the coefficients just constructed gives
an unbounded operator, since a polynomial change in $G_a$ leaves
the divergent tail of the block sum unchanged.

\subsection{Recovering column growth}
Put $\low=\min\{p/2,p-1\}$. The difference between $\low$ and $\high$
will disappear when $p=2$.
The reverse implication in Theorem~\ref{th:simultaneous} follows from two
estimates. Large $p$ detects the total column mass near a boundary point.
At a fixed $p$ we instead count intervals on which the partial sums grow
by a definite factor.

\begin{proposition}\label{prop:necessary}
If $\N$ is bounded on $\A$, then, uniformly for integers $R\ge1$,
\begin{equation}\label{necessary}
 S_a(R)\lesssim_{p,\sigma,\norm{\N}}
       \min\left\{ R,\ R^{(\sigma+1)/p},\ R^{\sigma/\low}\right\}.
\end{equation}
\end{proposition}
\begin{proof}
When $\sigma<p-1$, \eqref{blocks} and \eqref{dirnorm} give
\begin{equation}\label{Dirichlet}
   \norm{p_L}_{\A}\lesssim_{p,\sigma} L^{1-1/p-\sigma/p}.
\end{equation}
Indeed, sum the geometric series of $K^{p-1-\sigma}$ over dyadic $K\le L$.
For any analytic $F$ and $0<r<1$, monotonicity of integral means gives
\begin{equation}\label{radial}
   \norm{F_r}_{H^p}\le (1-r^2)^{-\sigma/p}\norm{F}_{\A}.
\end{equation}

\smallskip\noindent
\textit{The estimate at one point.}
Only $\sigma<p-1$ needs proof for the second bound in \eqref{necessary}.
Fix $K,R$ and set $X=RK$, $r=e^{-1/X}$. The first $X$ shifts applied to
$p_K$ give
\[
 (\N p_K)(r)\ge \sum_{m<X}\sum_{k<K}\frac{a_m r^{m+k}}{A_{m+k}}
              \ge e^{-2} K S_a(K,R).
\]
For analytic $F$, subharmonicity on the disk of center $r$ and radius
$(1-r)/2$ gives $|F(r)|\lesssim_{p,\sigma}X^{(\sigma+1)/p}\norm F_{\A}$.
Use this with $F=\N p_K$ and apply \eqref{Dirichlet}. The power of $K$
cancels, yielding $S_a(K,R)\lesssim R^{(\sigma+1)/p}$.

\smallskip\noindent
\textit{Counting intervals of increase.}
It remains to prove the last bound when $0<\sigma<\low$, which also
ensures \eqref{Dirichlet}. Give $m\in[0,X)$ mass $a_m/A_{m+K-1}$.
Starting at zero, take the shortest consecutive interval of length at
least $K$ and mass at least one, then repeat from the next index until
no such interval remains. The unused final segment has mass at most
one, including when its length is smaller than $K$. Every selected
interval has mass at most two, by minimality and the bound of one for
$K$ consecutive terms. Moreover, each selected interval $[u,v]$ satisfies
\begin{equation}\label{increase}
  1\le\sum_{m=u}^v \frac{a_m}{A_{m+K-1}}
       \le\sum_{m=u}^v\frac{a_m}{A_m}
       \le \log\frac{A_v}{A_{u-1}}\qquad (u>0),
\end{equation}
since $1-x\le-\log x$. Thus $A_{u-1}\le e^{-1}A_v$, also for $u=0$.

For $L=2^hK\le X$, $h\ge0$, let $m_L$ count the selected intervals of
length in $[L,2L)$. Their right endpoints $v$ are separated by at least
$L$. On every integer interval $[v,v+L)$ one has
\[
    \widehat{\N p_{3L}}(n)
      =1-\frac{A_{n-3L}}{A_n}\ge 1-e^{-1},
\]
since $n-3L\le u-1$. These new intervals are disjoint at this fixed
scale and lie in $[0,2X)$. Hence the coefficients of
$F=(\N p_{3L})_r$, $r=e^{-1/X}$, are bounded below by
$e^{-2}(1-e^{-1})$ there.

For $m_L>0$ form $Q(z)=p_L(z)\sum_v z^v$, summing over these right
endpoints. Write $v=jL+t_j$ with $0\le t_j<L$. The integers $j$ are
distinct. Apply Lemma~\ref{lem:synthesis} at exponent $p'$ with
$g_j=z^{t_j}p_L$ and $K$ there replaced by $L$. This yields
\[
  \norm Q_{H^{p'}}\lesssim_p
     m_L^{1/\min(2,p)} L^{1/p}.
\]
Pair $F$ with $Q$ on the circle. The coefficient lower bounds and
H\"older's inequality give
\[
  m_L L\lesssim \left|\int_{\T} F\overline Q\dd m\right|
    \le \norm F_{H^p}\norm Q_{H^{p'}}.
\]
As $1-1/\min(2,p)=\low/p$, it follows from
\eqref{radial} and \eqref{Dirichlet} that
\[
 m_L^{\low/p} L^{1-1/p}
  \lesssim_p \norm F_{H^p}
  \lesssim_{p,\sigma}\norm{\N}_{\A\to\A}
          X^{\sigma/p}L^{1-1/p-\sigma/p}.
\]
Thus $m_L\lesssim (X/L)^{\sigma/\low}$. Summing over the lengths gives
\[
 S_a(K,R)\le1+2\sum_{2^hK\le X}m_{2^hK}
  \lesssim 1+\sum_{h\ge0}(R/2^h)^{\sigma/\low}
  \lesssim R^{\sigma/\low}.
\]
All bounds are independent of $K$. This proves \eqref{necessary}.
\end{proof}

\begin{proof}[Proof of Theorem~\ref{th:simultaneous}]
Assertion (i) implies (ii) and (iii). In (ii) let $\sigma$ be arbitrarily
small in the last bound of \eqref{necessary}. In (iii) let $p$ be
arbitrarily large in its second bound. Either choice gives (iv).
Corollary~\ref{cor:suff} gives the converse.
\end{proof}

\subsection{The critical weight of a fixed sequence}\label{sec:critical}
For any given $a$ we can describe where to place the boundary between
boundedness and unboundedness. Write
\[
 \delta(a)=\limsup_{R\to\infty}\frac{\log S_a(R)}{\log R},
 \qquad \sigma_c(p,a)=\inf\{\sigma>0:\N\text{ is bounded on }A^p_{\sigma-1}\}.
\]
Theorem~\ref{th:automatic} makes the infimum finite.
For $h\ge0$ define a number using only pairs of blocks,
\begin{equation}\label{beta}
 \Lambda_h(p,a)=\sup_{K\in\dy}
 \sup_{\substack{0\ne f\\\supp\widehat f\subset I(K)}}
 \frac{\norm{\Delta_{2^h K}\N f}_{H^p}}{\norm f_{H^p}} .
\end{equation}
The supremum is finite by \eqref{key}.
\begin{proposition}\label{prop:formula}
One has the exact formula
\begin{equation}\label{exactboundary}
 \sigma_c(p,a)=p\limsup_{h\to\infty}
                \frac{\log_2(1+\Lambda_h(p,a))}{h}.
\end{equation}
The operator is bounded at every $\sigma>\sigma_c(p,a)$ and unbounded
at every $0<\sigma<\sigma_c(p,a)$. At a positive critical
weight both behaviours occur, even for nonincreasing $c_n$.
The boundedness region is convex in the coordinates
$(1/p,(\alpha+1)/p)$.
\end{proposition}
\begin{proof}
Boundedness at $\sigma$ applied to a single frequency block and followed
by one projection in \eqref{blocks} gives
$2^{-h\sigma/p}\Lambda_h(p,a)\lesssim_{p,\sigma}\norm{\N}_{\A\to\A}$.
This proves that the right side of \eqref{exactboundary} is at most
$\sigma_c(p,a)$. If $\sigma$ exceeds that right side, the sequence
$2^{-h\sigma/p}\Lambda_h(p,a)$ decays geometrically for all sufficiently large
$h$. Triangularity and Young's inequality, as in the proof of
Proposition~\ref{prop:upper}, give boundedness. This proves the formula.
The last two examples in this section establish the assertion about the
critical weight.

For convexity, omit the factor $K^{-\sigma/p}l_K^{-1/p}$ from
\eqref{fft} and call the resulting Fourier matrix $F_J$.
The matrices $F_J L_J F_J^{-1}$ are independent of $p,\sigma$.
Since $K\le l_K\le 2K$, Corollary~\ref{th:matrix} gives the equivalent
requirement that they be uniformly bounded for the norms
\[
   \left(\sum_{K,l} K^{-(\sigma+1)}|y_{K,l}|^p\right)^{1/p}.
\]
We interpolate these weighted norms by the three-lines theorem
\cite[Chapter~1]{BL}. For clarity,
for endpoint pairs $(p_i,\sigma_i)$ let $D(z)$ have entries
$K^{-[(1-z)(\sigma_0+1)/p_0+z(\sigma_1+1)/p_1]}$.
On the two boundary lines the imaginary powers in
$D(z)F_J L_J F_J^{-1}D(z)^{-1}$ are diagonal isometries.
For an interior parameter $\theta$ with
$1/p=(1-\theta)/p_0+\theta/p_1$, pair this matrix bilinearly with
unit vectors of $\ell^p$ and $\ell^{p'}$. In the first vector replace
each nonzero entry $u$ by
$(u/|u|)|u|^{p((1-z)/p_0+z/p_1)}$ and use the conjugate exponents
in the second. The boundary vectors have norm one in the corresponding
endpoint spaces. At $\theta$ we recover the original vectors, so the
three-lines theorem gives the desired bound.
Interpolating $1/p$ and $(\sigma+1)/p$
linearly also interpolates $\sigma/p$ linearly, with bounds independent
of $J$.
\end{proof}

\begin{corollary}\label{cor:critical}
The lower and upper bounds for the critical weight are
\begin{equation}\label{critical}
 \max\{\low\delta(a),\ p\delta(a)-1\}
 \le \sigma_c(p,a)\le \high\delta(a).
\end{equation}
In particular $\sigma_c(2,a)=\delta(a)$. For $p\ge2$ and $\delta(a)=1$
one has $\sigma_c(p,a)=p-1$.
\end{corollary}
\begin{proof}
The lower bounds are \eqref{necessary}. For every $\epsilon>0$,
$S_a(R)\lesssim_\epsilon R^{\delta(a)+\epsilon}$, so
\eqref{scalar_suff} gives the upper bound.
\end{proof}
The estimate \eqref{critical} uses only the scalar sums \eqref{S}.
Formula \eqref{exactboundary} uses more information, since it retains the
positions of the entries in each rectangular section.

\subsection{The Hardy limit}
The following proof of \eqref{limitintro} uses only triangularity.
\begin{proof}[Proof of \eqref{limitintro}]
Suppose first that the Hardy norm is $B<\infty$. Write
$\mathcal R_t f(z)=f(e^{it}z)$ and let $\mathcal P_r(t)$ be the
Poisson kernel. For a polynomial $f$ and $0<r<1$, triangularity gives
\[
 (\N f)_r=\int_{-\pi}^{\pi}\mathcal P_r(t)\,
     \mathcal R_t\N\mathcal R_{-t}(f_r)\frac{dt}{2\pi}.
\]
Indeed, at entry $(n,k)$ the integral contributes $r^{|n-k|}r^k=r^n$
whenever $n\ge k$. Rotations are isometries, so
$\norm{(\N f)_r}_{H^p}\le B\norm{f_r}_{H^p}$. Radial integration and
density give the upper bound for every $\alpha$.

Conversely, for any analytic $g$, $\norm g_{A^p_\alpha}$ tends to
$\norm g_{H^p}$ as $\alpha\downarrow-1$. Indeed the radial probability
of $[r,1)$ is $(1-r^2)^{\alpha+1}\to1$ and the integral means increase.
For each nonzero polynomial $f$ take the limit of
$\norm{\N f}_{A^p_\alpha}/\norm f_{A^p_\alpha}$ and then the supremum
over such $f$. This bounds the Hardy norm by the lower limit of the
operator norms and completes the proof.
\end{proof}

\smallskip\noindent
\textit{All weighted Bergman spaces and failure on $H^2$.}
Set $c_n=1/2$ at the powers of two and $c_n=0$ at other positive
integers, with $c_0=1$. Define $a$ by \eqref{hi:rec}. The first $K$
terms of \eqref{S} contribute at most one. Among $K\le m<RK$ at most
$1+\log_2 R$ terms are nonzero. Hence $S_a(R)\lesssim1+\log R$, and
Theorem~\ref{th:simultaneous} applies. Yet $\N1\notin H^2$ since
$\sum_n c_n^2=\infty$. In particular the simultaneous condition does
not force boundedness at the Hardy limit.

\smallskip\noindent
\textit{Two examples with linear column growth.}
For the Rudin--Shapiro example $S_a(R)\asymp R$ by taking $K=1$.
The same is true if $c_n=1/2$ for all $n\ge1$. In this second case the
matrix entries in column $k$ are $2^{-k-1}$ for $n>k$ and $2^{-k}$
for $n=k$. Hence
\[
  \N f(z)=\frac{1-z/2}{1-z}f(z/2).
\]
Point evaluations on $|z|\le1/2$ are uniformly bounded on $\A$.
Testing on $1$ and using this formula proves boundedness precisely when
$\sigma>p-1$. Indeed the angular $p$th mean of $|1-re^{it}|^{-1}$,
raised to the $p$th power, is comparable to $(1-r)^{1-p}$ as $r\to1$,
by integration of $((1-r)^2+t^2)^{-p/2}$.
Thus for $1<p<2$ the two sequences have different boundedness ranges
even though both have $S_a(R)\asymp R$. This also explains why the
scalar growth exponent in \eqref{critical} cannot always decide a
fixed pair.

In fact the operator with $c_n=1/2$ for $n\ge1$ is compact when
$\sigma>p-1$, as we shall see in Section~\ref{sec:compact}.

\smallskip\noindent
\textit{Two behaviours at the critical weight.}
For each $p$ the preceding example has critical exponent $p-1$ and
is unbounded there. For $c_n=(n+1)^{-\rho}$ with $0<\rho<1$,
Theorem~\ref{mono} gives the same critical exponent and boundedness
at equality. In this example the indices on which
$1/(2L)<c_n\le1/L$ satisfy $L^{1/\rho}\le n+1<(2L)^{1/\rho}$,
so the ratio in \eqref{plateau} is uniformly bounded in $L$.
\section{Weighted columns and reproducing kernels}\label{sberg}

At $p=2$ orthogonality turns the norm into a sum over coefficients.
A single row of a probability matrix gives a Jensen upper bound. Its
converse is the issue here. Testing a column directly gives the
\emph{squares} of its entries, while the upper bound contains the
entries themselves. The diagonal structure will allow us to recover
the missing linear estimate.
For $\gamma<0$ and a fixed column $k$, sum the entries $P_n(k)$ with row weights $(n+1)^\gamma$. Dividing by $(k+1)^\gamma$ and taking the supremum over $k$ gives the weighted column bound
\begin{equation}\label{phi}
 \Phi_\gamma(a)=\sup_{k\ge0}\sum_{n\ge k}
 P_n(k)\frac{(n+1)^\gamma}{(k+1)^\gamma}
 =\sup_{k\ge0}\sum_{m\ge0}
 \frac{a_m}{A_{m+k}}\left(\frac{m+k+1}{k+1}\right)^\gamma .
\end{equation}

Jensen's inequality gives $\|N_a\|_\gamma^2\le\Phi_\gamma(a)$.
The reverse estimate will identify the column sums of
Section~\ref{sec:scale} as the exact quantities to average when
$p=2$. Recall $p_J(z)=\sum_{k=0}^{J-1}z^k$ and put
\[
 q_J(z)=(zp_J(z))'=\sum_{k=0}^{J-1}(k+1)z^k,
 \qquad \|q_J\|_{-1}^2=\frac{J(J+1)}2 .
\]

\Needspace{20\baselineskip}
\begin{mainthm}[Weighted Bergman spaces]\label{berg}
For every $\gamma<0$,
\begin{equation}\label{bergchain}
 \|N_a\|_\gamma^2\asymp_\gamma\Phi_\gamma(a)
 \asymp_\gamma
 \begin{cases}
 \displaystyle\sup_{J\ge1}\frac{\|N_ap_J\|_\gamma^2}{\|p_J\|_\gamma^2},
     &\gamma\ne-1,\\[9pt]
 \displaystyle\sup_{J\ge1}\frac{2}{J(J+1)}\,\|N_aq_J\|_{-1}^2,
     &\gamma=-1 .
 \end{cases}
\end{equation}

In terms of the truncated columns in \eqref{S}, for every $\sigma>0$,
\begin{equation}\label{truncated}
 \|\N\|_{A^2_{\sigma-1}\to A^2_{\sigma-1}}^2
 \asymp_\sigma \Phi_{-\sigma}(a)
 \asymp_\sigma \sup_{K\ge1}\sum_{R\ge1}\frac{S_a(K,R)}{R^{1+\sigma}} .
\end{equation}
In particular, on ordinary $A^2$ the squared norm is comparable, with absolute constants, to
\[
 \sup_{k\ge0}(k+1)\sum_{m\ge0}\frac{a_m}{(m+k+1)A_{m+k}} .
\]
For $\gamma<-1$ one has $\Phi_\gamma(a)\le\sum_{h\ge1}h^\gamma$ for every $a$.
\end{mainthm}

At $\gamma=-1$, the squared norm of $p_J$ grows like $\log(J+1)$, with a contribution of order one from each complete dyadic block. For $q_J$, the Taylor truncation of the kernel series $(1-z)^{-2}$, the upper half of the frequencies carries a fixed fraction of the squared norm for $J\ge2$. The proof uses this concentration to recover the tests on individual blocks.

The reverse bound uses the diagonal structure of the matrix. Moving a row and a column back by the same amount preserves the numerator $a_{n-k}$ and replaces $A_n$ with an earlier partial sum. A block of columns carrying a definite mass in one row therefore gives lower bounds for block tests on several earlier rows. Corollary~\ref{radialtests} also gives an equivalent test on individual radial reproducing kernels.

\subsection{From truncated to weighted columns}
We first prove the second comparison in \eqref{truncated}.
For $K=k+1$, changing the order of summation gives
\begin{align*}
 \sum_{R\ge1}\frac{S_a(K,R)}{R^{1+\sigma}}
 &=\sum_{m\ge0}\frac{a_m}{A_{m+K-1}}
                 \sum_{R>m/K} R^{-1-\sigma}\\
 &\asymp_\sigma\sum_{m\ge0}\frac{a_m}{A_{m+k}}
                \left(1+\frac m{k+1}\right)^{-\sigma}.
\end{align*}
All terms are nonnegative. For $m<K$ the inner series is
$\zeta(1+\sigma)$, and for $m\ge K$ comparison with an integral
gives the indicated power. Taking the supremum in $K$ proves the
claim. The first comparison follows from \eqref{bergchain} and
\eqref{mom} once we have proved the converse column estimate.

This argument also gives a direct interpretation of
$\sigma_c(2,a)=\delta(a)$. If $\sigma>\delta(a)$, choose
$\delta(a)<s<\sigma$ and use $S_a(R)\lesssim_s R^s$ in
\eqref{truncated}. Conversely, if the right side is finite, then
monotonicity in $R$ gives
\[
 R^{-\sigma} S_a(K,R)
 \lesssim_\sigma \sum_{r=R}^{2R}r^{-1-\sigma}S_a(K,r)\lesssim1 .
\]
Thus $\delta(a)\le\sigma$. At equality \eqref{truncated} still
decides boundedness. It is important here to sum along each column
before taking the supremum.

\subsection{The column estimate}
The column sums give the upper bound for the operator norm directly. The entries in each row of \eqref{matrixentries} are nonnegative and sum to one. Thus Cauchy--Schwarz gives, for any analytic $f$,
\[
 |\widehat{N_af}(n)|^2
 =\left|\sum_{k=0}^nP_n(k)\widehat f(k)\right|^2
 \le\left(\sum_{k=0}^nP_n(k)\right)
      \left(\sum_{k=0}^nP_n(k)|\widehat f(k)|^2\right)
 =\sum_{k=0}^nP_n(k)|\widehat f(k)|^2.
\]
Multiply by $(n+1)^\gamma$ and sum over $n$. Rearranging the nonnegative terms by column gives
\begin{equation}\label{jensen}
 \|N_af\|_\gamma^2
 \le\sum_k |\widehat f(k)|^2\sum_{n\ge k}(n+1)^\gamma P_n(k)
 \le\Phi_\gamma(a)\|f\|_\gamma^2.
\end{equation}
Thus $\|N_a\|_\gamma^2\le\Phi_\gamma(a)$.

The column bound is automatic when $\gamma<-1$. Fix $k$, put $K=k+1$, and group the indices $m=n-k$ in \eqref{phi} into intervals $hK\le m<(h+1)K$, where $h\ge0$. On this interval, $m+k\ge hK+k=(h+1)K-1$. Since $A_n$ is nondecreasing, we obtain
\[
 \sum_{m=hK}^{(h+1)K-1}\frac{a_m}{A_{m+k}}
 \le \frac{A_{(h+1)K-1}-A_{hK-1}}{A_{(h+1)K-1}}\le1.
\]
On the same interval, $\bigl((m+k+1)/(k+1)\bigr)^\gamma=(1+m/K)^\gamma\le(h+1)^\gamma$. Each interval therefore contributes at most $(h+1)^\gamma$, uniformly in $k$. It follows that
\[
 \Phi_\gamma(a)\le\sum_{h\ge0}(h+1)^\gamma<\infty .
\]
The test $p_1=1$ gives a squared norm ratio of at least one, since $\|1\|_\gamma=1$ and $(N_a1)(0)=1$. Together with \eqref{jensen} and the uniform column bound, this proves all the comparisons in \eqref{bergchain} for $\gamma<-1$.

Suppose now that $-1\le\gamma<0$. Along a diagonal of the matrix the numerator $a_{n-k}$ stays fixed. Thus, for $0\le d\le v$ and $k\ge d$,
\[
 P_v(k)=\frac{A_{v-d}}{A_v}P_{v-d}(k-d).
\]
This formula relates the mass of columns in one row to that of a translated interval of columns in an earlier row. The mass of any such interval is given by summing the entries in \eqref{matrixentries}. For integers $0\le\ell<r$,
\[
 \sum_{\ell\le k<r}P_t(k)
 =\frac{A_{t-\ell}-A_{t-r}}{A_t},
 \qquad
 \sum_{k\ge\ell}P_t(k)=\frac{A_{t-\ell}}{A_t}.
\]
The convention $A_s=0$ for $s<0$ includes intervals that extend beyond column $t$.

Multiplying $f$ by $z^d$ shifts and rescales the Taylor coefficients of its N\"orlund transform. In fact, \eqref{defN} gives, for any analytic $f$ and integers $t\ge d\ge0$,
\begin{equation}\label{bergshift}
 \widehat{N_a(z^d f)}(t)=\frac{1}{A_t}
 \sum_{\ell=0}^{t-d}a_{t-d-\ell}\widehat f(\ell)
 =\frac{A_{t-d}}{A_t}\widehat{N_af}(t-d).
\end{equation}

\subsection{From one column to a dyadic block}
It is convenient here to keep the constant coefficient separate from degree one. For the dyadic frequency intervals $I_j=[2^j,2^{j+1})\cap\Z$, $j\ge0$, use the analytic polynomials
\[
 f_{-1}(z)=1,\qquad f_j(z)=z^{2^j}p_{2^j}(z)
   =\sum_{k\in I_j}z^k\quad(j\ge0).
\]
Set $I_{-1}=\{0\}$. For every $j\ge-1$, the coefficient $\widehat{N_af_j}(t)=\sum_{k\in I_j}P_t(k)$ sums the entries of row $t$ over the columns in $I_j$.

Fix a truncation degree $N\ge0$. Put $b_j=2^{\max(j,0)(1+\gamma)}$, so $b_j\asymp_\gamma\|f_j\|_\gamma^2$. Indeed, for $j\ge0$ the polynomial $f_j$ has $2^j$ monomials of squared norm comparable to $2^{j\gamma}$, and $\|f_{-1}\|_\gamma=1$. Define
\[
 O_j=\frac{1}{b_j}\sum_{t=0}^N (t+1)^\gamma \widehat{N_af_j}(t),
 \qquad
 B_j=\frac{1}{b_j}\sum_{t=0}^N (t+1)^\gamma \widehat{N_af_j}(t)^2 .
\]
Thus $b_j O_j$ is the total weighted column mass over $I_j$, and $b_jB_j$ is the squared norm of the degree-$N$ Taylor truncation of $N_af_j$. Write $O=\sup_{j\ge-1}O_j$ and $B=\sup_{j\ge-1}B_j$. Only blocks meeting $\{0,\dots,N\}$ can contribute, so both suprema are finite. In particular,
\[
 B\lesssim_\gamma\sup_{j\ge-1}\frac{\|N_af_j\|_\gamma^{2}}{\|f_j\|_\gamma^{2}}.
\]

\begin{lemma}\label{single}
For each $N\ge0$,
\[
 \sup_{0\le k\le N}(k+1)^{-\gamma}\sum_{n=k}^N(n+1)^\gamma P_n(k)
 \lesssim_\gamma O.
\]
\end{lemma}
\begin{proof}
The columns $k=0,1$ are tested by $f_{-1}=1$ and $f_0=z$, respectively, so their normalized sums are $O_{-1}$ and $2^{-\gamma} O_0$. Fix $k\ge2$ in $I_j$ and let $D=\lfloor k/2\rfloor+1$. For each $0\le d<D$, apply \eqref{bergshift} to $z^k=z^d z^{k-d}$. Since $A_{n-d}\le A_n$ and $(n+1)^\gamma\le(n-d+1)^\gamma$, changing variables to $t=n-d$ gives
\[
 \sum_{n=k}^N (n+1)^\gamma P_n(k)
 \le\sum_{t=k-d}^{N-d}(t+1)^\gamma\widehat{N_a(z^{k-d})}(t)
 \le\sum_{t=0}^N(t+1)^\gamma\widehat{N_a(z^{k-d})}(t).
\]
The last inequality uses nonnegativity. Averaging over $0\le d<D$ replaces the monomial on the right by $D^{-1}z^{\lceil k/2\rceil}p_D(z)$. Before division by $D$, its coefficients are one on $[\lceil k/2\rceil,k]$. This interval lies in $I_{j-1}\cup I_j$ because $2^j\le k<2^{j+1}$. Positivity of $N_a$ now gives
\[
 \sum_{n=k}^N (n+1)^\gamma P_n(k)
 \le \frac{b_{j-1}O_{j-1}+b_jO_j}{D}.
\]
Since $D\ge2^{j-1}$ and $k+1\le2^{j+1}$, we have
$D(k+1)^\gamma\ge 2^{\gamma-1}2^{j(1+\gamma)}=2^{\gamma-1}b_j$.
Also $b_{j-1}\le b_j$ because $1+\gamma\ge0$. Dividing by $(k+1)^\gamma$ bounds the normalized column sum by $2^{1-\gamma}(O_{j-1}+O_j)$.
\end{proof}

\subsection{Linear and quadratic block sums}
Each $\widehat{N_af_j}(t)$ lies in $[0,1]$, so $B_j\le O_j$. To control $O_j$ by the quadratic sums across all blocks, we compare the row mass on $I_j$ with the mass on other blocks, using the diagonal shift when the row index changes.

\begin{lemma}\label{moment}
For $-1\le\gamma<0$, one has $O\lesssim_\gamma B$, uniformly in $N$.
\end{lemma}
\begin{proof}
Fix $j\ge-1$. For $W\subseteq\{0,\dots,N\}$ write
\[
 B_i(W)=\frac{1}{b_i}\sum_{t\in W}(t+1)^\gamma\widehat{N_af_i}(t)^2.
\]
We divide the rows into three groups. In the first group a fixed
amount of mass lies much farther to the right than $I_j$. Moving
back along the diagonals preserves enough of that mass over a whole
interval of earlier rows. In the second group a short shift reduces
the linear estimate by a factor of two. In the third group mass
already lies near $I_j$, where Cauchy--Schwarz suffices.
We keep the truncation $N$ until the second group's contribution has
been absorbed.

\smallskip
\noindent\textit{1. Mass in columns $k\ge 2^{j+3}$.}
Consider a row $v$ with $A_{v-2^{j+3}}\ge A_v/8$. Let $L=\lceil4/(-\gamma)\rceil$ and set
\[
 m=\max\left\{i\in\Z:i\ge j+3,\ 
      \frac{A_{v-2^i}}{A_v}\ge \tfrac18\,2^{\gamma(i-j-3)/4}\right\},
 \qquad \lambda=\tfrac18\,2^{\gamma(m-j-3)/4}.
\]
The set contains $j+3$ and is finite because $A_{v-2^i}=0$ for $2^i>v$. The lower bound at $m$ and the maximality of $m$ give
\begin{equation}\label{longscale}
 2^m\le v,\qquad
 \frac{A_{v-2^m}}{A_v}\ge\lambda,\qquad
 \frac{A_{v-2^{m+L}}}{A_v}<2^{\gamma L/4}\lambda\le\frac{\lambda}{2}.
\end{equation}
Here $\gamma L/4\le-1$. Subtracting the two ratios shows that row $v$ has mass at least $\lambda/2$ in $[2^m,2^{m+L})$.

Let $J(v)=(v-2^{m-2},v]\cap\Z$. For $t\in J(v)$ and $k\in I_j$, we have $0\le k<2^{m-2}$ since $m\ge j+3$, including $k=0$ when $j=-1$. Thus
\[
 v-2^m<t-k\le v,\qquad
 P_t(k)=\frac{A_{t-k}}{A_t}c_{t-k}\le c_{t-k}.
\]
As $t$ and $k$ vary, each index $s=t-k$ occurs at most $|I_j|$ times, once for each possible $k$. Moreover $v-2^m\ge0$, so $c_s\le-\log(1-c_s)=\log(A_s/A_{s-1})$ for all such $s$. Consequently
\begin{equation}\label{firstmom}
 \sum_{t\in J(v)}\widehat{N_af_j}(t)
 \le |I_j|\sum_{v-2^m<s\le v}c_s
 \le |I_j|\log\frac{A_v}{A_{v-2^m}}
 \le 2^{j+1}\log\frac{1}{\lambda}.
\end{equation}

For the squared sums, translate the interval $[2^m,2^{m+L})$ back by $v-t$. Since $0\le v-t<2^{m-2}$, the translated interval lies in $[2^{m-1},2^{m+L})$, the union of $I_{m-1},\dots,I_{m+L-1}$. Thus the diagonal shift gives, for every $t\in J(v)$,
\[
 \begin{aligned}
 \sum_{i=m-1}^{m+L-1}\widehat{N_af_i}(t)
 &\ge \sum_{2^m\le k<2^{m+L}}P_t\bigl(k-(v-t)\bigr)\\
 &=\frac{A_{v-2^m}-A_{v-2^{m+L}}}{A_t}
 \ge \frac{\lambda}{2}.
 \end{aligned}
\]
In the last line we used \eqref{longscale} and $A_t\le A_v$. Applying Cauchy--Schwarz to the $L+1$ blocks gives
\begin{equation}\label{secondmom}
 \sum_{i=m-1}^{m+L-1}\widehat{N_af_i}(t)^2
 \ge\frac{1}{L+1}\left(\sum_{i=m-1}^{m+L-1}\widehat{N_af_i}(t)\right)^2
 \ge \frac{\lambda^2}{4(L+1)}.
\end{equation}

There are $2^{m-2}$ rows in $J(v)$. Since $2^m\le v$, each of them satisfies
\[
 t+1>v-2^{m-2}+1\ge \tfrac34(v+1).
\]
Also $t\le v$, so for $-1\le\gamma<0$,
$(v+1)^\gamma\le(t+1)^\gamma\le\tfrac43(v+1)^\gamma$.
Using the lower weight bound to sum \eqref{secondmom} gives
\[
 \sum_{i=m-1}^{m+L-1}b_iB_i(J(v))
 \ge \frac{2^{m-2}(v+1)^\gamma\lambda^2}{4(L+1)}.
\]
For the linear sum, use the upper weight bound in \eqref{firstmom}.
The quadratic estimate then bounds the factor $(v+1)^\gamma$.
\[
 \begin{aligned}
 \frac{1}{b_j}\sum_{t\in J(v)}(t+1)^\gamma\widehat{N_af_j}(t)
 &\le \frac{4\cdot2^{j+1}\log(1/\lambda)}{3b_j}(v+1)^\gamma\\
 &\le \frac{4\cdot2^{j+1}\log(1/\lambda)}{3b_j}
       \frac{4(L+1)}{2^{m-2}\lambda^2}
       \sum_{i=m-1}^{m+L-1}b_iB_i(J(v)).
 \end{aligned}
\]
Since $L$ depends only on $\gamma$, the coefficient of $B_i(J(v))$ is
bounded by a constant depending only on $\gamma$ times
$2^{j-m}(b_i/b_j)\log(1/\lambda)/\lambda^2$.
For $m-1\le i\le m+L-1$ we have $i\ge j+2\ge1$, so $b_i=2^{i(1+\gamma)}$.
We have $b_j\ge2^{j(1+\gamma)}$ also for $j=-1$, since
$b_{-1}=1\ge2^{-(1+\gamma)}$. Thus
\[
 2^{j-m}\frac{b_i}{b_j}
 \le 2^{j-m+(1+\gamma)(i-j)}
 =2^{i-m}2^{\gamma(i-j)}
 \le 2^L2^{\gamma(i-j)}.
\]
Also $m\le i+1$, so
\[
 \begin{aligned}
 \lambda^{-2}&=64\,2^{-\gamma(m-j-3)/2}\le64\,2^{-\gamma(i-j)/2},\\
 \log(1/\lambda)&=\log 8-\frac{\gamma\log 2}{4}(m-j-3)\lesssim 1+i-j.
 \end{aligned}
\]
The coefficient of $B_i(J(v))$ is therefore bounded by a constant depending only on $\gamma$ times $(1+i-j)2^{\gamma(i-j)/2}$.

If this group is nonempty, choose its largest row $v$ and retain $J(v)$.
Continue with the largest row of the group strictly to the left of $J(v)$,
that is, with index at most $v-2^{m-2}$, and repeat until no such rows
remain. The retained intervals are disjoint, since each new one ends
before the preceding one begins. They cover every row in the group.
For each fixed $i$, disjointness gives $\sum_v B_i(J(v))\le B_i$ over the
chosen intervals. Hence
\begin{equation}\label{longclaim}
 \frac{1}{b_j}\sum_{\substack{0\le v\le N\\ A_{v-2^{j+3}}\ge A_v/8}}
     (v+1)^\gamma\widehat{N_af_j}(v)
 \lesssim_\gamma \sum_{i\ge j+2}(1+i-j)2^{\gamma(i-j)/2}B_i
 \lesssim_\gamma B .
\end{equation}
The last sum is bounded by $B$ times a convergent series because $\gamma<0$.

\smallskip
\noindent\textit{2. A small ratio in the shift formula.}
For $j\ge2$, put $d=2^{j-1}$ and take the remaining rows with $A_{t-d}\le A_t/4$. The coefficient $\widehat{N_af_j}(t)$ vanishes for $t<2^j$ by triangularity. For $t\ge2^j$, factor $f_j(z)=z^d\bigl(z^dp_{2^j}(z)\bigr)$. The degrees of $z^dp_{2^j}$ range from $d$ to $3d-1$, inside $I_{j-1}\cup I_j$, and its coefficients are dominated by those of $f_{j-1}+f_j$. Applying \eqref{bergshift} with $A_{t-d}/A_t\le1/4$ gives
\[
 \widehat{N_af_j}(t)\le
 \frac14\bigl(\widehat{N_af_{j-1}}(t-d)+\widehat{N_af_j}(t-d)\bigr).
\]
The indices $t-d$ are distinct and lie between $0$ and $N$. Also $(t+1)^\gamma\le(t-d+1)^\gamma$ because $\gamma<0$. After multiplying by $(t+1)^\gamma/b_j$ and summing, this group contributes at most
\[
 \frac14\left(\frac{b_{j-1}}{b_j}O_{j-1}+O_j\right)\le\frac12 O,
\]
since $b_{j-1}\le b_j$.

\smallskip
\noindent\textit{3. Mass in nearby blocks.}
Every remaining row satisfies $A_{t-2^{j+3}}<A_t/8$. Let
\[
 J_j=
 \begin{cases}
 \{j-1,\dots,j+2\},&j\ge2,\\
 \{-1,\dots,j+2\},&-1\le j\le1.
 \end{cases}
\]
The row-sum formulas use the convention $A_s=0$ for $s<0$, so they
apply even when $t<2^{j+3}$. If $j\ge2$, the row also satisfies
$A_{t-2^{j-1}}>A_t/4$, and therefore
\[
 \sum_{i\in J_j}\widehat{N_af_i}(t)
 =\frac{A_{t-2^{j-1}}-A_{t-2^{j+3}}}{A_t}\ge\frac18.
\]
If $j\le1$, the sum over $J_j$ is $1-A_{t-2^{j+3}}/A_t>7/8$.
In both cases $J_j$ has at most five elements, so Cauchy--Schwarz gives
\[
 \frac1{64}\le\left(\sum_{i\in J_j}\widehat{N_af_i}(t)\right)^2
 \le5\sum_{i\in J_j}\widehat{N_af_i}(t)^2.
\]
As $\widehat{N_af_j}(t)\le1$, it is bounded by $320\sum_{i\in J_j}\widehat{N_af_i}(t)^2$. Multiplying by $(t+1)^\gamma/b_j$ and summing over these rows bounds their contribution by $320\sum_{i\in J_j}(b_i/b_j)B_i$. Since $i\le j+2$ and $0\le1+\gamma\le1$, the ratios $b_i/b_j$ are at most four, giving a constant times $B$.

Together the three bounds give $O_j\le\tfrac12 O+C_\gamma B$ for all $j\ge-1$. The supremum $O$ is finite at fixed $N$. Taking that supremum and subtracting $O/2$ proves $O\le2C_\gamma B$ uniformly in $N$.
\end{proof}

\begin{proof}[Completion of the proof of Theorem~\ref{berg}]
It remains to consider $-1\le\gamma<0$. For any $N\ge k$,
Lemmas~\ref{single} and \ref{moment} give
\[
 (k+1)^{-\gamma}\sum_{n=k}^N(n+1)^\gamma P_n(k)
 \lesssim_\gamma B
 \le \sup_{j\ge-1}\frac{\|N_af_j\|_\gamma^2}{b_j}.
\]
The last inequality follows by replacing each truncated squared norm
in $B_j$ by the full squared norm. The bound is independent of $N$.
For each fixed $k$, let $N\to\infty$ in the nonnegative series and
then take the supremum over $k$. Since $b_j\asymp_\gamma\|f_j\|_\gamma^2$,
this bounds $\Phi_\gamma(a)$ by the supremum of the normalized block
tests. Together with \eqref{jensen} and the operator norm bound on each
test, we obtain
\begin{equation}\label{blockcomparison}
 \|N_a\|_\gamma^2\le\Phi_\gamma(a)
 \lesssim_\gamma\sup_{j\ge-1}
 \frac{\|N_af_j\|_\gamma^2}{\|f_j\|_\gamma^2}
 \le\|N_a\|_\gamma^2 .
\end{equation}
We now compare the blocks with the polynomials in \eqref{bergchain}. If $-1<\gamma<0$ and $M=2^j$, $j\ge0$, then $p_{2M}$ dominates $f_j$ coefficientwise and
\[
 \|p_{2M}\|_\gamma^2
 =\sum_{k<2M}(k+1)^\gamma
 \asymp_\gamma M^{1+\gamma}\asymp_\gamma\|f_j\|_\gamma^2 .
\]
Positivity therefore bounds each normalized block test by a constant times the normalized test on $p_{2M}$.

At $\gamma=-1$, the squared norm of $p_{2M}$ grows like $\log(2M+1)$, while $\|f_j\|_{-1}^2\asymp1$. The coefficients of $q_{2M}$ on $I_j$ are at least $M$, and $\|q_{2M}\|_{-1}^2=M(2M+1)$. The coefficients of $M^{-1}q_{2M}$ dominate those of $f_j$, so positivity gives the required bound at this exponent. In both cases the block $I_{-1}$ is tested by $p_1=q_1=1$. Conversely, each normalized polynomial test is bounded by the squared operator norm. This proves \eqref{bergchain}.
\end{proof}

\begin{corollary}[Testing on reproducing kernels]\label{radialtests}
For every $\gamma<0$,
\[
 \|N_a\|_\gamma^2\asymp_\gamma
 \sup_{0\le r<1}\frac{\|N_a K_{\gamma,r}\|_\gamma^2}
                        {\|K_{\gamma,r}\|_\gamma^2}.
\]
For $\alpha>-1$, the same comparison holds on $A^2_\alpha$ with its
area norm and its reproducing kernels.
\end{corollary}
\begin{proof}
The operator norm bounds every normalized kernel test. For $\gamma<-1$,
Theorem~\ref{berg} gives a uniform bound for $\|N_a\|_\gamma^2$. The test
at $r=0$ has value at least one, since $K_{\gamma,0}=1$ and
$(N_a1)(0)=1$. This gives the reverse estimate in that range.

Now let $-1\le\gamma<0$. By \eqref{blockcomparison}, it suffices to
control the tests on the block polynomials $f_j$. For $j\ge0$, let
$M=2^j$ and choose $r=e^{-1/M}$. This choice keeps $r^k$ bounded below
throughout $I_j=[M,2M)\cap\Z$. More precisely, for $k\in I_j$,
\[
 \widehat{K_{\gamma,r}}(k)
 =(k+1)^{-\gamma}e^{-k/M}\ge e^{-2}M^{-\gamma}.
\]
After multiplication by $e^{-2}M^{-\gamma}$, the block polynomial
$f_j$ is thus dominated coefficientwise by $K_{\gamma,r}$.
The same comparison holds after applying $N_a$ by positivity.

To see how the two norm normalizations compare, group the kernel norm
into intervals of $M$ consecutive indices. For $h\ge0$,
\[
 \sum_{hM\le k<(h+1)M}(k+1)^{-\gamma}e^{-2k/M}
 \le M^{1-\gamma}(h+1)^{-\gamma}e^{-2h}.
\]
Summing over $h$ gives $\|K_{\gamma,r}\|_\gamma^2
\lesssim_\gamma M^{1-\gamma}$. Since $k+1\le2M$ for $k\in I_j$, we have
$\|f_j\|_\gamma^2=\sum_{k\in I_j}(k+1)^\gamma\ge M(2M)^\gamma$.
Thus $\|K_{\gamma,r}\|_\gamma^2\lesssim_\gamma
M^{-2\gamma}\|f_j\|_\gamma^2$.
Combining this normalization with the coefficient bound gives
\[
 \frac{\|N_af_j\|_\gamma^2}{\|f_j\|_\gamma^2}
 \le \frac{\|N_a K_{\gamma,r}\|_\gamma^2}
          {e^{-4}M^{-2\gamma}\|f_j\|_\gamma^2}
 \lesssim_\gamma
 \frac{\|N_a K_{\gamma,r}\|_\gamma^2}{\|K_{\gamma,r}\|_\gamma^2}.
\]
The constant block $f_{-1}=1$ is tested at $r=0$. This controls every
block in \eqref{blockcomparison}.

For the area norm, the monomials are orthogonal, so the kernel at $r$
has coefficients $\|z^k\|_{A^2_\alpha}^{-2}r^k$. With
$\gamma=-1-\alpha$, these are comparable to the coefficients of
$K_{\gamma,r}$, uniformly in $k$ and $r$. Positivity preserves both
coefficient inequalities under $N_a$. Using the equivalence of the
area and coefficient norms gives the comparison on $A^2_\alpha$.
\end{proof}

\subsection{Why the comparison degenerates at the Hardy exponent}
Let $C$ be the Ces\`aro matrix. For $\sigma>0$ its column sum is
\[
 \Phi_{-\sigma}(\mathbf 1)
 =\sup_{K\ge1}\frac1K\sum_{m\ge0}
       \left(1+\frac mK\right)^{-1-\sigma}
 =\zeta(1+\sigma).
\]
Indeed, grouping $K$ successive terms starting at $hK$ bounds their
average by $(1+h)^{-1-\sigma}$, and $K=1$ gives equality.
Integral comparison gives $\zeta(1+\sigma)\sim 1/\sigma$ as
$\sigma\downarrow0$, while
$\|C\|_{-\sigma}\le\|C\|_0\le2$ by \eqref{ordered} and Hardy's
inequality \cite[Theorem~326]{HLP}. Hence the constants in the
reverse column estimate must deteriorate. The growing number of
blocks used in Lemma~\ref{moment} reflects this obstruction.
\section{Volterra operators and boundary traces}\label{sdir}
For $0<\gamma\le1$, testing $N_a$ on $1$ gives the necessary condition $G_a=N_a1\in D_\gamma$. Theorem~\ref{dir} characterizes boundedness through this same symbol, using its derivative in the disk or its dyadic blocks on the circle.

For the dyadic blocks $I_j=[2^j,2^{j+1})\cap\Z$, $j\ge0$, define the boundary measure
\begin{equation}\label{nu}
 d\nu_{a,\gamma}(\theta)
 =\sum_{j\ge0}2^{j\gamma}
   \left|\sum_{n\in I_j}c_ne^{2\pi i n\theta}\right|^2\dd m(\theta).
\end{equation}
By Parseval, $\nu_{a,\gamma}(\T)\asymp_\gamma\sum_{n\ge1}(n+1)^\gamma c_n^2$, the nonconstant part of the first-column test. The cross terms in \eqref{nu} determine how this mass is distributed on arcs.

Let $\mathscr G_0$ consist of the half-open arcs $[k3^{-\ell},(k+1)3^{-\ell})$ modulo $1$, for $\ell\ge0$ and $0\le k<3^\ell$, and let $\mathscr G_1=\tfrac12+\mathscr G_0$. Every arc fits inside an arc of comparable length from one of the two grids. Write $|I|$ for normalized arc length. For a finite positive measure $\nu$, define its quadratic testing constant by
\begin{equation}\label{arctest}
 \ArcTest_\gamma(\nu)=
 \max_{s=0,1}\ \sup_{\substack{Q\in\mathscr G_s\\\nu(Q)>0}}
 \frac{1}{\nu(Q)}\sum_{\substack{I\in\mathscr G_s\\ I\subseteq Q}}
 |I|^{\gamma-1}\nu(I)^2 .
\end{equation}
For each test arc $Q$, this is a sum of the weighted squared masses of its grid subarcs, including $Q$, divided by the mass of $Q$. At $\gamma=1$ the weights $|I|^{\gamma-1}$ are all one. We set $\ArcTest_\gamma(0)=0$ and $\ArcTest_\gamma(\nu)=\infty$ when $\nu$ has infinite mass.

\Needspace{16\baselineskip}
\begin{mainthm}[Dirichlet-type spaces]\label{dir}
Let $0<\gamma\le1$. The following conditions are equivalent.
\begin{enumerate}
\item $N_a$ is bounded on $D_\gamma$.
\item $\ArcTest_\gamma(\nu_{a,\gamma})<\infty$.
\item The Volterra operator $T_{G_a}$ is bounded on $D_\gamma$.
\item The measure $|G_a'(z)|^2(1-|z|^2)^{1-\gamma}\dd A(z)$ is a Carleson measure for $D_\gamma$.
\end{enumerate}
Each condition implies $D_A:=\sup_{n\ge1}A_{2n}/A_n<\infty$.
Writing $M=\|N_a\|_\gamma$, we have
\begin{equation}\label{quantitative}
  M^2\lesssim_\gamma 1+\ArcTest_\gamma(\nu_{a,\gamma})
      \lesssim_\gamma M^{2+4/\gamma}.
\end{equation}
Both constants depend only on $\gamma$.
\end{mainthm}

A positive measure $\lambda$ on $\D$ is a Carleson measure for
$D_\gamma$ if $\int_\D |f|^2\dd\lambda\le C\|f\|_\gamma^2$ for all
analytic polynomials $f$. Stegenga's capacity criterion applies to
the measure in (4) throughout $0<\gamma\le1$ \cite{Stegenga}.
In the notation of \cite[\S5]{ARS} the exponent of the derivative
weight is $1-\gamma$. The test in (2) uses a different measure, on
the circle, constructed directly from the Taylor coefficients of $G_a$.

The proof has two parts. We first show that boundedness limits the
growth of the partial sums on sufficiently short intervals. This
leads to a comparison with convolution by the dyadic blocks of $G_a$.
Parseval's identity then gives a trace inequality on the circle, which
we test on two grids. The same comparison proves the Volterra criterion.

\subsection{How quickly can the partial sums double?}
It is useful to distinguish the size of an increase from the length
of the interval on which it occurs. For example, take $c_2=1-\eps$,
$0<\eps<1$, and $c_n=0$ at every other positive index.
Then $A_2/A_1=1/\eps$. The first two rows are those of the identity
and, for $n\ge2$,
\[
 (N_ax)_n=\eps x_n+(1-\eps)x_{n-2}.
\]
The two-step shift has norm $3^{\gamma/2}$ on $D_\gamma$, so these
operators are uniformly bounded. In particular $D_A$ cannot be bounded
in terms of $M$ alone. The following local estimate circumvents this
difficulty.

\begin{lemma}\label{doubling}
Suppose $0<\gamma\le1$ and $\|N_ap_J\|_\gamma\le M\|p_J\|_\gamma$
for all $J\ge1$. Put $\eta=(2^{3+\gamma}M^2)^{-1/\gamma}$.
Then $D_A<\infty$ and
\begin{align}
 A_{m+k}&<2A_m &&(m\ge1,\ 0\le k<\eta m),\label{localgrowth}\\
 \sum_{m\in I_j}c_m&\le 4/\eta &&(j\ge0).\label{localmass}
\end{align}
\end{lemma}
\begin{proof}
We have $M\ge1$ by testing on $1$. Suppose $A_{m+k}\ge2A_m$.
Then $k\ge1$, and for each $m+k\le n<m+2k$,
\[
 \widehat{N_ap_{2k}}(n)=1-\frac{A_{n-2k}}{A_n}
       \ge 1-\frac{A_m}{A_{m+k}}\ge\frac12 .
\]
These $k$ terms alone give
\[
 \frac14 k m^\gamma\le\|N_ap_{2k}\|_\gamma^2
       \le M^2\|p_{2k}\|_\gamma^2\le M^2(2k)^{1+\gamma}.
\]
Thus $k\ge\eta m$, which proves \eqref{localgrowth}.

For $n\ge4/\eta$, go from $n$ to $2n$ in steps of length
$\lfloor\eta n/2\rfloor$, shortening the last step if necessary.
At most $\lceil4/\eta\rceil$ steps are needed. By \eqref{localgrowth}
each increases the partial sum by a factor less than two. The finitely
many smaller $n$ give finite ratios, proving doubling.

To prove \eqref{localmass}, put $L=2^j$. Partition $[L,2L)$ into
$\lceil1/\eta\rceil$ equal half-open real intervals. If $u$ and $v$
are the first and last integers in a nonempty piece, then
$v-u<\eta L\le\eta u$. Thus
\[
 \sum_{m=u}^v c_m\le\frac{A_v-A_{u-1}}{A_u}<2 .
\]
Summing proves \eqref{localmass}, including when $\eta L<1$.
\end{proof}
\subsection{The block convolution identity}
For $j\ge0$, let $d_j$ agree with $c$ on $I_j$ and vanish elsewhere.
If $x$ is the Taylor coefficient vector of a polynomial $f$, then
$d_j*x$ is the coefficient vector of $f(z)\sum_{m\in I_j}c_m z^m$.
The star between sequences in this section denotes ordinary discrete convolution. We extend sequences by zero to $\Z$ when taking convolutions.
Parseval's identity on each block and summation of the nonnegative
terms give
\begin{equation}\label{U}
 U(x)^2=\sum_{j\ge0}2^{j\gamma}\|d_j*x\|_{\ell^2(\Z)}^2
 =\int_{\T}|f(e^{2\pi i\theta})|^2\dd\nu_{a,\gamma}(\theta).
\end{equation}

\begin{lemma}\label{block}
Let $0<\gamma\le1$ and let $x$ be the Taylor coefficient vector of a
polynomial with nonnegative coefficients. Then
\[
 \|N_ax\|_\gamma\lesssim_\gamma\|x\|_\gamma+U(x).
\]
If $N_a$ is bounded with norm $M$ on $D_\gamma$, then
\[
 U(x)\lesssim_\gamma M^{1+2/\gamma}\|x\|_\gamma .
\]
\end{lemma}
\begin{proof}
\emph{Bounding $\|N_ax\|_\gamma$ by $U(x)$ and $\|x\|_\gamma$.}
Write $n=m+k$ in \eqref{defN}. The constant coefficient is $x_0$.
For the terms with $m<k$, we have $m+k+1\le2(k+1)$ and
$A_{m+k}\ge A_k$. Also the coefficients $a_m/A_n$ in each row sum to
at most one on this region. Cauchy--Schwarz in each row, followed by
summation over $n$, therefore gives
\[
 \begin{aligned}
 &\sum_{n\ge1}(n+1)^\gamma
    \left(\sum_{\substack{m+k=n\\ m<k}}\frac{a_m}{A_n}x_k\right)^2\\
 &\qquad\le
 \sum_{k\ge1}x_k^2\sum_{0\le m<k}(m+k+1)^\gamma\frac{a_m}{A_{m+k}}\\
 &\qquad\le 2^\gamma\sum_{k\ge1}(k+1)^\gamma x_k^2
           \frac{A_{k-1}}{A_k}
 \le 2^\gamma\|x\|_\gamma^2 .
 \end{aligned}
\]

For $m\ge k$ and $n\ge1$, group the terms by the block $I_j$ containing
$m$. Since $2^j\le m\le n\le2m<2^{j+2}$ and $a_m/A_n\le c_m$,
the contribution from this block is at most $(d_j*x)(n)$ and can
occur only for $2^j\le n<2^{j+2}$. For a fixed $n$, at most two such
blocks occur. Cauchy--Schwarz over these blocks gives
\[
 \begin{aligned}
 &\sum_{n\ge1}(n+1)^\gamma
     \left(\sum_{\substack{m+k=n\\ m\ge k}}\frac{a_m}{A_n}x_k\right)^2\\
 &\qquad\le
   2\sum_{j\ge0}\sum_{2^j\le n<2^{j+2}}(n+1)^\gamma(d_j*x)(n)^2\\
 &\qquad\le
   2^{1+2\gamma}\sum_{j\ge0}2^{j\gamma}\|d_j*x\|_2^2
   =2^{1+2\gamma}U(x)^2 .
 \end{aligned}
\]
Including $x_0$ and using the triangle inequality proves the first
estimate.

\emph{The reverse estimate.}
Choose $\eta$ as in Lemma~\ref{doubling} with $M=\|N_a\|_\gamma$.
For each $j$ split $x$ at $\eta 2^j$ and denote by $x^{(j)}$ the
part with $k\ge\eta 2^j$. We estimate the two parts differently.

In $d_j*(x-x^{(j)})$ we have $k<\eta 2^j\le\eta m$. Hence
\[
 c_m=\frac{a_m}{A_{m+k}}\frac{A_{m+k}}{A_m}
       \le2\frac{a_m}{A_{m+k}}
\]
by \eqref{localgrowth}. For fixed $n=m+k$ each $m$ belongs to just one
$I_j$. The contributions are nonnegative, their sum is at most
$2(N_ax)_n$, and $2^{j\gamma}\le(n+1)^\gamma$ on each of them.
Squaring the sum therefore gives
\[
 \sum_{j\ge0}2^{j\gamma}\|d_j*(x-x^{(j)})\|_2^2
 \le 4\|N_ax\|_\gamma^2 .
\]
For the tails, \eqref{localmass} gives $\|d_j\|_1\le4/\eta$.
Young's inequality and a change of summation order yield
\begin{align*}
 \sum_{j\ge0}2^{j\gamma}\|d_j*x^{(j)}\|_2^2
 &\le16\eta^{-2}\sum_{j\ge0}2^{j\gamma}
                      \sum_{k\ge\eta2^j}x_k^2\\
 &=16\eta^{-2}\sum_{k\ge1}x_k^2\sum_{2^j\le k/\eta}2^{j\gamma}\\
 &\lesssim_\gamma \eta^{-2-\gamma}\|x\|_\gamma^2 .
\end{align*}
The last step uses $\gamma>0$. Combining the estimates in \eqref{U}
gives
\[
 U(x)^2\lesssim_\gamma (M^2+\eta^{-2-\gamma})\|x\|_\gamma^2
             \lesssim_\gamma M^{2+4/\gamma}\|x\|_\gamma^2 ,
\]
since $M\ge1$.
\end{proof}

Lemmas~\ref{doubling} and \ref{block} show that $N_a$ is bounded if and only if $\nu_{a,\gamma}$ satisfies the analytic trace inequality
\begin{equation}\label{trace}
 \int_\T |f|^2\dd\nu_{a,\gamma}\le C_{\rm an}\|f\|_\gamma^2
 \qquad(f\ \text{an analytic polynomial}).
\end{equation}
Indeed, boundedness gives the second estimate of Lemma~\ref{block}.
For complex coefficients use $|d_j*x|\le d_j*|x|$ in \eqref{U}.
Conversely, apply the first estimate to $|x|$ and use
$|(N_ax)_n|\le(N_a|x|)_n$. With the best constant in \eqref{trace}
we have proved $M^2\lesssim_\gamma1+C_{\rm an}
\lesssim_\gamma M^{2+4/\gamma}$.

\subsection{Quadratic testing on two grids}
We give the circle version of the trace argument of Kerman and
Sawyer \cite[Theorem~2.3]{KS}. For related Dirichlet-space criteria
see \cite{KSD}. The sum over all descendants of an arc is the
boundary counterpart of the tree condition of Arcozzi, Rochberg
and Sawyer \cite{ARS}. We include the details to explain the two
grids in \eqref{arctest} and the logarithmic kernel at $\gamma=1$.

\begin{proposition}\label{tracetesting}
For a finite positive measure $\nu\ll m$, the best constant in \eqref{trace}, with $\nu$ in place of $\nu_{a,\gamma}$, is comparable to $\ArcTest_\gamma(\nu)$, with constants depending only on $\gamma$.
\end{proposition}
\begin{proof}
First allow all trigonometric polynomials with squared Sobolev norm $\sum_{k\in\Z}(1+|k|)^\gamma|\widehat f(k)|^2$. The best trace constant $C_{\rm tr}$ satisfies $C_{\rm an}\le C_{\rm tr}\le2C_{\rm an}$. To see the upper bound, split into nonnegative and negative frequencies, conjugate the negative part, and apply the analytic inequality to both.

By Hilbert space duality, $C_{\rm tr}$ is the best constant in
\begin{equation}\label{dual}
 \sum_{k\in\Z}(1+|k|)^{-\gamma}|\widehat{g\nu}(k)|^2
 \le C_{\rm tr}\|g\|_{L^2(\nu)}^2 .
\end{equation}
This follows already by taking the supremum over polynomials with finitely many frequencies. The positive kernel with these Fourier coefficients has the representation
\[
 L_\gamma(t)=\frac1{\Gamma(\gamma)}\int_0^1(-\log r)^{\gamma-1}
 \frac{1-r^2}{|1-re^{2\pi it}|^2}\,dr .
\]
Indeed the Poisson kernel has $k$-th coefficient $r^{|k|}$, and the $r$-integral of this coefficient equals $\Gamma(\gamma)(1+|k|)^{-\gamma}$. At circular distance $d=\dist(t,\Z)>0$,
\begin{equation}\label{potential}
 L_\gamma(t)\asymp_\gamma
 \begin{cases}
 d^{\gamma-1}, &0<\gamma<1,\\
 1+\log(1/d), &\gamma=1.
 \end{cases}
\end{equation}
The integral up to $r=1/2$ is comparable to one, and the rest is comparable, with $u=1-r$, to $\int_0^{1/2}u^\gamma/(u^2+d^2)\,du$.

For $g\ge0$ the left side of \eqref{dual} equals $\iint L_\gamma(t-s)g(t)g(s)\dd\nu(t)\dd\nu(s)$. To justify the identity, first integrate only up to $r=1-\varepsilon$ and expand the Poisson kernel there. Monotone convergence applies to the truncated physical kernels and to their nonnegative Fourier coefficients. The truncated forms for complex $g$ are dominated by those for $|g|$ by positivity, so it suffices to estimate the forms for nonnegative $g$.

For $t\ne s$, \eqref{potential} is comparable to
\begin{equation}\label{grids}
 \sum_{u=0,1}\sum_{I\in\mathscr G_u}
 |I|^{\gamma-1}\one_I(t)\one_I(s).
\end{equation}
At scale $h=3^{-l}$ each grid supplies at most one common arc, and it can do so only for $h\ge d$. Conversely, for $h>2d$, the shorter arc between $s$ and $t$ lies in a cell of at least one grid. The two sets of grid boundaries are $h/2$ apart since $3^l$ is odd. Summing over these scales yields the power in \eqref{potential}, or the logarithm when $\gamma=1$. The full circle covers the largest distances. The diagonal has product measure zero because $\nu\ll m$.

We can therefore estimate the dual form by summing, for the two grids, the positive expressions
\[
 \sum_{I\in\mathscr G_u}|I|^{\gamma-1}
             \left|\int_I g\dd\nu\right|^2 .
\]
Taking $g=\one_Q$ and retaining $I\subseteq Q$ proves necessity of \eqref{arctest}. Conversely, set $\lambda_I=|I|^{\gamma-1}\nu(I)^2$. In either grid, $\sum_{I\subseteq Q}\lambda_I\le\ArcTest_\gamma(\nu)\nu(Q)$. For $g\ge0$ put $g_I=\nu(I)^{-1}\int_I g\dd\nu$ on positive-mass cells and zero elsewhere. At height $t>0$, the maximal cells with $g_I>t$ are disjoint, so
\[
 \sum_{I:\,g_I>t}\lambda_I\le\ArcTest_\gamma(\nu)\,\nu\{M_\nu g>t\},
 \qquad M_\nu g=\sup_{I\ni\cdot}g_I .
\]
Integration against $2t\,dt$ gives $\sum_I\lambda_I g_I^2\le\ArcTest_\gamma(\nu)\|M_\nu g\|_2^2$. For completeness, on any finite set of grid levels the same maximal cells give $t\nu\{M_\nu g>t\}\le\int_{\{M_\nu g>t\}}g\dd\nu$. Integration and Cauchy--Schwarz yield $\|M_\nu g\|_2^2\le2\int gM_\nu g\dd\nu\le2\|g\|_2\|M_\nu g\|_2$. Let the number of levels increase. This proves sufficiency and the comparison of constants.
\end{proof}

If $\nu_{a,\gamma}$ has infinite mass, the constant polynomial
already fails \eqref{trace}. Otherwise Proposition~\ref{tracetesting}
and Lemma~\ref{block} give the equivalence of (1) and (2) in
Theorem~\ref{dir} and the estimates in \eqref{quantitative}.

\smallskip\noindent
\textit{Why the reverse estimate need not be quadratic.}
Although we make no claim of optimality for $2+4/\gamma$, replacing
it by $2$ is impossible. Take a dyadic $L\ge2$ and prescribe $c_n=1/2$
for $1\le n<2L$ and $c_n=0$ for $n\ge2L$. For $n<2L$ we have
$|\widehat{N_a f}(n)|\le\|f\|_\gamma$, because every row takes a convex
combination of coefficients and $|\widehat f(k)|\le\|f\|_\gamma$. For $n\ge2L$ the transform agrees
with convolution by $(a_m/A_{2L-1})_{m<2L}$, a convex combination
of shifts of norm at most $(2L)^{\gamma/2}$. Hence
$M^2\lesssim_\gamma L^{1+\gamma}$.

Now put
\[
 h_L(z)=\sum_{k<L}(k+1)^{-\gamma}z^k,\qquad
 H_\gamma(L)=\|h_L\|_\gamma^2=\sum_{k=1}^L k^{-\gamma}.
\]
For $2^j=L$ and $3L/2\le n<2L$, all indices $0\le k<L/2$ satisfy
$L\le n-k<2L$. Thus the coefficient of degree $n$ in
$h_L(z)\sum_{m\in I_j}c_m z^m$ is at least
$H_\gamma(L/2)/2\ge H_\gamma(L)/4$. Retaining these $L/2$ coefficients
in \eqref{U} and dividing by $\|h_L\|_\gamma^2$ gives
\[
 \ArcTest_\gamma(\nu_{a,\gamma})
 \asymp_\gamma C_{\rm an}
 \gtrsim L^{1+\gamma}H_\gamma(L).
\]
Since $H_\gamma(L)\to\infty$, the ratio to $M^2$ is unbounded,
also at $\gamma=1$.

\subsection{The Volterra formulation}
Integration operators of this kind have been studied on Hardy
and Bergman spaces by Aleman and Siskakis \cite{ASH,ASB} and
on Dirichlet spaces by Galanopoulos, Girela and Pel\'aez \cite{GGP}.
We use the normalization $T_G f(z)=\int_0^z f(u)G'(u)\dd u$.
By \eqref{derivative} and $(T_{G_a}f)'=fG_a'$, conditions (3)
and (4) of Theorem~\ref{dir} are equivalent. To relate them to
$\N$, notice that the $n$th Taylor coefficient of $T_{G_a}f$
is $\sum_{m+k=n}(m/n)c_m x_k$ for $n>0$. The factor $m/n$
is at least $1/2$ when $m\ge k$.

\begin{proof}[Completion of the proof of Theorem~\ref{dir}]
On $m\ge k$, $m\ge1$, we have $a_m/A_n\le c_m\le2(m/n)c_m$. The part of $N_a$ with $m<k$ was bounded uniformly in Lemma~\ref{block}. Including the entry at zero proves $\|N_a\|_\gamma\lesssim_\gamma 1+\|T_{G_a}\|_\gamma$ by positivity.

Conversely, suppose $\|N_a\|_\gamma=M<\infty$. We can again take
$x\ge0$ by positivity. On $m\ge k$, $m\ge1$, we have
$(m/n)c_m\le c_m$. The estimate for this part in the first half
of the proof of Lemma~\ref{block} therefore applies without change
and gives a bound $C_\gamma U(x)$.

On $m<k$, geometric summation of \eqref{localmass} yields
$\sum_{1\le m\le l}mc_m\lesssim \eta^{-1}l$. The row sum of
$(m/n)c_m$ on this part is at most $n^{-1}\sum_{m\le n}mc_m$,
and the column sum at $k\ge1$ is at most $k^{-1}\sum_{m\le k}mc_m$.
Since $n<2k$, conjugating to unweighted $\ell^2$ increases each
entry by at most $2^{\gamma/2}$. Schur's test bounds this part
by $C_\gamma\eta^{-1}\|x\|_\gamma$. The two estimates and
Lemma~\ref{block} give $\|T_{G_a}\|_\gamma\lesssim_\gamma
M^{1+2/\gamma}$. This completes the proof.
\end{proof}

\subsection{The connection with fractional integration}
There is a second relation to Volterra operators when the reciprocals
of the partial sums are moments. For a radial weight $\omega$ with
moments $\omega_s=\int_0^1r^s\omega(r)\dd r$, Bellavita, Moreno,
Nikolaidis and Pel\'aez \cite{BMNP} consider the operator
$V_{\omega,g} f=I^\omega(fD^\omega g)$, where $I^\omega$ multiplies
coefficient $n$ by $\omega_{2n+1}$ and $D^\omega$ divides it by
the same number. In their setting,
\[
 \widehat{V_{\omega,G_a} f}(n)
   =\sum_{m+k=n}\frac{\omega_{2n+1}}{\omega_{2m+1}}c_m x_k .
\]
It follows that
\begin{equation}\label{momentidentity}
 N_a=V_{\omega,G_a}
 \quad\Longleftrightarrow\quad
 \frac{\omega_{2n+1}}{\omega_1}=\frac{a_0}{A_n}
                       \quad(n\ge0).
\end{equation}
For necessity compare the diagonal entries, using $c_0=1$.
For sufficiency substitute the moment ratios in the coefficient
formula. For instance, $\omega=1$ gives $A_n/a_0=n+1$, the
Ces\`aro case. If $A_\infty<\infty$ the identity is impossible,
since $\omega_{2n+1}\to0$ by dominated convergence. The equivalence
of boundedness in Theorem~\ref{dir} holds without a moment assumption.
\subsection{The algebra range}
\begin{proposition}\label{large}
For $\gamma>1$, the following conditions are equivalent.
\[
 N_a\in\mathcal B(D_\gamma),\qquad G_a\in D_\gamma,\qquad
 \sum_{n\ge0}(n+1)^\gamma a_n^2<\infty .
\]
Each implies $A_\infty:=\lim_{n\to\infty}A_n<\infty$.
\end{proposition}
\begin{proof}
The first condition implies the second by testing on $1$. From the second, Cauchy--Schwarz and $\sum (n+1)^{-\gamma}<\infty$ give $\sum c_n<\infty$. Hence $A_\infty=a_0\prod_{n\ge1}(1-c_n)^{-1}<\infty$, since $c_n<1$ for $n\ge1$ and $-\log(1-c_n)\le2c_n$ eventually. As $a_n=A_nc_n$, the third condition follows.

For the reverse implication $D_\gamma$ is an algebra under multiplication. Splitting the sum at $n/2$ gives
\[
 \sup_n\sum_{k=0}^n\frac{(n+1)^\gamma}{(k+1)^\gamma(n-k+1)^\gamma}
 \le 2^{\gamma+1}\sum_{k\ge0}(k+1)^{-\gamma}<\infty .
\]
Apply weighted Cauchy--Schwarz to the convolution at $n$ using the weight $((k+1)(n-k+1))^\gamma$. Summing over $n$ gives $\|fg\|_\gamma\lesssim_\gamma\|f\|_\gamma\|g\|_\gamma$. The third condition puts $\varphi(z)=\sum a_nz^n$ in this algebra. Multiplication by $\varphi$ followed by coefficientwise multiplication by $1/A_n$ yields $N_a$. The latter diagonal map has norm at most $1/a_0$.
\end{proof}

The same Volterra characterization therefore holds for \emph{every}
$\gamma>0$. For $\gamma>1$ one implication follows by testing
$T_{G_a}$ on $1$, since $T_{G_a}1=G_a-1$. Conversely, if $G_a\in D_\gamma$,
then multiplication by $G_a$ is bounded and its nonnegative matrix
dominates that of $T_{G_a}$ entry by entry.

\subsection{A consequence for the Hardy limit}
For comparing exponents we use one elementary observation. In unweighted $\ell^2$ coordinates the entries of $N_a$ are
\begin{equation}\label{ordered}
 \frac{a_{n-k}}{A_n}\left(\frac{n+1}{k+1}\right)^{\gamma/2},
 \qquad 0\le k\le n .
\end{equation}
They are nondecreasing in $\gamma$. By positivity, the set of exponents of boundedness for a fixed $a$ is downward closed.

In particular boundedness on any $D_\gamma$ with $\gamma>0$ implies
boundedness on $H^2$. By \cite[Theorem~1.1]{Hardy} and \eqref{limitintro},
it follows that $\sup_{\alpha>-1}\op{\N}<\infty$ for each fixed $p$.
The converse fails even when $\sum a_n<\infty$, as
Proposition~\ref{hi:column} below will show. Indeed that assumption alone
gives boundedness on $H^2$ by Young's inequality.

\section{Testing the kernel on subsets of the disk}\label{sec:geometry}

We return to $1<p<\infty$ and $\alpha>-1$. The idea of
Theorem~\ref{geometric} is to represent finitely many amplitudes by
the areas of small disks. To implement this we must first replace the
overlapping squares in \eqref{B} by disjoint regions. Recall that
$Q_I$ is the part of $S_I$ at boundary depth greater than $|I|/2$.
The $Q_I$ partition $\D$ up to null sets. Direct radial integration
gives
\[
 \mu(S_I)=|I|(2|I|-|I|^2)^\sigma,\qquad
 \mu_I:=\mu(Q_I)\asymp_\alpha\mu(S_I)\asymp_\alpha |I|^\beta .
\]
For $1<q<\infty$ set
\begin{equation}\label{W}
  \W_q(E)=\sum_I\mu_I\left(\frac{\mu(E\cap Q_I)}{\mu_I}\right)^q.
\end{equation}

\subsection{Projection and local averages}
Write $\langle g,h\rangle=\int g\bar h\dm$. The Bergman projection
$P=P_\alpha$ has kernel $(1-z\bar w)^{-\beta}$ and is bounded on
$L^q(\mu)$ for $1<q<\infty$. To prove this, fix $0<b<\sigma$. We have
\[
 \int_\D \frac{(1-|w|^2)^{-b}}{|1-z\bar w|^\beta}\dm(w)
             \lesssim_{\alpha,b}(1-|z|)^{-b}.
\]
Indeed $|1-z\bar w|<t$ lies in a box of size $O(t)$ and has
$(1-|w|^2)^{-b}\dm(w)$ mass $O(t^{\beta-b})$. Sum dyadically
from $1-|z|$ upwards. Schur's test now works with weight
$(1-|z|^2)^{-\eta}$, where $0<\eta<\sigma/\max(q,q')$.

To recall the argument, denote the absolute kernel by $P^+$ and
the weight by $h$. Then $P^+(h^{q'})\lesssim h^{q'}$ and
$(P^+)^*(h^q)\lesssim h^q$. Apply H\"older to the factors $h$ and
$|g|/h$ under the integral to get
\[
  (P^+|g|)^q\lesssim h^q P^+(|g|^q/h^q).
\]
Integration and the second estimate give $\|P^+|g|\|_q\lesssim\|g\|_q$.
The same proof applies to matrices with counting measure.
The moments in
\eqref{mom} give $Pf=f$ on polynomials and hence on $A^q_\alpha$.
In particular, for $g\in L^p(\mu)$,
\[
 \widehat{Pg}(k)=\frac{(\beta)_k}{k!}\int_\D \bar w^k g(w)\dd\mu(w).
\]
For any continuous linear map $T$ on $\mathcal H(\D)$ we have
\begin{equation}\label{repr}
    (TPg)(z)=\int_\D K_T(z,w)g(w)\dm(w),\qquad g\in L^p(\mu).
\end{equation}
Indeed, for $|u|\le r<1$ the Taylor series of $(1-u\bar w)^{-\beta}$
converges uniformly in $u$ and $w\in\D$. By continuity of $T$, the
images of these partial sums converge to $K_T(z,w)$ uniformly for
$z$ in a compact subdisk and $w\in\D$. The formula holds for the
partial sums by the coefficient identity above, and passing to the
limit proves \eqref{repr}. In particular $TPf=Tf$ for $f\in\A$.
The same projection gives Bergman duality for $q,q'$ by
extending a functional to $L^q$ and projecting its representative.
Indeed $\langle Pg,h\rangle=\langle g,Ph\rangle$ holds first for
bounded functions supported on compact subdisks by Fubini, and then
for $g\in L^q$, $h\in L^{q'}$ by density.

\begin{lemma}\label{density}
For $1<q<\infty$ one has
\begin{equation}\label{basic}
  \B_q(E)\asymp\W_q(E)\le\mu(E),\qquad
  \norm{P g}_{A^q_\alpha}\lesssim\W_q(E)^{1/q}
     \quad (|g|\le\ind_E).
\end{equation}
Here and below constants may depend on the indicated fixed
parameters.
\end{lemma}
\begin{proof}
Write $d_I=\mu(E\cap Q_I)/\mu_I$. Clearly
$\W_q\lesssim\B_q$. Decompose the average over $S_I$ by the
generation $j\ge0$ of descendants $J\subseteq I$. The sum of
$\mu_J/\mu(S_I)$ at generation $j$ is $O(2^{-j\sigma})$.
Weighted H\"older therefore gives
\[
 \sum_I\mu(S_I)\left(\sum_{J\subseteq I,\ |J|=2^{-j}|I|}
                   \frac{\mu_J d_J}{\mu(S_I)}\right)^q
       \lesssim 2^{-j\sigma(q-1)}\sum_J\mu_J d_J^q .
\]
Use Minkowski and sum the geometric series. The upper bound
$\W_q(E)\le\mu(E)$ follows from $d_I\le1$.

For analytic $h$ and $1<v<\infty$, submean gives
\begin{equation}\label{sampling}
     \sum_I\mu_I\sup_{Q_I}|h|^v
             \lesssim_{\alpha,v}\norm h_{A^v_\alpha}^v .
\end{equation}
In fact disks of radius $|I|/8$ centered in $Q_I$ lie in
enlargements of bounded overlap, since boundary depth is
comparable to $|I|$ there. Thus for $|g|\le\ind_E$,
\[
 |\langle P g,h\rangle|=|\langle g,h\rangle|
 \le\sum_I\mu_I d_I \sup_{Q_I}|h|
 \lesssim\W_q(E)^{1/q}\norm h_{A^{q'}_\alpha}.
\]
Duality proves the assertion.
\end{proof}

\subsection{From disks to finite sums of kernels}
The classical representation theorem of Coifman and Rochberg
\cite{CR} gives the relevant background. In the weighted formulation
of Zhao and Zhu \cite[Theorem~32]{ZZ}, take $n=1$ and $b=\alpha+2$.
The required inequality $b>1+(\alpha+1)/p$ holds for $p>1$.
The atoms on a suitable sequence of points $w$ are then
\[
  (1-|w|^2)^{\beta/p'}k_w^\alpha .
\]
This is exactly the normalization $\mu_I^{1/p'}k_w^\alpha$ up to
constants for $w\in Q_I$. Boundedness on finite sums of atoms
with an $\ell^p$ bound on their coefficients is therefore a familiar
criterion. Positive coefficients suffice by splitting real and
imaginary parts. We use the set formulation because one can change
the density powers in it and ask which ones still suffice for
N\"orlund matrices.

For comparison, Mitkovski and Wick \cite{MW} obtain sufficient
conditions using individual normalized kernels and their transforms.
Aleman, Pott and Reguera \cite{APR} study two-weight testing for
the maximal Bergman projection. Here the kernel may be complex and
the disks in a single test can occur at many different scales.
The following direct proof lets the centres vary freely, so no
choice of a sampling sequence is required.

\begin{proof}[Proof of Theorem~\ref{geometric}]
If $T$ is bounded on $\A$, then $\mathfrak m_T(E)=TP\ind_E$
by \eqref{repr}. Lemma~\ref{density} proves the necessary estimate
in \eqref{one}. Moreover, $E\mapsto\mathfrak m_T(E)$ is a countably
additive $\A$-valued measure by continuity of $TP:L^p(\mu)\to\A$.
Whenever $\mathfrak m_T(E)\in\A$, we have
\[
 \left|\int_F\mathfrak m_T(E)(z)\dm(z)\right|
    =|\langle\mathfrak m_T(E),P\ind_F\rangle|
    \lesssim \ap{\mathfrak m_T(E)}\W_{p'}(F)^{1/p'} .
\]
Consequently the scalar estimate follows from the one-set estimate,
even when both families of test sets have already been restricted.

Suppose the scalar inequality with $\W$ holds for the restricted
sets with constant $C$. Select finitely many distinct $Q_I$ and
choose $w_I\in Q_I^\circ$, $x_I>0$. For small $t>0$ take a disk
centered at $w_I$ of $\mu$-mass $t x_I\mu_I$ in each selected
region. All the disks fit for sufficiently small $t$. Their union
$E_t$ satisfies
\[
 \W_p(E_t)=t^p\sum_I\mu_I x_I^p .
\]
Independently choose $z_J\in Q_J^\circ$, $y_J>0$, and disks
forming $F_s$ of masses $s y_J\mu_J$. Divide the scalar inequality
by $st$ and let $s,t$ tend to zero. Continuity on compact subsets
gives
\begin{equation}\label{atomic}
 \left|\sum_{I,J}\mu_I\mu_J x_I y_J K_T(z_J,w_I)\right|
  \le C\left(\sum_I\mu_I x_I^p\right)^{1/p}
       \left(\sum_J\mu_J y_J^{p'}\right)^{1/p'} .
\end{equation}
Zero masses may be omitted. This limiting argument uses no
invariance of weighted area under translation.

For nonnegative compactly supported $g\in L^p(\mu)$ and
$h\in L^{p'}(\mu)$, put $x_I=\mu_I^{-1}\int_{Q_I}g\dm$ and
$y_J=\mu_J^{-1}\int_{Q_J}h\dm$. Only finitely many of these numbers
are nonzero. On the corresponding regions choose the points
independently, with laws $g\dm/(\mu_I x_I)$ and $h\dm/(\mu_J y_J)$,
respectively. The boundaries are null sets. In particular
\[
  \mu_I\mu_J x_I y_J\,\E K_T(z_J,w_I)
   =\int_{Q_J}\int_{Q_I}K_T(z,w)g(w)h(z)\dm(w)\dm(z).
\]
Sum this identity, take the modulus after averaging, and apply
\eqref{atomic}. Jensen's inequality for the averages $x_I,y_J$ gives
$|\langle TPg,h\rangle|\le C\norm g_p\norm h_{p'}$.
Splitting real and imaginary parts into positive and negative parts
gives the same bound up to an absolute factor for complex $g,h$.

Duality on each compact subdisk and exhaustion now yield
$\ap{TPg}\lesssim C\norm g_p$ for compactly supported $g$.
Approximation extends the estimate to $L^p(\mu)$, since the integral
in \eqref{repr} converges locally uniformly under $L^p$ approximation.
Restrict to $\A$, where $P$ is the identity.
\end{proof}

Equivalently, one can test $T$ on finite sums of Bergman kernels
with positive coefficients. In our normalization the estimate is
\begin{equation}\label{atomicnorm}
 \ap{\sum_I \mu_I x_I K_T(\cdot,w_I)}^p
 \lesssim\sum_I\mu_I x_I^p,\qquad x_I\ge0,\quad w_I\in Q_I^\circ .
\end{equation}
For necessity, divide $\mathfrak m_T(E_t)$ by $t$ in the proof
above and apply Fatou's lemma as $t\downarrow0$. Conversely,
apply \eqref{sampling} to the sum in \eqref{atomicnorm} and use
H\"older's inequality against the $y_J$ to obtain \eqref{atomic}.

We return to $T=N_a$ for the next result. Here positivity along
the diagonals of the matrix leads to a much smaller family of tests.

\subsection{A single nested family at exponent two}
\begin{corollary}\label{nestedcor}
Let $\Gamma_j=\{e^{2\pi i\theta}:0\le\theta<2^{-j}\}$ for $j\ge0$, with
$\Gamma_0=\T$. For every $\alpha>-1$ we have
\begin{equation}\label{nested}
  \norm{\N}_{A^2_\alpha\to A^2_\alpha}^2
    \asymp_\alpha \sup_{j\ge0}
       \frac{\norm{\mathfrak m_G(S_{\Gamma_j})}_{A^2_\alpha}^2}
            {\mu(S_{\Gamma_j})}.
\end{equation}
\end{corollary}
\begin{proof}
The integrals defining $\mathfrak m_G$ exist pointwise by
\eqref{K}. Necessity follows from \eqref{repr}. Write $C^2$
for the supremum. The full disk controls $\norm{\N 1}_{A^2_\alpha}$
by $C$. We deliberately put $1$ at an endpoint of the arc. This keeps
the imaginary parts of all its positive-frequency coefficients of
one sign. For dyadic $L\ge1$ choose $h=2^{-j}=1/(4L)$ and
$S=S_{\Gamma_j}$. Put $d_k=(\beta)_k/k!$. For $k\ge1$,
\[
  -\operatorname{Im}\widehat{P\ind_S}(k)
    =d_k\,\frac{1-\cos(2\pi kh)}{2\pi k}
          \int_{1-h}^1 r^k\,2\sigma r(1-r^2)^\alpha\dd r
    \ge0 .
\]
When $L\le k<2L$, one has $kh\in[1/4,1/2)$ and
$(1-h)^k\gtrsim1$. Thus the right side is at least
$c_\alpha d_k\mu(S)$. Nonnegativity of the matrix entries preserves
this coefficientwise inequality. Orthogonality therefore yields
\[
 \norm{\N\Big(\sum_{k=L}^{2L-1} d_kz^k\Big)}_{A^2_\alpha}
    \lesssim \mu(S)^{-1}\norm{\mathfrak m_G(S)}_{A^2_\alpha}
    \lesssim C L^{\beta/2}.
\]
For $0\le r<1$ the same bound on the block with coefficients
$d_k r^k$ gains the factor $r^L$. Summing over dyadic $L$ gives
\[
  \norm{\N\big((1-rz)^{-\beta}\big)}_{A^2_\alpha}
   \lesssim C\Big(1+\sum_L r^L L^{\beta/2}\Big)
   \lesssim C(1-r^2)^{-\beta/2}.
\]
In the last step split at $(1-r)^{-1}$ and bound the tail
using $r^L\le e^{-(1-r)L}$. This is precisely the normalized
radial kernel test of Corollary~\ref{radialtests}, proving \eqref{nested}.
\end{proof}

\subsection{What one nested family detects}\label{sec:levels}

For a general exponent we can still read information about the
first column from the squares in \eqref{nested}. We compare them
with an even simpler family, the kernel sections at real points
$r_L=1-1/L$ for dyadic $L\ge1$. Write
\begin{align*}
 \mathscr S_{p,\alpha}(a)
   &=\sup_{j\ge0}\frac{\ap{\mathfrak m_G(S_{\Gamma_j})}^p}
                              {\mu(S_{\Gamma_j})},\\
 \mathscr K_{p,\alpha}(a)
   &=\sup_{L\in\dy}
      \frac{\ap{\K(\cdot,r_L)}^p}{\ap{k_{r_L}^\alpha}^p}.
\end{align*}
Both tests include $G_a$, since $S_{\Gamma_0}=\D$ and $r_1=0$.
Although the squares meet the boundary, their integrals exist by
\eqref{generalK}. The estimate in \eqref{Gcondition} extends to them
under boundedness, by \eqref{repr} and Lemma~\ref{density}.

For each dyadic $L$ consider the set of indices
\[
  E_L=\{n\ge0:(2L)^{-1}<c_n\le L^{-1}\}.
\]
In each block $I(N)$ let $d_{N,L}$ be the length of the longest
interval of consecutive integers contained in $I(N)\cap E_L$.
Set $d_{N,L}=0$ if the intersection is empty. Define
\begin{equation}\label{lengthtest}
 \mathscr L_{p,\alpha}(a)=
   \sup_{L\in\dy}\sum_{\substack{N\in\dy\\N\ge L}}
     \left(\frac L N\right)^\sigma
     \left(\frac{d_{N,L}}{L}\right)^{p-1}.
\end{equation}
Thus a single length in each block is recorded for each size of
coefficient.

\begin{proposition}\label{lengthnecessary}
For every N\"orlund matrix and every fixed pair $(p,\alpha)$,
\[
  1+\mathscr L_{p,\alpha}(a)
    \lesssim_{p,\alpha}\min\{\mathscr S_{p,\alpha}(a),\mathscr K_{p,\alpha}(a)\},
  \qquad
  \max\{\mathscr S_{p,\alpha}(a),\mathscr K_{p,\alpha}(a)\}
    \lesssim_{p,\alpha}\normop^p .
\]
\end{proposition}
\begin{proof}
The upper estimates follow from boundedness of the Bergman projection
and \eqref{K}. Both tests are at least one since $G_a(0)=1$.

Fix $L\ge2$ dyadic. Let $S=S_{\Gamma_j}$ with $2^{-j}=1/(4L)$.
Use either of the functions
\[
  f=P\ind_S,\qquad f=L^{-\beta} k_{r_L}^\alpha .
\]
For the first, the computation in the proof of
Corollary~\ref{nestedcor} gives
$-\operatorname{Im}\widehat f(k)\ge0$ for every $k$, and
$-\operatorname{Im}\widehat f(k)\gtrsim_\alpha 1/L$ on $L\le k<2L$,
since $\mu(S)\asymp_\alpha L^{-\beta}$. For the second, the same
bounds hold for the real parts, since
$(\beta)_k/k!\asymp_\alpha(k+1)^\sigma$ and $r_L^{2L}\gtrsim1$.
Moreover
\[
   \ap{\N f}^p\lesssim_{p,\alpha} L^{-\beta}
       \begin{cases}
          \mathscr S_{p,\alpha}(a)&\text{in the first case},\\
          \mathscr K_{p,\alpha}(a)&\text{in the second case}.
       \end{cases}
\]
Here $\ap{k_{r_L}^\alpha}\lesssim L^{\beta/p'}$ follows by applying
\eqref{point} at exponent $p'$ and Bergman duality.

Suppose $d=d_{N,L}\ge4L$. Omit the first $2L$ indices of a longest
interval. On the remaining interval $J$, for $L\le k<2L$,
\[
  P_n(k)=c_{n-k}\prod_{i=n-k+1}^n(1-c_i)
        \ge \frac1{2L}(1-1/L)^{2L}\gtrsim\frac1L .
\]
Consequently the chosen component of $\widehat{\N f}(n)$ is at least
a constant times $1/L$ on $J$. No other term can decrease it.
Pair $\Delta_N\N f$ with $\sum_{n\in J}z^n$ on the circle. By
\eqref{dirnorm} the latter has $H^{p'}$ norm at most $C_p d^{1/p}$,
so
\[
  \hp{\Delta_N\N f}\gtrsim_{p,\alpha} d^{1-1/p}/L .
\]
For $L=1$ use $f=1$ in both tests. The same lower bound follows
directly from $c_n>1/2$ throughout the interval.

By \eqref{blocks}, summing the $p$th powers with weight $N^{-\sigma}$
and multiplying by $L^\beta$ controls the terms of
\eqref{lengthtest} with $d_{N,L}\ge4L$. The others sum to at most
$4^{p-1}\sum_{N\ge L}(L/N)^\sigma$, uniformly in $L$.
\end{proof}

The lengths also define a measure on the radius $[0,1)$.
Let $\delta_r$ be the unit point mass at $r$ and put
\begin{equation}\label{lengthmeasure}
  \lambda_{a,p,\alpha}
  =\sum_{L\in\dy}
      \left(\frac1{L^p}\sum_{\substack{N\in\dy\\N\ge L}}
            \frac{d_{N,L}^{\,p-1}}{N^\sigma}\right)\delta_{r_L}.
\end{equation}
Then $\mathscr L_{p,\alpha}(a)$ is the supremum of
$L^\beta\lambda_{a,p,\alpha}(\{r_L\})$. This quantity is comparable
to the best constant $C$ in
\[
 \int_\D |f|^p\dd\lambda_{a,p,\alpha}\le C\ap f^p .
\]
Indeed, test on $k_{r_L}^\alpha$ for necessity. Conversely, the disks
of centres $r_L$ and radii $1/(8L)$ are disjoint. The submean
inequality on each disk bounds $L^{-\beta}|f(r_L)|^p$ by a constant
times the integral of $|f|^p$ over that disk against $\mu_\alpha$.
This also follows from the classical Bergman embedding theorem
\cite[Theorem~50]{ZZ}. The measure in
\eqref{lengthmeasure} is determined by the first column and the
parameters of the space.

\subsection{When jumps are allowed in the first column}
We now give a condition under which each level can be represented
by its longest interval in a dyadic block.

\begin{theorem}\label{fewintervals}
Suppose each $I(N)$ can be partitioned into at most $B$ integer
intervals. On each interval $J$, either all $c_m$ vanish or
$J\subseteq E_L$ for some dyadic $L$. For $1<p<2$ suppose also that
on each such nonzero interval
\begin{equation}\label{localvariation}
     \sum_{m,m+1\in J}|c_{m+1}-c_m|\le B/L .
\end{equation}
Then
\begin{equation}\label{reduced}
 \normop^p\asymp \mathscr S_{p,\alpha}(a)
    \asymp\mathscr K_{p,\alpha}(a)
    \asymp 1+\mathscr L_{p,\alpha}(a),
\end{equation}
with constants depending only on $p,\alpha,B$. In particular,
boundedness is equivalent to the Carleson measure condition for
$\lambda_{a,p,\alpha}$.
\end{theorem}

For example, the hypotheses hold for all $p$ when $c_m$ is constant
on a bounded number of intervals in each dyadic block. Successive
constants may change in either direction. For $p\ge2$ even the
arrangement of the coefficients within a single level is unrestricted.
The appendix proves \eqref{reduced} for every nonincreasing first
column, which may pass through arbitrarily many levels in one block.

We need one estimate for a consecutive group of shifts $m=n-k$.
Write $f_K=\Delta_K f$ and
\[
  \rho_{m,k}=\frac{a_m}{A_{m+k}}=c_m\prod_{i=1}^{k}(1-c_{m+i}).
\]

\begin{lemma}\label{mainpiece}
Let $J$ be a finite integer interval and $K,L$ dyadic.
Assume $c_m\le1/L$ throughout $J+[0,2K]$, and if $K>L$ assume
also $c_m>1/(2L)$ there. For $1<p<2$ suppose the total variation
of $c$ on this enlarged interval is at most $B/L$. Then
\begin{equation}\label{mainbound}
 \left\|\sum_{m\in J}z^m\sum_{k\in I(K)}
       \rho_{m,k}\widehat f_K(k)z^k\right\|_{H^p}
 \lesssim_{p,B}\frac{e^{-K/(8L)}}{L}
      K^{1/p}|J|^{1-1/p}\hp{f_K}.
\end{equation}
\end{lemma}
\begin{proof}
Put $k_0=\min I(K)$, $k_1=\max I(K)$ and
$F_t=\sum_{k=k_0}^t\widehat f_K(k)z^k$. Summing by parts in $k$
writes the inner sum as
\[
  \rho_{m,k_1}F_{k_1}
   +\sum_{t=k_0}^{k_1-1}\rho_{m,t}c_{m+t+1} F_t .
\]
By H\"older's inequality and \eqref{dirnorm},
$\|F_t\|_\infty\lesssim_p K^{1/p}\hp{f_K}$.
It remains to bound the $H^p$ norms of the polynomials in $m$
multiplying these partial sums.

For $k_0\le t\le k_1$, write $b_m=\prod_{i=1}^t(1-c_{m+i})$.
Then $\sup_{m\in J}b_m\lesssim e^{-K/(4L)}$. For $K\le L$
this follows from $b_m\le1$, and otherwise every factor is at most
$1-1/(2L)$ and $t\ge K$. For $p\ge2$ the Hausdorff--Young
inequality gives
\[
   \left\|\sum_{m\in J}u_m z^m\right\|_{H^p}
        \le |J|^{1-1/p}\sup_{m\in J}|u_m| .
\]
Use this first with $u_m=c_m b_m$ and then with
$u_m=c_m b_m c_{m+t+1}$ for $t<k_1$. The sum of the resulting
bounds, apart from $|J|^{1-1/p}$, is at most
$C(L^{-1}+KL^{-2})e^{-K/(4L)}\lesssim L^{-1}e^{-K/(8L)}$.

For $1<p<2$ the same conclusion follows by controlling variation.
Write $V_J(u)$ for the supremum of $|u_m|$ plus its total variation
on $J$. Summation by parts in $m$ and \eqref{dirnorm} give the
preceding polynomial estimate with $V_J(u)$ in place of the supremum.
To estimate $V_J(b)$, compare the products for $m$ and $m+1$ one
factor at a time. Each remaining product of $t-1$ factors is at most
$C e^{-K/(4L)}$ if $K>L$, and this bound also holds when $K\le L$.
For $t\ge1$ it follows that
\[
 \sum_{m,m+1\in J}|b_{m+1}-b_m|
   \lesssim e^{-K/(4L)}
      \sum_{i=1}^t\sum_{m,m+1\in J}|c_{m+i+1}-c_{m+i}|
   \le C e^{-K/(4L)}tB/L .
\]
For $t=0$ the variation is zero. Since $V_J(uv)\le V_J(u)V_J(v)$,
the sum of the variations including suprema for the scalar factors
above is at most
\[
 C_B(L^{-1}+KL^{-2})(1+K/L)e^{-K/(4L)}
     \lesssim_B L^{-1}e^{-K/(8L)} .
\]
Multiplying by the bound for $F_t$ proves \eqref{mainbound}.
\end{proof}

\begin{proof}[Proof of Theorem~\ref{fewintervals}]
By Proposition~\ref{lengthnecessary} we need only bound the operator
in terms of \eqref{lengthtest}. Consider $\Delta_N\N f_K$. For $K>N$
it vanishes, and for $K\le N<8K$ it is bounded in $H^p$ by
$C_p\hp{f_K}$ by \eqref{key}.

Suppose $N\ge8K$. The only shifts $m=n-k$ that contribute lie in
$I(N/2)\cup I(N)$. Fix $M=N/2$ or $M=N$ and consider one nonzero
interval of the partition of $I(M)$, at level $L$. Set aside the
last $2K$ indices, or the whole interval if it is shorter. For each
such shift, the multiplier $\rho_{m,k}$ decreases in $k$ and hence
has norm at most $C_p\rho_{m,K-1}$ on $I(K)$. On any $K$ consecutive
shifts the sum of $\rho_{m,K-1}$ is at most one by the argument
after \eqref{S}. Thus the indices set aside contribute at most
$C_p\hp{f_K}$ per interval.

On the remaining interval apply Lemma~\ref{mainpiece}, followed by
$\Delta_N$. When $L>M$, the factor $K^{1/p}|I(M)|^{1-1/p}/L$
is at most one. All terms bounded so far by $C_{p,B}\hp{f_K}$
are summable after normalization. Indeed, putting
$x_K=K^{-\sigma/p}\hp{f_K}$, their contribution to
$N^{-\sigma/p}\hp{\Delta_N\N f}$ is at most a constant times
$\sum_{K\le N}(K/N)^{\sigma/p}x_K$. This is a summable convolution
on the dyadic indices.

For $L\le M$ use the length bound $d_{M,L}$ in \eqref{mainbound}.
After summing in $K$, the contribution of the chosen interval is
at most a constant times
\[
 \left(\frac L M\right)^{\sigma/p}
 \left(\frac{d_{M,L}}L\right)^{1-1/p} y_L,
 \qquad
 y_L=\sum_K (K/L)^{\beta/p}e^{-K/(8L)}x_K .
\]
The exponents follow from $\beta=\sigma+1$. The convolution defining
$y_L$ gives $\|y\|_{\ell^p}\lesssim_{p,\alpha}\|x\|_{\ell^p}$.
There are at most $2B$ intervals for each $N$, and each $M$ occurs
for only two values of $N$. Taking $p$th powers and summing therefore
bounds the remaining contribution by a constant times
\[
 \sum_L y_L^p\sum_{M\ge L}
   (L/M)^\sigma (d_{M,L}/L)^{p-1}
 \le \mathscr L_{p,\alpha}(a)\|y\|_{\ell^p}^p .
\]
Here all sums in $K,L,M,N$ are dyadic. Apply \eqref{blocks} to
finish the proof.
\end{proof}

In particular, under the hypotheses of Theorem~\ref{fewintervals},
one can check \eqref{Gcondition} just on $E=S_{\Gamma_j}$.
Indeed, the term $I=\Gamma_j$ in \eqref{B} and Lemma~\ref{density}
give $\B_p(S_{\Gamma_j})\asymp\mu(S_{\Gamma_j})$.
Thus the estimate on this family implies the full disk test by
\eqref{reduced} and Corollary~\ref{Gtest}.

\begin{example}[Intervals of constant height]\label{burst}
For each dyadic $N\ge2$ choose an integer $0\le \ell_N\le N$. Set $c_n=1/2$
on $[N,N+\ell_N)$ and $c_n=0$ at the remaining positive indices.
As always $c_0=1$, and \eqref{hi:rec} recovers the weights.
Only $L=2$ occurs at positive indices. Theorem~\ref{fewintervals}
gives
\[
   \normop^p\asymp_{p,\alpha}
     1+\sum_{\substack{N\in\dy\\N\ge2}}\frac{\ell_N^{p-1}}{N^{\alpha+1}} .
\]
Thus $\ell_N=\lfloor N^\theta\rfloor$, $0<\theta<1$, gives
boundedness precisely for $\alpha+1>\theta(p-1)$. At equality
one can obtain boundedness by taking
$\ell_N=\lfloor N^\theta/(1+\log N)^b\rfloor$ with $b>1/(p-1)$.
Here the first column alone already gives the same test by
\eqref{blocks} and \eqref{dirnorm}.
\end{example}

\begin{example}[Why the smaller squares matter]
Testing on the whole disk only asks whether $G_a\in\A$.
Fix $0<\sigma\le p-1$. Set $c_1=1/2$ and let $c_n=1/L_N$ on each
$I(N)$, $N\ge2$, with $L_N\ge2$ dyadic. By \eqref{blocks} and
\eqref{dirnorm},
\[
  \ap{G_a}^p\asymp_{p,\alpha}
    1+\sum_{N\ge2}N^{p-1-\sigma}L_N^{-p},
\]
where $N$ runs over dyadic integers. If $\sigma<p-1$, choose
$L_N\asymp N^\eta$ with $(p-1-\sigma)/p<\eta<1$.
This series converges, but the single term at $L=L_N$ in
\eqref{lengthtest} equals $(N/L_N)^{p-1-\sigma}$ for all large
$N$ and tends to infinity.

If $\sigma=p-1$, group the successive dyadic integers
$2,4,8,\ldots$ into runs of lengths $1,2,3,\ldots$ and put $L_N=2^j$
on the $j$th run. Then $\sum_{j\ge1}j2^{-jp}<\infty$, while the sum
at $L=2^j$ in \eqref{lengthtest} is at least $j$, since $N\ge2^j$
throughout that run. Thus in both cases $G_a\in\A$, but the nested
square test and the radial kernel test both fail by
Proposition~\ref{lengthnecessary}.
\end{example}

\smallskip\noindent
\textit{Limits of the length test.}
To see why fragmentation matters, set $c_n=1/2$ at positive even
indices and $c_n=0$ at odd indices. Every $d_{N,L}$ is at most one,
so \eqref{lengthtest} is finite for every pair. But
$G_a(z)=1+z^2/(2(1-z^2))$ lies outside $\A$ when $\sigma\le p-1$,
by \eqref{blocks} applied to the even powers.

For $1<p<2$ the variation hypothesis cannot simply be dropped.
In the Rudin--Shapiro construction of Section~\ref{sec:scale} take
$c_{N+k}=3/8+\widehat R_h(k)/16$ for $N=2^h$ and $0\le k<N$.
All positive indices belong to $E_2$. Thus \eqref{lengthtest} is
finite for $\sigma>p-1$, while the same estimate
$\|Q_NG_a\|_{H^p}\gtrsim_p\sqrt N$ shows that $G_a\notin\A$ for
$\sigma\le p/2$. This gives a failure on the whole interval
$p-1<\sigma\le p/2$ even with a single level in each positive block.
\subsection{Compactness and the essential norm}\label{sec:compact}
The essential norm is the distance in operator norm to the compact
operators. The sufficiency proof of Theorem~\ref{geometric} localizes
in the variable $w$, which gives a boundary formula valid for the
same general class of operators.

\begin{proposition}\label{compact}
Let $T$ be as in Theorem~\ref{geometric} and bounded on $\A$.
For $\Omega_j=\{|w|\ge1-2^{-j}\}$ we have
\begin{equation}\label{essential}
   \norm{T}_{\rm ess}^{\,p}\asymp_{p,\alpha}
    \lim_{j\to\infty}\ \sup_{E\subset\Omega_j}
      \frac{\ap{\mathfrak m_T(E)}^p}{\B_p(E)} .
\end{equation}
In particular compactness is equivalent to vanishing of this
quantity. The small disks of Theorem~\ref{geometric} suffice.
\end{proposition}
\begin{proof}
Let $M_j$ denote multiplication by $\ind_{\Omega_j}$. Up to null
sets, $\Omega_j$ is the union of the regions with $|I|\le 2^{-j}$.
The converse argument for \eqref{one} restricted to these regions
in the variable $w$ bounds $\norm{TP M_j}_{p\to p}$ by a constant
times the indicated supremum to the power $1/p$. The test regions in the $z$ variable remain unrestricted.
The operator $P(I-M_j)$ is compact, since the Bergman kernel can
be approximated uniformly by its Taylor polynomials on
$\D\times\{|w|\le1-2^{-j}\}$. Thus $TP(I-M_j)$ is compact.
On $\A$ it differs from $T$ by $-TPM_j$, proving one inequality.

For the other direction the family $P\ind_E/\W_p(E)^{1/p}$ is
bounded and tends weakly to zero uniformly as $E$ moves into
$\Omega_j$. Indeed, in the proof of \eqref{sampling} and
\eqref{basic} the dual bound now contains only the tail
$(\sum_{|I|\le2^{-j}}\mu_I\sup_{Q_I}|h|^{p'})^{1/p'}$,
which tends to zero for each fixed $h\in A^{p'}_\alpha$.
Every compact operator sends this family to zero uniformly in norm.
Subtract any compact operator from $T$ and use \eqref{basic} to obtain
the reverse inequality in \eqref{essential}.
\end{proof}

For N\"orlund matrices compactness often has a scalar characterization.
Following the terminology of \cite{BGT}, we call the partial sums
\emph{rapidly varying} if
\begin{equation}\label{rapid}
 \lim_{n\to\infty} A_n/A_{\lfloor tn\rfloor}=0
                 \qquad\text{for every }t>1.
\end{equation}

\begin{proposition}\label{interior}
If $\N$ is compact on $\A$, then $\sigma>p-1$ and \eqref{rapid}
holds. For $\sigma>\sigma_c(p,a)$, condition \eqref{rapid} suffices.
In particular some nonnegative N\"orlund matrix is compact on $\A$
if and only if $\alpha>p-2$.
\end{proposition}
\begin{proof}
Bounded sequences in $\A$ tending to zero locally uniformly are
weakly null. Indeed one can extend a functional to $L^p(\mu)$ and
approximate its $L^{p'}$ representative by bounded functions of
compact support.

If $\sigma\le p-1$, \eqref{blocks} and \eqref{dirnorm} give
\[
  \ap{p_{2^j}}^p\asymp 1+\sum_{h=1}^{j-1}2^{h(p-1-\sigma)}
      \longrightarrow\infty .
\]
The normalized polynomials are weakly null. But $S_L\N p_L=p_L$
by the row sums, so uniform boundedness of $S_L$ rules out compactness.

If \eqref{rapid} fails, take $0<\eps\le1$ and arbitrarily large $n$
with $A_n/A_{\lfloor(1+\eps)n\rfloor}\ge c>0$. Let $f_n$ have
coefficients one on $[\lceil\eps n/2\rceil,2n]$ and zero elsewhere.
By \eqref{blocks} and \eqref{dirnorm},
$\ap{f_n}\asymp_{\eps,p,\alpha} n^{1-\beta/p}$, since these indices
meet a bounded number of comparable blocks and one intersection
has length comparable to $n$. For every integer
$s\in[(1+\eps/2)n,(1+\eps)n]$, the shifts $0\le m\le n$
give $\widehat{\N f_n}(s)\ge A_n/A_s\ge c$. Thus
$(\N f_n)(1-1/n)\gtrsim n$ by positivity. By \eqref{point},
$\ap{\N f_n}\gtrsim n^{1-\beta/p}$. This contradicts compactness
on the normalized polynomials, which converge locally uniformly to zero.

For sufficiency choose $\sigma_c<\sigma_0<\sigma$.
Consider the contribution of the block pairs $K,2^hK$ at a fixed
separation $h\ge0$. By \eqref{blocks} its operator norm on $\A$ is
at most $C 2^{-h\sigma/p}\Lambda_h(p,a)$. Boundedness at $\sigma_0$
gives an upper bound $C'2^{-h(\sigma-\sigma_0)/p}$, summable in $h$.
It remains to show that each fixed separation gives a compact map.

For every fixed integer $R\ge1$, \eqref{rapid} implies
$S_a(K,R)\to0$ as $K\to\infty$. Split $0\le m<RK$ into $O(R)$
intervals $[u,v]$ of length at most $\lfloor K/2\rfloor$.
The mass of each is at most $A_v/A_{u+K-1}$, which tends to zero
because $u+K-1\ge v+K/2$ and $v<RK$. For bounded $v$ use
$A_n\to\infty$. Apply \eqref{key} with $R=2^{h+1}$ and then
\eqref{blocks}. The norm of the part with $K\ge M$ tends to zero
as $M\to\infty$. The remaining blocks give a finite-rank operator.
Summing the compact contributions in norm proves sufficiency.

Finally, for $c_n=1/2$ at all positive indices the formula in
Section~\ref{sec:scale} gives $\sigma_c=p-1$, and $A_n=2^n$
satisfies \eqref{rapid}. This proves the existence assertion.
\end{proof}

At $\sigma=\sigma_c(p,a)>0$ the essential norm formula
\eqref{essential} still applies whenever $N_a$ is bounded.
Proposition~\ref{interior} rules out compactness if $\sigma_c\le p-1$.
It leaves open whether rapid variation suffices at a bounded critical
weight $\sigma_c>p-1$. By Theorem~\ref{th:automatic} this last case
can arise only for $1<p<2$.
\begin{corollary}\label{hi:compact}
On the entire Hilbert scale, $\N$ is compact on $D_\gamma$ if and
only if $\gamma<-1$ and \eqref{rapid} holds.
\end{corollary}
\begin{proof}
For $\gamma<0$ use $p=2$, $\sigma=-\gamma$ and
$\sigma_c(2,a)\le1$. For $\gamma\ge0$, the normalized polynomials
$p_L/\|p_L\|_\gamma$ are weakly null by coefficientwise convergence
and density of polynomials. Orthogonality and $S_L\N p_L=p_L$
give $\|\N p_L\|_\gamma\ge\|p_L\|_\gamma$.
\end{proof}

\Needspace{24\baselineskip}
\section{Sharpness of the density powers}\label{sec:sharp}

The nested squares in the Hilbert case suggest a natural question.
Could one dispense with small densities in Theorem~\ref{geometric}
by testing more sets, perhaps also testing in the opposite direction?
To state the answer write $K^\dagger(w,z)=\overline{K(z,w)}$.
This notation makes sense before we know whether the operator is bounded.

\begin{mainthm}\label{sharp}
Fix $1<p<\infty$, $p\ne2$ and $0<\sigma\le\max(p/2,p-1)$.
For $q=p,p'$ prescribe functions $\phi_q:[0,1]\to[0,\infty)$
with $\phi_q(0)=0$ and
\begin{equation}\label{gauge}
    \phi_q(t)\ge t^q,\qquad
     \lim_{t\downarrow0}\frac{\phi_q(t)}{t^q}=\infty .
\end{equation}
Write $\W_{\phi_q}$ for \eqref{W} with $t^q$ replaced by
$\phi_q(t)$. There is a nonnegative N\"orlund sequence, depending
on the pair and the gauges, for which $\N$ is unbounded on $\A$
and yet
\begin{align}
 \left\|\int_E K(\cdot,w)\dm(w)\right\|_{A^p_\alpha}^p
       &\lesssim\W_{\phi_p}(E),\label{r1}\\
 \left\|\int_F K^\dagger(\cdot,z)\dm(z)\right\|_{A^{p'}_\alpha}^{p'}
       &\lesssim\W_{\phi_{p'}}(F).\label{r2}
\end{align}
These estimates apply to all relatively compact measurable sets.
In particular one can take both costs to be weighted area
$\mu(E),\mu(F)$, in which case they hold for all measurable sets.
\end{mainthm}

The mechanism behind the examples is visible in a single row.
A large increase of $A_n$ followed by a stretch of constant values
makes the next rows copy an initial segment of the Taylor series, with
arbitrarily small error. Above two, we arrange these copies to add
near $1$. Below two, we split the increase between two consecutive
indices. Varying the ratio introduces signs in a difference of two
translates, although all matrix entries remain nonnegative.

\subsection{Selecting the scales}
For $1<q<\infty$ put $s_q=\sigma/q$. We shall use two estimates
in addition to \eqref{blocks},
\begin{align}
  |\langle g_N,h\rangle|
      &\lesssim N^{-\sigma}\norm{g_N}_{H^p}
                             \norm{\Delta_N h}_{H^{p'}},
       \quad \Delta_N g_N=g_N,\label{blockdual}\\
  \hp{W(z^L)u(z)}&\lesssim\hp W\hp u,\qquad \deg u<L.\label{fold}
\end{align}
For \eqref{blockdual}, the monomial moments in \eqref{mom} are decreasing
and $O(N^{-\sigma})$ on the block. Use the multiplier estimate of
Section~\ref{sec:scale} and H\"older's inequality on the circle.
For \eqref{fold}, the change of variable $\zeta\mapsto\zeta^L$
gives the mean of $|u|^p$ on a rotated grid of $L$ points.
This is at most $C_p\hp u^p$ by the Marcinkiewicz--Zygmund
inequality \cite{Zygmund,MZ}.

The next lemma turns a sum of $q$th powers into a sum of first powers
on a sufficiently sparse sequence. It is the only step that uses the
strict enlargement in \eqref{gauge}.

\begin{lemma}\label{select}
Let $\phi$ satisfy \eqref{gauge} for exponent $q$ and put
$D_E=\W_\phi(E)$. For $g=P\ind_E$ and dyadic $L\ge2$ define
\[
  b_L(g)=L^{-s_q}
           \left(\norm{S_Lg}_{H^q}+\norm{\Delta_Lg}_{H^q}\right).
\]
There are increasingly large dyadic integers $L_i$ such that
\begin{equation}\label{sum}
      \sum_i b_{L_i}(P\ind_E)\lesssim D_E^{1/q}
\end{equation}
for every $E$ with finite cost. Each next $L_i$ may be required
to exceed any prescribed finite bound based on the earlier choices.
\end{lemma}
\begin{proof}
For $0<D_E<\infty$ set $a_L(E)=b_L(P\ind_E)/D_E^{1/q}$.
By \eqref{blocks}, \eqref{basic} and summing the earlier blocks
with geometric weights $(F/L)^{s_q}$ we have
$\sup_{L,E}a_L(E)<\infty$. Two uniform limits are useful.

First, for fixed $L$ one has $a_L(E)\to0$ as $D_E\to0$.
Indeed each of the finitely many Taylor coefficients is bounded
by $C_L\mu(E)$ by the projection formula. Given $M>1$, take
$\tau>0$ with $\phi(t)\ge M^q t^q$ for $0<t<\tau$.
Decomposing the densities $d_I=\mu(E\cap Q_I)/\mu_I$ at $\tau$ gives
\[
 \mu(E)=\sum_I\mu_I d_I
          \le M^{-1}D_E^{1/q}+\tau^{1-q}D_E .
\]
Let $D_E\to0$ and then $M\to\infty$.

Second, for each $\delta>0$ one has
$\sup_{D_E\ge\delta}a_L(E)\to0$ as $L\to\infty$. Apply the
uniform estimate for $b_L$ at any fixed $v>q$ with the ordinary
$A^v_\alpha$ norm of $P\ind_E$ bounded by a constant. Since
$\norm{\cdot}_{H^q}\le\norm{\cdot}_{H^v}$ this gives
$b_L(P\ind_E)\lesssim L^{-\sigma(1/q-1/v)}$.

Start with $\delta_0=1$. At step $i$ choose $L_i$ so large
that $a_{L_i}\le2^{-i}$ when $D_E\ge\delta_{i-1}$, and then
$0<\delta_i<\delta_{i-1}/2$ so that the same holds when
$D_E\le\delta_i$. The exceptional intervals are disjoint.
For each set at most one term requires the uniform bound. This
proves \eqref{sum} and the freedom in the choices.
\end{proof}

\subsection{What each stage must achieve}
Write $s=\sigma/p$ and $\theta=\beta/p=s+1/p$. The two applications
of Lemma~\ref{select} concern different scales. First select a finite
list $\mathcal L$ of dyadic lengths $L$ for $(p,\phi_p)$.
These are the lengths of the Taylor polynomials $S_L f$ that will
be copied. Then select $H$ dyadic integers $N$ for $(p',\phi_{p'})$,
where $H\ge(\#\mathcal L)^p$. These mark the beginnings of the
intervals on which the copies will appear. Continue both selections
through all stages, retaining the thresholds of each selection.

Each interval beginning at $N$ is contained in $[N,2N)$.
Take the first $N>8$ and every later $N$ at least four times the
end of the preceding interval. At a new stage all the lengths $L$
are larger than eight times the preceding endpoint. All of these
separation requirements are permitted by Lemma~\ref{select}.

Let $\mathcal V_N f$ denote the polynomial on the interval beginning
at $N$. We require
\begin{equation}\label{goal}
   N^{-s}\hp{\mathcal V_N f}\lesssim H^{-1/p}
                 \sum_{L\in\mathcal L}L^{-s}\hp{S_L f}.
\end{equation}
We also construct one polynomial $f$ for the whole stage such that
\begin{equation}\label{gainstage}
 \frac{\sum_{N\ {\rm in\ stage}} N^{-\sigma}\hp{\mathcal V_N f}^p}
      {\ap f^p}\ \longrightarrow\infty
\end{equation}
as the stages progress. The constant in \eqref{goal} is independent
of the stage. At each step we must retain freedom to take $L$ or $N$
arbitrarily large.

For $f=P\ind_E$ the sum on the right of \eqref{goal} is controlled
by \eqref{sum}. For general $f$ we need a uniform bound only on each
separate interval, since the adjoint estimate will use \eqref{sum}
at the scales $N$. The polynomial in \eqref{gainstage} must be the
same for all $H$ intervals in the stage.

\subsection{Above two. Addition on a short arc}\label{sec:above}
Here $p>2$ and $\theta\le1$. Let $m\to\infty$
through the stages. Pick the $m$ lengths in increasing order
and write them in reverse as $L_1>\dots>L_m\ge4$. Put
\[
 T=2L_1,\quad t_i=T/L_i,\quad
 Z=\sum_{i=1}^m t_i^{\theta-1},\quad
 \pi_i=t_i^{\theta-1}/Z .
\]
Then $t_1=2$ and $t_{i+1}\ge2t_i$. If $\theta<1$ we have
$Z\asymp_{p,\alpha}1$, and otherwise $Z=m$.

Use $B$ successive intervals of length $T$ in $[N,N+BT)$
with $B$ dyadic and $N=RBT$, $R\ge1$ dyadic.
Give each interval $b=0,\ldots,B-1$ a label $i$ and partition
it into $t_i$ pieces of length $L_i$. On each piece starting at
$u$ put $z^u S_{L_i}f$. Thus
\[
   \mathcal V_N f=z^N\sum_{i=1}^m W_i(z^{L_i})S_{L_i}f,\qquad
   W_i(z)=p_{t_i}(z)\sum_{b:\,{\rm label}(b)=i}z^{bt_i}.
\]
For every sufficiently large dyadic $B$, the labels can be chosen
so that their counts $n_i$ and polynomials satisfy
\begin{equation}\label{labels}
     n_i\ge B\pi_i/2,\qquad
     \hp{W_i}\lesssim_p\pi_i(Bt_i)^{1-1/p}.
\end{equation}
Choose the labels independently, assigning label $i$ with probability
$\pi_i$. For a fixed $i$ write $\xi_b=\ind_{\{\mathrm{label}(b)=i\}}-\pi_i$.
Then $\E W_i=\pi_i p_{Bt_i}$ and
\[
 W_i(z)-\E W_i(z)=p_{t_i}(z)\sum_{b=0}^{B-1}\xi_b z^{bt_i}.
\]
Fix an integer $k$ with $2k\ge p$. On expanding the $2k$th power
of the modulus of the sum, any index appearing once gives zero
expectation by centering and independence. Each surviving term
therefore involves at most $k$ distinct indices. There are at most
$C_k B^k$ such terms, each of modulus at most one for $z\in\T$.
By comparison of moments, $|p_{t_i}|\le t_i$ and Fubini, we obtain
\[
 \frac{\E\hp{W_i-\E W_i}^p}{\pi_i^p(Bt_i)^{p-1}}
 \lesssim_p \frac{t_i}{\pi_i^p}B^{1-p/2}\longrightarrow0.
\]
Here the finite list of lengths is already fixed. Markov's inequality
shows that the probability of
$\hp{W_i-\E W_i}>\pi_i(Bt_i)^{1-1/p}$ tends to zero.
Also $\E n_i=B\pi_i$ and $\operatorname{Var}n_i\le B\pi_i$,
so $\Pr(n_i<B\pi_i/2)\le4/(B\pi_i)$. A union bound over the
finitely many labels gives one choice satisfying all these bounds
simultaneously. Use \eqref{dirnorm} for $\E W_i$ to get \eqref{labels}.

Put $H=\lceil m^p\rceil$ and choose $R$ so that
\begin{equation}\label{c}
   c=\frac{B^{1-\theta}}{Z R^s}\asymp_{p,\alpha} H^{-1/p}.
\end{equation}
This is possible for all sufficiently large $B$ by dyadic rounding
if $\theta<1$. For $\theta=1$ use $R=1$. In both cases $N$ can
exceed any required threshold by increasing $B$. Therefore
each $N$ can be chosen as in Lemma~\ref{select}.
By \eqref{fold} and \eqref{labels},
\[
 N^{-s}\hp{\mathcal V_N f}
   \lesssim\sum_i N^{-s}\pi_i(Bt_i)^{1-1/p}\hp{S_{L_i} f}
   = c\sum_i L_i^{-s}\hp{S_{L_i}f} ,
\]
which proves \eqref{goal}.

For the whole stage take
\[
 f=\sum_{i=1}^m L_i^{\theta-1}
            \sum_{k=L_i/2}^{L_i-1} z^k .
\]
Disjoint dyadic supports and \eqref{blocks} give $\ap f^p\asymp m$.
The lower bound for each Dirichlet polynomial follows by integration
near one. By positivity the coefficient sum of $z^{-N}\mathcal V_N f$
is at least
\[
    \tfrac12\sum_i n_i t_i L_i^\theta
       \ge \frac{m B T^\theta}{4 Z}.
\]
The modulus stays at least half that amount on an arc about one
of length comparable to $1/(BT)$. Hence
\[
    N^{-\sigma}\hp{\mathcal V_N f}^p
        \gtrsim N^{-\sigma}(BT)^{-1}
                  (m B T^\theta/Z)^p
          =m^p c^p\gtrsim m^p/H .
\]
After summing, the quotient in \eqref{gainstage} is at least a constant
times $m^{p-1}$.

\subsection{Below two. Two consecutive increases}\label{sec:below}
Now $1<p<2$ and $s\le1/2$. We first find polynomials with disjoint
spectra whose sum has unusually large norm. We will recover this
sum on a small arc about $-1$ using the difference of two translates.

\subsubsection{Polynomials on disjoint spectra}
For every $h\ge1$ there are $m=2^h$ disjoint nonempty sets
$E_i\subset\{0,\dots,M-1\}$ with $M$ dyadic, weights $b_i>0$,
and a constant $\eta_p>1$ independent of $h$, such that
\begin{equation}\label{gain}
 W_i(z)=\sum_{v\in E_i}z^v,\quad e_i=\hp{W_i},\quad
 P_0=\sum_i b_i W_i,\qquad
 \hp{P_0}^p\ge\eta_p^h\sum_i(b_i e_i)^p .
\end{equation}
Indeed, put $A(z)=1+z$. Direct differentiation gives
\[
 \left.\frac{d}{dt}\hp{A+t z^3}^{p}\right|_{t=0}
   =\frac p2\hp A^p\frac{(p-2)(p-4)}{(p+2)(p+4)}>0 .
\]
On writing $z=e^{2ix}$ with $|x|\le\pi/2$, the integrand of
the derivative is $p(2\cos x)^{p-1}\cos(5x)$. Expand $\cos(5x)$
in powers of $\cos x$ and use
$\int\cos^{u+2}x/\int\cos^u x=(u+1)/(u+2)$ on this interval.
For small fixed $t>0$ it follows that
$\hp{A+t z^3}^{p}>\eta_p(\hp A^p+t^p)$ for some $\eta_p>1$.
To multiply this strict gain, consider
$\prod_{j=0}^{h-1}(A(z_j)+t z_j^3)$ on $\T^h$ with product
probability measure. Expansion gives $2^h$ terms. In each coordinate
a term uses either the frequencies $\{0,1\}$ or the frequency $3$.
Thus distinct terms have disjoint spectra. By Fubini, the $p$th power
of the norm of the product is $\hp{A+t z^3}^{ph}$, whereas the sum
of the $p$th powers of the norms of the separate terms is
$(\hp A^p+t^p)^h$. Their ratio exceeds $\eta_p^h$.

We now transfer this finite collection of polynomials to the circle.
For every continuous $F$ on $\T^h$,
\[
 \int_\T F(z,z^q,\dots,z^{q^{h-1}})\dd m(z)
   \longrightarrow \int_{\T^h}F\dd m^{\otimes h}
       \qquad(q\to\infty,\ q\in\mathbb N).
\]
Indeed a nonconstant character with multi-index $\ell$ acquires
frequency $\sum_{j=0}^{h-1}\ell_j q^j$. This nonzero polynomial in $q$
has only finitely many roots. The assertion follows for trigonometric
polynomials, then for continuous functions by uniform approximation.
Apply it to the $p$th powers of the moduli of the product and all its
terms. The strict inequality survives for some integer $q>3$.
Uniqueness of base-$q$ expansions with digits $0,1,3$ preserves the
disjoint spectra. Each term has a constant positive coefficient
$b_i$ on its spectrum $E_i$. Choose a dyadic $M$ larger than every
frequency. This proves \eqref{gain}. For related product arguments
see \cite{GR}.

\subsubsection{A group of pieces}
Write $y_i=b_i e_i$. Choose dyadic lengths
$L_m<\dots<L_1<T$ in that order using Lemma~\ref{select},
beginning with $L_m\ge4$. Require every successive ratio to be
at least $Q$, with $Q\ge4$ large enough depending on the polynomial
data. Put $t_i=T/L_i$ and $\mathcal L=\{L_m,\dots,L_1,T\}$.

For $f=\sum x_kz^k$ a piece of length $L$ produces a translate
of the polynomial
\begin{align}
  C_{L,\lambda} f
    &= x_0+\sum_{k=1}^{L-1}
         (\lambda x_k+(1-\lambda)x_{k-1})z^k \notag\\
    &=C_{L,1/2}f+(\lambda-1/2)R_L f,\qquad
    R_L f=S_L f-x_0-z S_{L-1}f .\label{piece}
\end{align}
Here $1/4\le\lambda\le3/4$. The two terms are bounded in $H^p$
by $C\hp{S_L f}$ by the interval projection theorem. A group of
length $MT$ consists of $M$ intervals of length $T$. For $v\in E_i$
divide interval $v$ into $t_i$ pieces of length $L_i$. Each unused
interval is a single piece of length $T$.

Repeat the group $B$ times on $[N,N+BMT)$ with $N=RBMT$ and
$R,B$ dyadic. On repetition $b$ take
$\lambda=1/2+\eps_b\lambda_i$ on pieces of type $i$ and $1/2$
elsewhere, with $\eps_b=\pm1$ and $0<\lambda_i\le1/4$. Writing
$Z_B=\sum_{b=0}^{B-1}\eps_b z^b$, we obtain
\begin{align}
 \mathcal V_N f&=z^N\left[p_B(z^{MT})U f+Z_B(z^{MT})J f\right],\label{stage}\\
 J f&=\sum_i\lambda_i W_i(z^T)p_{t_i}(z^{L_i})R_{L_i}f .\notag
\end{align}
To check the formula, a length-$T$ interval labelled $i$ has
piece starts $0,L_i,\dots,(t_i-1)L_i$ relative to its left endpoint.
Summing the translates in \eqref{piece} gives the factor
$p_{t_i}(z^{L_i})$. Summing over the interval numbers in $E_i$
gives $W_i(z^T)$. The terms independent of the sign give $U f$,
the polynomial for one group with $\lambda=1/2$ throughout.
Both $U f$ and $J f$ have degree less than $MT$.
There are at most $C_*=Mt_m$ pieces in one group.

\subsubsection{Choice of parameters}
The unsigned sum $p_B$ has norm of order $B^{1-1/p}$, whereas a
suitable signed sum can have norm of order $\sqrt B$. Since $p<2$,
we can use this difference to suppress the term containing $U f$.
The factor $\sqrt B(T/N)^s$ is the size of the signed sum after
normalizing at the scales $T$ and $N$. Define
\[
   a_*=\frac{B^{1/2-s}}{(RM)^s},\qquad
   \lambda_i=\frac{H^{-1/p}t_i^{\theta-1}}{a_* e_i}.
\]
Choose $H\ge(m+1)^p$ integral and require
\[
    \max_i\lambda_i\le1/4,\qquad
    C_* a_* B^{1/2-1/p}\le H^{-1/p}.
\]
If $s<1/2$, fix such an $H$ and a constant
$A\ge\max(1,4\max_i t_i^{\theta-1}/e_i)$.
For arbitrarily large dyadic $B$ choose a dyadic $R$ with
$A\le a_*<2^s A$ by rounding down
$B^{(1/2-s)/s}/(MA^{1/s})$. The second bound holds for large
$B$ since $p<2$. If $s=1/2$ use $R=1$, so $a_*=M^{-1/2}$.
Choose $H$ large enough for the first bound and then $B$ large
enough for the second. In every case each successive $N$ can be
taken arbitrarily large, with $H$ fixed throughout the stage.

By \eqref{fold} the first term of \eqref{stage}, multiplied in
norm by $N^{-s}$, contributes at most
$C C_*a_*B^{1/2-1/p}T^{-s}\hp{S_T f}$. For the second term,
$\hp{Z_B}\le\sqrt B$ by Parseval. Apply \eqref{fold} successively
at lengths $MT,T,L_i$ to bound its normalized norm by
\[
 C N^{-s}\sqrt B\sum_i\lambda_i e_i t_i^{1-1/p}\hp{S_{L_i}f}
   =C H^{-1/p}\sum_i L_i^{-s}\hp{S_{L_i}f}.
\]
This proves \eqref{goal} for all choices of signs.

\subsubsection{One polynomial for the whole stage}
Let $h\to\infty$ through the stages. For the polynomial
\[
 f=\sum_i f_i,\qquad
 f_i(z)=y_i L_i^{\theta-1}
             \sum_{k=L_i/2}^{3L_i/4-1}(-z)^k
\]
we have $\ap f^p\asymp\sum_i y_i^p$ and
$R_{L_i}f=(1-z)\sum_{j\ge i}f_j$. On $z=-e^{iu/T}$,
$|u|\le\pi$, the even lengths give $z^{L_i}=e^{iu/t_i}$ and
$z^T=e^{iu}$. Uniformly on the arc,
\begin{align*}
 \frac{p_{t_i}(z^{L_i})}{t_i}
     &=d(u)+O(t_i^{-1}), \qquad
       d(u)=\int_0^1e^{iuv}\dd v,\quad |d(u)|\ge 2/\pi,\\
 \frac{R_{L_i}f(z)}{L_i^\theta}
     &=\frac{y_i}{2}
        +O\left(\frac{y_i}{t_i}+\sum_{j>i}y_j(t_i/t_j)^\theta\right).
\end{align*}
The first estimate is the Riemann sum error. The second follows
from $(-z)^k=1+O(1/t_i)$ for $k<L_i$ and the coefficient sums
of the shorter polynomials. Since
$a_*H^{1/p}\lambda_i t_i^{1-\theta}=1/e_i$, we get
\[
 a_*H^{1/p}T^{-\theta}J f(-e^{iu/T})
      =\tfrac12 d(u)P_0(e^{iu})+o(1)
      \qquad(Q\to\infty).
\]
The error tends to zero uniformly for all length ratios at least
$Q$ with the finite polynomial data fixed. Thus $Q$ can be chosen
before the lengths. Integration over this arc gives
\[
    \hp{J f}\gtrsim a_*^{-1}H^{-1/p}T^s\hp{P_0}.
\]

For each interval use the Rudin--Shapiro recursion \cite{Rudin} with
$U_1^*=V_1^*=1$ and
$U_{2B}^*=U_B^*+z^B V_B^*$, $V_{2B}^*=U_B^*-z^B V_B^*$.
Their coefficients are signs and the sum of squared moduli is
$2B$ on $\T$. Thus at each point one polynomial has modulus at least
$\sqrt B$. Average the $p$th power of \eqref{stage} over
$Z_B\in\{\pm U_B^*,\pm V_B^*\}$. By convexity
$(|x+y|^p+|x-y|^p)/2\ge |y|^p$, so some choice gives
$\hp{\mathcal V_N f}^p\ge B^{p/2}\hp{J f}^p/2$.
As $\sqrt B(T/N)^s=a_*$, we conclude that
\[
    N^{-\sigma}\hp{\mathcal V_N f}^p\gtrsim H^{-1}\hp{P_0}^p.
\]
Summing the $H$ bounds and using \eqref{gain} proves
\eqref{gainstage} with quotient at least a constant times $\eta_p^h$.

\subsection{Realization and the two tests}
\begin{proof}[Proof of Theorem~\ref{sharp}]
Choose the stages from Section~\ref{sec:above} or~\ref{sec:below}
according to the exponent.
At every step Lemma~\ref{select} imposes only a lower bound on
the next eligible scale. Once that scale is chosen, choose its
lower cost threshold as in the lemma. This interleaves the two
selections without prescribing future scales. Put $\mathcal V_*=\sum_N \mathcal V_N$,
summing over the chosen intervals. For $g=P\ind_E$,
\eqref{blocks}, \eqref{goal} and the selection of the lengths $L$ give
\begin{align}
  \ap{\mathcal V_*g}^p
   &\lesssim\sum_{\rm stages}
        \left(\sum_{L\in\mathcal L}L^{-s}\hp{S_L g}\right)^p
     \le \left(\sum_{L\ {\rm selected}}
                      L^{-s}\hp{S_L g}\right)^p
     \lesssim\W_{\phi_p}(E).
     \label{directtest}
\end{align}
Here the factor $H^{-1}$ cancels upon summing over the $H$
intervals in a stage. For arbitrary $f\in\A$, \eqref{blocks} gives
$L^{-s}\hp{S_L f}\lesssim\ap f$. Since
$H^{-1/p}\#\mathcal L\le1$, \eqref{goal} implies
$N^{-s}\hp{\mathcal V_N f}\lesssim\ap f$ for each $N$.
Put $h=P\ind_F$. By \eqref{blockdual} and the selection of the
indices $N$,
\begin{equation}\label{adjointtest}
 \sum_N|\langle \mathcal V_N f,h\rangle|
 \lesssim \ap f\sum_N N^{-\sigma/p'}\norm{\Delta_N h}_{H^{p'}}
 \lesssim\ap f\,\W_{\phi_{p'}}(F)^{1/p'} .
\end{equation}
For relatively compact $F$ this also bounds the pairing of
$\mathcal V_* f$ with $\ind_F$. Indeed, each coefficient of degree
$n$ in the series is zero or a convex combination of Taylor
coefficients of $f$ of degrees at most $n$. Cauchy's estimate,
as in Section~1, gives local uniform convergence. For the individual
polynomials, pairing with $\ind_F$ agrees with pairing with $P\ind_F$.
On the other hand, the distinct intervals belong to different dyadic
blocks, so \eqref{gainstage} and \eqref{blocks} force unboundedness
of $\mathcal V_*$.

\subsubsection*{Filling the gaps}
For each unused interval $[b,b+l)$ add the ordinary copy $z^b S_l f$.
Denote the completed map by $\mathcal V$. We claim that
$\mathcal V-\mathcal V_*$ is bounded on $\A$. The first gap begins
at zero and gives a single bounded projection. In the later gaps the
starting indices $b$ grow at least geometrically, by our separation
of the intervals beginning at $N$.

Write $f_L=\Delta_L f$ and $x_L=L^{-s}\hp{f_L}$. For a fixed gap
consider first the terms with $L<b$. Their sum $g_b$ has spectrum
in $[b,3b)$, and the interval projection bound gives
\[
 b^{-s}\hp{g_b}
 = b^{-s}\hp{z^b\sum_{L<b} S_l f_L}
 \lesssim_p\sum_{L<b}(L/b)^s x_L .
\]
If $2^j\le b<2^{j+1}$, the last expression is bounded by
$\sum_{i\le j}2^{-s(j-i)}x_{2^i}$. There are boundedly many $b$
in each such range, and $[b,3b)$ meets at most three dyadic blocks,
all with scale comparable to $b$. Thus \eqref{blocks}, followed by
Young's inequality for the summable sequence $(2^{-js})_{j\ge0}$,
gives
\[
 \ap{\sum_b g_b}^p\lesssim\sum_b b^{-\sigma}\hp{g_b}^p
      \lesssim\sum_L x_L^p .
\]

If $L\ge b$, a nonzero term requires $L<l$. In particular
$b\le L<b+l$. The gaps are disjoint, so for each $L$ at most one
of them contributes. The translate $z^b S_l f_L$ has spectrum in
$[L,3L)$ and $H^p$ norm at most $C_p\hp{f_L}$. The overlapping
interval estimate in the proof of Lemma~\ref{lem:block} gives the
same bound $C\sum_L x_L^p$ for the $p$th power of the
Bergman norm. Both estimates hold uniformly for finite sums. Passing
to the limit by \eqref{blocks} proves the claim.
\subsubsection*{Realization by nonnegative weights}
We next arrange that each piece of $\mathcal V$ is approximated by
the corresponding rows of one N\"orlund matrix. Enumerate the pieces,
including the gaps, as $[u_\nu,u_{\nu+1})$, $u_0=0$. Each has length
at least two. The desired coefficients on a piece of length $l$ are
those of $C_{l,\lambda}f$ in \eqref{piece}, with $\lambda=1$ for an
ordinary copy and $1/4\le\lambda\le3/4$ otherwise. On the first piece
set $a_0=1$ and all subsequent weights there equal to zero. This
reproduces the initial Taylor polynomial exactly.

At each later start $u=u_\nu$, add mass in two consecutive places.
Choose its total size so that, from the second row on, the earlier
weights have relative mass $\delta_\nu$. Explicitly, put
\[
   \delta_\nu=2^{-\nu-2},\qquad
   M_\nu=(\delta_\nu^{-1}-1)A_{u-1},\qquad
   a_u=\lambda M_\nu,\quad a_{u+1}=(1-\lambda)M_\nu .
\]
Set $a_j=0$ for $u+2\le j<u+l$. On $u+1\le n<u+l$ the denominator
is constant, equal to $A_{u+1}=A_{u-1}/\delta_\nu$. Substitution in
\eqref{defN} gives, for $1\le k<l$,
\[
 \widehat{N_a f}(u+k)=
 (1-\delta_\nu)(\lambda x_k+(1-\lambda)x_{k-1})
       +\sum_{j<u}\frac{a_j}{A_{u+1}} x_{u+k-j} .
\]
Subtract the prescribed coefficient. The contribution of the older
weights over this whole range of rows is the polynomial
\[
 \sum_{j<u}\frac{a_j}{A_{u+1}}z^j
          \bigl(S_{u+l-j}-S_{u+1-j}\bigr) f .
\]
The scalar factors sum to $\delta_\nu$. Since interval projections
are uniformly bounded on $\A$ and multiplication by a monomial is
contractive, its norm is at most $C_p\delta_\nu\ap f$.
The error from the new weights is
\[
 -\delta_\nu z^u
 \bigl(\lambda(S_l f-x_0)+(1-\lambda)zS_{l-1}f\bigr).
\]
Its norm satisfies the same estimate. At the first row the prescribed
coefficient is $x_0$, and the second new weight has yet to enter.
Here
\[
 \widehat{N_a f}(u)-x_0=\sum_{j<u}\frac{a_j}{A_u}(x_{u-j}-x_0),
 \qquad
 \frac{A_{u-1}}{A_u}=\frac{\delta_\nu}
       {\delta_\nu+\lambda(1-\delta_\nu)}\le4\delta_\nu .
\]
Each $x_{u-j}z^u$ is a singleton projection followed by a shift,
so this row adds at most $C_p\delta_\nu\ap f$ to the norm of the
error. Since $\sum_\nu\delta_\nu<\infty$, the error operators sum in
operator norm. Their sum agrees coefficientwise with $N_a-\mathcal V$.

\subsubsection*{Passing the estimates to the matrix}
Combining the two bounded differences gives
$N_a=\mathcal V_*+\mathcal R$ with $\mathcal R$ bounded on $\A$.
Thus $N_a$ is unbounded, since otherwise $\mathcal V_*$ would be
bounded. For the direct test, \eqref{repr} with $T=N_a$,
\eqref{directtest} and Lemma~\ref{density} give \eqref{r1}, using
$\W_p(E)\le\W_{\phi_p}(E)$.

For the adjoint test take $g\in L^p(\mu)$ and $f=Pg$.
By \eqref{repr} and Fubini, the pairing of $g$ with the integral
in \eqref{r2} equals $\langle N_a f,\ind_F\rangle$. Indeed $F$
is relatively compact, so the bound following \eqref{K} applies.
The part from $\mathcal V_*$ is controlled by \eqref{adjointtest}.
For the rest,
\[
 |\langle\mathcal R f,\ind_F\rangle|
 =|\langle\mathcal R f,P\ind_F\rangle|
 \lesssim \|g\|_p\W_{\phi_{p'}}(F)^{1/p'} .
\]
Duality gives \eqref{r2}.

For weighted area cost, exhaustion and Fatou extend the direct
inequality to every measurable $E$. Integrating indicators of
level sets and using Minkowski yields
$\ap{N_aPg}\lesssim\norm g_\infty$ for bounded $g$ (split into
positive and negative real and imaginary parts).
In particular $K(\cdot,w)=N_a[(1-\bar w\,\cdot)^{-\beta}]$ belongs
to $\A$ for each $w$. Thus the adjoint integral converges
absolutely at each point even for arbitrary $F$, and exhaustion
and Fatou extend the second estimate as well.
\end{proof}

\subsection{Consequences for simpler tests}
\subsubsection*{Full boxes away from exponent two}
For any union $E$ of dyadic Carleson squares one has
$\B_q(E)\asymp\W_q(E)\asymp\mu(E)$, since $E$ is a union of
entire $Q_I$. The same comparison holds for unions of arbitrary
Carleson squares. Indeed, for each constituent square $S(I)$
choose a dyadic arc $J\subset I$ of length at least $|I|/4$.
Take a maximal dyadic arc $J^*$ containing $J$ with
$S_{J^*}\subset E$. The selected maximal arcs are disjoint.
Each original $S(I)$ lies in a fixed enlargement of its
$S_{J^*}$, since $I$ meets $J^*$ and $|I|\le4|J^*|$.
Thus $\mu(E)\lesssim\sum_{J^*}\mu(S_{J^*})\lesssim\W_q(E)$.
In this paragraph measurable sets need not be relatively compact.

Consequently, in the range of Theorem~\ref{sharp}, even testing
all unions of full Carleson squares in both orientations fails.
Theorem~\ref{geometric} succeeds with one partial disk per selected
region. For $0<t<1$ and $q>1$, $t^q$ is smaller than $t$.
This difference at small densities is essential.

\subsubsection*{Sharpness of the density powers}
For a direct test with $\W_\phi$, taking $\phi(t)=t^r$ gives
failure for every $0<r<p$ by Theorem~\ref{sharp}. If $r>p$,
a disk $E$ shrinking to zero about the origin is in the first
region and $\mathfrak m_G(E)(0)=\mu(E)$, since $K(0,w)=1$.
Point evaluation rules out the estimate for every sequence.
For full squares in \eqref{B} the equivalence with \eqref{W}
gives the same conclusion for $1<r<\infty$.

Theorem~\ref{sharp} also applies to the costs
$t^q\log(e/t)$, or any prescribed more slowly diverging factor
multiplying $t^q$ and satisfying \eqref{gauge}. In \eqref{two}
even enlarging just one of the two costs in this way can destroy
sufficiency. For example combine \eqref{r1} with the sharp estimate
for $P\ind_F$ in \eqref{basic}. For the other side use \eqref{r2}.
Outside this range boundedness is automatic by
Theorem~\ref{th:automatic}.

\subsubsection*{Enlargements for the original square condition}
The same failure applies directly to the sum over $S_I$ in
\eqref{B}, with any prescribed gauge $\psi$ as in \eqref{gauge}.
Indeed, let $0<c\le\inf_I\mu_I/\mu(S_I)$ and put
\[
  \phi(0)=0,\qquad
  \phi(t)=c^{-q}\inf_{ct\le u\le1}\psi(u)\qquad(0<t\le1).
\]
Then $\phi(t)\ge t^q$ and $\phi(t)/t^q\to\infty$ at zero.
To see the latter, split the infimum at a fixed small $\tau$
and use $\psi(u)\ge\tau^q$ for $u\ge\tau$ and
$\psi(u)\ge M u^q$ for $u<\tau$, with $M$ arbitrarily large
and $\tau$ chosen accordingly. Since the density in $S_I$ is at
least $c$ times that in $Q_I$, we get
$\W_{\phi}(E)\le c^{-q}\B_{\psi}(E)$.
Apply Theorem~\ref{sharp} with the resulting two gauges.

\subsubsection*{Reproducing kernels in both directions}
The weighted area example also passes the two usual tests on
individual kernel sections. In fact, for $(q,L)=(p,K)$ or
$(p',K^\dagger)$,
\[
 \norm{L(\cdot,w)}_{A^q_\alpha}
 \lesssim (1-|w|)^{-\beta/q'}
 \asymp \norm{(1-\bar w\,\cdot)^{-\beta}}_{A^q_\alpha}.
\]
To see this, let $d=1-|w|$ and take the disk $E$ of radius $d/4$
centered at $w$. The mean value formula in the second variable
expresses the section as the integral of $L$ against the uniform
area probability on $E$. Its density with respect to $\mu$ is
at most $C/\mu(E)$. Integrate the indicator estimate over the
level sets of this density to get the bound
$C\mu(E)^{-1/q'}\asymp d^{-\beta/q'}$. For the last comparison
integrate on $E$ for the lower bound and sum over the sets
$|1-\bar w z|<2^j d$ for the upper bound. Their measures are at
most $C(2^j d)^\beta$.

\section{Examples and boundedness intervals}\label{examples}

For a fixed matrix, each entry is nondecreasing in $\gamma$
by \eqref{ordered}. This gives an interval of boundedness.
The Ces\`aro matrix illustrates why it matters whether the interval
contains its right endpoint.

\begin{example}[Ces\`aro means]
Let $a_n=1$. Then $c_n=(n+1)^{-1}$ and $N_a1\notin D_1$. For $\gamma<1$, apply Schur's test to \eqref{ordered} with $h_n=(n+1)^{-1/2}$. The row estimate follows from
$\sum_{k\le n}(k+1)^{-(\gamma+1)/2}\lesssim_\gamma(n+1)^{(1-\gamma)/2}$. The column estimate follows from
$\sum_{n\ge k}(n+1)^{(\gamma-3)/2}\lesssim_\gamma(k+1)^{(\gamma-1)/2}$. This gives the exact range $\gamma<1$.
\end{example}

\subsection{Which intervals occur?}
\Needspace{12\baselineskip}
\begin{mainthm}\label{hi:intervals}
The possible intervals
\[
 \Ia=\{\gamma\in\R:\N\text{ is bounded on }D_\gamma\}
\]
are as follows.
\begin{enumerate}
\item If $A_\infty<\infty$, they are $\R$, $(-\infty,0]$, and
$(-\infty,\eta)$ or $(-\infty,\eta]$ for every $\eta>0$.
\item If $A_\infty=\infty$, they are $(-\infty,\eta)$ and
$(-\infty,\eta]$ for every $-1\le\eta\le1$.
\end{enumerate}
\end{mainthm}

\begin{proof}
Downward closure and Theorem~\ref{berg} give an interval containing
$(-\infty,-1)$. Finite total mass gives boundedness on $H^2$ by
convolution with an $\ell^1$ sequence followed by division by $A_n$.
Infinite total mass excludes every $\gamma>1$ by Proposition~\ref{large}.
These are all the restrictions. To see this, we construct examples
in each range. In each case we shall control the endpoint by varying
the size or the number of the nonzero weights.

\subsubsection*{Finite total mass}
For $\eta\ge0$ take $a_0=1$, $a_{2^j}=2^{-j\eta/2}(j+1)^{-2}$ for
$j\ge1$, and zero elsewhere. Since multiplication by $z^m$ on $D_\eta$
has norm $(m+1)^{\eta/2}$, convolution with $a$ is bounded on $D_\eta$.
Division by $A_n$ is contractive. For $\gamma>\eta$ the test on $1$ fails
because $c_n\asymp a_n$. For $\eta>0$, deleting the factor $(j+1)^{-2}$
still gives finite mass and the same convolution argument works for each
$0\le\gamma<\eta$. Now $G_a\notin D_\eta$. Taking $a_0=1$ and all later
entries zero gives the identity, with $\Ia=\R$.

\subsubsection*{Infinite total mass and endpoints between zero and one}
Fix $0\le\eta\le1$.
For $j\ge1$ put $M_j=2^{\lfloor j\eta\rfloor}$ and
\[
 F_j=\{2^j+\ell\,2^j/M_j:0\le\ell<M_j,\ \ell\in\mathbb Z\}.
\]
Take $t_j=(j+1)^{-1}$ for a closed endpoint and $t_j=(j+1)^{-1/2}$
for an open endpoint. Set $c_m=t_j/M_j$ on $F_j$ and zero at all other
positive indices. In \eqref{hi:rec} the total mass is infinite since
$\sum_j t_j=\infty$. Also
\begin{equation}\label{hi:one}
 \sum_{m\in F_j}(m+1)^\gamma c_m^2
 \asymp_\gamma t_j^2 2^{j(\gamma-\eta)}.
\end{equation}
This excludes $\gamma>\eta$ in both cases and $\gamma=\eta$ in the
open case.

We prove the matching upper bounds on polynomials. By positivity assume
$x_k\ge0$ and write $m=n-k$. The part $m<k$ has row sums at most one
and column sums at most $\sum_{m<k}a_m/A_k\le1$. Conjugation changes
its entries by a factor at most $2^{\max(\gamma,0)/2}$ since $n<2k$.
Schur's test handles this part. The entry at zero has norm one.

For this estimate use $I(2^i)$ from Section~\ref{sec:scale}. Put $x_i^*=x\ind_{I(2^i)}$ and
$u_i=2^{i\gamma/2}\norm{x_i^*}_2$, so $\sum_i u_i^2\asymp_\gamma\norm f_\gamma^2$.
For $m\in F_j$ and $k\in I(2^i)$ with $k\le m$ we have $i\le j$ and $2^j\le n<2^{j+2}$.
A translate of $-I(2^i)$ contains at most
$1+2^{i+1}M_j/2^j\le3\cdot 2^{i\eta}$ points of $F_j$. Thus
Cauchy--Schwarz at each degree $n$ and summation give
\[
 \norm{\ind_{F_j}*x_i^*}_2^2
     \le 3\cdot 2^{i\eta} M_j\norm{x_i^*}_2^2 .
\]
Here $*$ is ordinary discrete convolution. Using $a_m/A_n\le c_m$,
the $D_\gamma$ norm of the contribution of $F_j$ on $k\le m$ is at most
\[
 C_\gamma 2^{j\gamma/2}\frac{t_j}{M_j}
           \sum_{i=0}^j\norm{\ind_{F_j}*x_i^*}_2
 \lesssim_\gamma t_j\sum_{i=0}^j2^{-(j-i)(\eta-\gamma)/2}u_i .
\]
The intervals $[2^j,2^{j+2})$ overlap at most twice. For $\gamma<\eta$ the
last sequence is in $\ell^2$ with the required bound by geometric
summation and Young's inequality. At the closed endpoint the same bound
is the discrete Hardy inequality \cite[Theorem~326]{HLP}
$\sum_j((j+1)^{-1}\sum_{i=0}^j u_i)^2\le4\sum_i u_i^2$.
This also covers $\eta=0$.

Only the cardinalities and interval counts of $F_j$ enter this proof.
In particular the same argument works if $M_j\asymp 2^{j\eta}$ and each
interval of length $2^i$, $0\le i\le j$, contains $O(2^{i\eta})$ points,
with $F_j\subset[2^j,2^{j+1})$.

\subsubsection*{Infinite total mass and negative endpoints}
We put the increases of $A_n$ much farther apart. A single column
will see at most one group at a comparable scale, while a polynomial
of a suitable length will be copied once at each increase of that group.

Write $\eta=-\delta$, $0<\delta\le1$. Put
\[
 T_j=2^j,\qquad q_j=2^{j^2},\qquad L_j=T_jq_j,\qquad
 P_j=\begin{cases}
  \lfloor T_j^\delta\rfloor &\text{for a closed endpoint},\\
  \lfloor jT_j^\delta\rfloor &\text{for an open endpoint with }\delta<1.
 \end{cases}
\]
Start at $j_0\ge1$ large enough that $1\le P_j\le T_j$ for all
$j\ge j_0$. The intervals $[q_j,2L_j]$ are
pairwise disjoint since $q_{j+1}=2^{j+1}L_j$. Put
\[
 F_j=\{L_j+\ell q_j:0\le\ell<P_j,\ \ell\in\mathbb Z\},
 \qquad
 c_m=\tfrac12\quad(m\in F_j).
\]
Set $c_m=0$ at the remaining positive indices and use \eqref{hi:rec}.
Infinitely many increases by a factor of two give $A_\infty=\infty$.

\emph{Upper bound.}
For $0<\sigma\le1$, we claim that
\begin{equation}\label{hi:negative}
 \norm{\N}_{D_{-\sigma}\to D_{-\sigma}}^2
 \ \lesssim_\sigma\ 1+\sup_{j\ge j_0}P_j T_j^{-\sigma}.
\end{equation}
Denote the supremum by $B$. In the column sum \eqref{phi} with $\gamma=-\sigma$, fix $k$ and put $K=k+1$. All $m<K$
together contribute at most one. For each $j$ with $q_j>K$ the
contribution of $F_j$ is at most
\[
 P_j(K/L_j)^\sigma\le B(K/q_j)^\sigma .
\]
These terms sum to $O_\sigma(B)$ because the spacings increase at least
geometrically. Any remaining $F_j$ meeting $[K,\infty)$ satisfies
$q_j\le K<2L_j$, so at most one index remains. Its support is contained
in an interval of length $P_jq_j$. Partition that interval into at most
$1+P_jq_j/K$ successive groups of length at most $K$. Its contribution is
at most
\[
 (1+P_jq_j/K)(K/L_j)^\sigma
 = (K/L_j)^\sigma+
   P_jT_j^{-\sigma}(q_j/K)^{1-\sigma}\le 2^\sigma+B .
\]
This proves \eqref{hi:negative} by \eqref{jensen}. It gives boundedness for $\sigma>\delta$
up to $\sigma=1$ and also for $\sigma=\delta$ in the closed case.
The range $\sigma>1$ was handled by Theorem~\ref{berg}.

\emph{Lower bound.}
For $0<\sigma<1$, use $f_j(z)=\sum_{k=0}^{q_j-1}z^k$.
If $m\in F_j$ and $0\le k<q_j$, then $A_{m+k}=A_m$.
The $P_j q_j$ indices $m+k$ are distinct and below $2L_j$, and
each corresponding coefficient of $N_af_j$ is at least $1/2$. Consequently
\[
 \frac{\norm{\N f_j}_{-\sigma}^2}{\norm{f_j}_{-\sigma}^2}
 \gtrsim_\sigma\frac{P_jq_j L_j^{-\sigma}}{q_j^{1-\sigma}}
 =P_jT_j^{-\sigma}.
\]
This tends to infinity for $\sigma<\delta$ and also for $\sigma=\delta$
in the open case with $\delta<1$. The remaining open endpoint $-1$
is realized by $a_m=2^m$, since $c_m>1/2$ entails $G_a\notin D_{-1}$.
Downward closure completes the proof of Theorem~\ref{hi:intervals}.
\end{proof}

\subsection{How far does the test on the first column go?}
The following examples separate the condition $G_a\in D_\gamma$ from
boundedness of $\N$ throughout the Dirichlet range. Both use weights
with finite total mass. In particular $G_a$ has absolutely summable
Taylor coefficients and $A_{2n}/A_n\to1$.

\begin{proposition}\label{hi:column}
The following assertions hold.
\begin{enumerate}
\item There is one sequence with $A_\infty<\infty$ for which
$G_a\in\bigcap_{s<1}D_s$ and $\Ia=(-\infty,0]$.
\item Every sequence with $G_a\in D_1$ satisfies
$(-\infty,1)\subseteq\Ia$. There is a sequence with
$A_\infty<\infty$ and $G_a\in D_1$ for which $\Ia=(-\infty,1)$.
\end{enumerate}
\end{proposition}

\begin{proof}
For the two constructions choose integers $1\le L_j\le N_j$ with
$N_{j+1}>3N_j$. Take $a_0=1$ and give each block
$[N_j,N_j+2L_j)$ equal entries of size $b_j/(2L_j)$, where
$b_j=(j+1)^{-2}$, $j\ge1$. All other positive indices have weight
zero. Then $A_\infty=1+\sum b_j<\infty$, so
\begin{equation}\label{hi:cost}
 \norm{G_a}_s^2\asymp_s 1+\sum_j b_j^2 N_j^s/L_j .
\end{equation}
For $0<\gamma\le1$ take $h_L$ and $H_\gamma(L)$ as in
Section~\ref{sdir}. On $N_j+L_j\le n<N_j+2L_j$ every coefficient
of $h_{L_j}$ is multiplied by the same weight $b_j/(2L_j)$ before
division by $A_n$. Therefore
\begin{equation}\label{hi:lb}
 \frac{\norm{\N h_{L_j}}_\gamma^2}{\norm{h_{L_j}}_\gamma^2}
 \gtrsim_\gamma b_j^2\frac{N_j^\gamma}{L_j}\,H_\gamma(L_j).
\end{equation}

For the first assertion set $N_j=2^{j^2}$ and $L_j=2^{j^2-j}$.
The summand in \eqref{hi:cost} is $b_j^2 2^{-(1-s)j^2+j}$, summable
for every $s<1$. For each $0<\gamma<1$, \eqref{hi:lb} is bounded
below by a constant times $b_j^2 2^{j\gamma}$, which tends to infinity.
The conclusion follows from boundedness at zero and downward closure.

For the positive assertion in part 2, fix $0<\gamma<1$ and split the
matrix into $m<k$ and $m\ge k$ as in the proof of Theorem~\ref{hi:intervals}, where $m=n-k$. Only the latter needs
an estimate. Write $d_j=c\ind_{[2^j,2^{j+1})}$ for $j\ge0$.
If $m$ belongs to this block, then $k<2^{j+1}$ and $2^j\le n<2^{j+2}$.
By positivity, Young's inequality and Cauchy--Schwarz, its contribution
to the $D_\gamma$ norm is bounded by
\[
 C_\gamma 2^{j\gamma/2}\norm{d_j}_2
 \sum_{k<2^{j+1}}|x_k|
 \ \lesssim_\gamma\ 2^{j/2}\norm{d_j}_2\norm f_\gamma .
\]
The intervals overlap at most twice and $\sum_j2^j\norm{d_j}_2^2<\infty$.
This proves boundedness, and all smaller exponents follow.

Finally take $N_j=L_j=2^{j^6}$. Formula \eqref{hi:cost} gives $G_a\in D_1$,
while \eqref{hi:lb} at $\gamma=1$ is at least a constant times
$b_j^2\log N_j\to\infty$. This proves part 2.
\end{proof}

\subsection*{Multipliers for finite total mass}
Write $M_{G_a}$ for multiplication by $G_a$. If $A_\infty<\infty$,
there is a direct interpretation of the examples. For every
$\gamma\in\mathbb R$ one has
\[
  \frac{a_0}{A_\infty}\norm{M_{G_a}}_{D_\gamma\to D_\gamma}
  \le \norm{\N}_{D_\gamma\to D_\gamma}
  \le \norm{M_{G_a}}_{D_\gamma\to D_\gamma}.
\]
Indeed, at row $m+k$ and column $k$ the entries satisfy
$(a_0/A_\infty)c_m\le a_m/A_{m+k}\le c_m$.
Use coefficientwise positivity after conjugation to $\ell^2$.
Thus the two examples also give failures of the multiplier property.

If $A_\infty=\infty$, then $\sum c_n=\infty$ and $G_a(r)\to\infty$
as $r\uparrow1$. Every bounded multiplier has modulus at most its
operator norm, by applying the adjoint to evaluation functionals.
The infinite-mass examples in Theorem~\ref{hi:intervals} therefore show why
the multiplier criterion needs its hypothesis.

\subsection{A kernel-testing question}
For $\gamma<0$, Corollary~\ref{radialtests} reduces boundedness
to testing on individual reproducing kernels. For $0<\gamma\le1$
the corresponding test for general Carleson embeddings of weighted
Dirichlet spaces can fail \cite[Remark~6.3]{CFS}. The measures in
Theorem~\ref{dir} have extra structure. Their defining symbol has
nonnegative Taylor coefficients, and those same coefficients
determine every row of the matrix through \eqref{renew}.
Does this structure make individual kernels sufficient?
\begin{question}
Fix $0<\gamma\le1$ and $a_n\ge0$, $a_0>0$. Does
\[
 \sup_{0\le r<1}
 \frac{\|N_aK_{\gamma,r}\|_\gamma^2}{\|K_{\gamma,r}\|_\gamma^2}<\infty
\]
imply $\ArcTest_\gamma(\nu_{a,\gamma})<\infty$?
\end{question}
Because the entries of $N_a$ are nonnegative, the coefficients of the kernel at a complex point are dominated in absolute value by those at its modulus. Thus testing at positive radii already gives the supremum over all points of the disk.

The radial condition already implies doubling. For $0<\gamma<1$
and $r=e^{-1/J}$ the coefficients of $p_J$ are dominated by those of
$eJ^\gamma K_{\gamma,r}$. Splitting into groups of $J$ terms gives
\[
  \|K_{\gamma,r}\|_\gamma^2
  \le \sum_{j\ge0} e^{-2j}\sum_{k<J}(k+1)^{-\gamma}
  \lesssim_\gamma J^{1-\gamma}.
\]
Thus $J^{2\gamma}\|K_{\gamma,r}\|_\gamma^2
\lesssim_\gamma J^{1+\gamma}\asymp_\gamma\|p_J\|_\gamma^2$.
Positivity gives the hypothesis of Lemma~\ref{doubling}.

At $\gamma=1$, the test at zero gives
$\sum_{t\ge1}(t+1)c_t^2<\infty$. Hence $c_t\le1/2$ eventually
and, for all sufficiently large $n$,
\[
 \log\frac{A_{2n}}{A_n}\le2\sum_{n<t\le2n}c_t
 \le 2\left(\sum_{t>n}(t+1)c_t^2\right)^{1/2}
        \left(\sum_{n<t\le2n}\frac1{t+1}\right)^{1/2}
 \longrightarrow0.
\]
Thus even $A_{2n}/A_n\to1$ at this endpoint. The question is
whether the tests can also recover the sum over all subarcs in
\eqref{arctest}.

\appendix
\section{Nonincreasing normalized coefficients}\label{monotone}

We return to the levels $E_L$ and lengths $d_{N,L}$ of
Section~\ref{sec:levels}. For a nonincreasing sequence the sets
$E_L$ are intervals, but a single block $I(N)$ can meet many of them.
We show that the same nested squares and the same radial kernels still
suffice. At the critical weight put
\[
  \mathcal P(c)=\sup_{L\in\dy}
      \sum_{\substack{n\in E_L\\n\ge L}}\frac1n .
\]

\begin{theorem}\label{mono}
Fix $1<p<\infty$ and $\alpha>-1$. Suppose the normalized coefficients
$(c_n)$ are nonincreasing. Then \eqref{reduced} holds with constants
depending only on $p,\alpha$. Boundedness is equivalent to the
condition in the corresponding row.
\[
\begin{array}{cl}
\toprule
 \text{Range}&\text{Condition on } G_a\\
\midrule
 \alpha>p-2 &\text{No further condition}\\[2pt]
 \alpha=p-2 & \mathcal P(c)<\infty\\[2pt]
 -1<\alpha<p-2 &\sup_{n\ge1}n c_n<\infty,\ \text{equivalently } G_a\in\mathrm{Bloch}\\
\bottomrule
\end{array}
\]
Here $\mathrm{Bloch}$ consists of analytic $g$ with $\sup_{z\in\D}(1-|z|^2)|g'(z)|<\infty$. No monotonicity of $a_n$ is required.
More precisely, for $M=\sup_{n\ge1}n c_n$ one has
\[
  \normop^p\asymp_{p,\alpha}
  \begin{cases}
     1, &\sigma>p-1,\\
     1+\mathcal P(c), &\sigma=p-1,\\
     (1+M)^{p-1-\sigma}, &0<\sigma<p-1.
  \end{cases}
\]
\end{theorem}

Each nonempty $E_L$ is an interval in Theorem~\ref{mono}. If it has
endpoints $u_L,v_L$, the middle test is equivalent to
\begin{equation}\label{plateau}
   \sup_{L:E_L\ne\varnothing}
   \frac{v_L+1}{\max\{L,u_L\}}<\infty ,
\end{equation}
with $v_L=\infty$ for an infinite interval. This follows by comparison
with the integral of $1/t$. Thus at the critical weight one needs only
the two endpoints of each level. For instance $c_n=(n+1)^{-\rho}$
with $0<\rho<1$ gives boundedness exactly for $\alpha\ge p-2$.
Taking $c_n=1/2$ for all $n\ge1$ gives the strict inequality
$\alpha>p-2$.

\subsection{What the lengths imply}
By Proposition~\ref{lengthnecessary}, the lower norm bounds and the
necessity of the stated conditions follow once we dominate the three
expressions by $C_{p,\alpha}(1+\mathscr L_{p,\alpha}(a))$.
The case $\sigma>p-1$ is immediate.

When $\sigma=p-1$, each complete dyadic block $[N,2N)$ with
$N\ge\max\{2,L\}$ contained in $E_L$ contributes one to the sum in
\eqref{lengthtest}. Its harmonic sum is at most one. Since $E_L$ is
an interval, the part with $n\ge L$ has at most two incomplete blocks
and possibly the index $1$. Thus
$\mathcal P(c)\lesssim 1+\mathscr L_{p,\alpha}(a)$.

Suppose $0<\sigma<p-1$ and let $n\ge4$ with $c_n>0$. Choose dyadic
$N$ with $2N\le n<4N$ and the dyadic $L_0$ with $n\in E_{L_0}$.
If $L_0>N$ then $nc_n\le4$. Otherwise every index of $I(N)$ lies in
some $E_L$ with $L\le L_0$, by monotonicity. Each intersection is
an interval, so its cardinality is $d_{N,L}$. By \eqref{lengthtest},
\[
 N=\sum_{L\le L_0}d_{N,L}
   \le \mathscr L_{p,\alpha}(a)^{1/(p-1)}
       N^{\sigma/(p-1)}
       \sum_{L\le L_0}L^{1-\sigma/(p-1)} .
\]
The dyadic sum is bounded by a constant times its last term.
Since $nc_n\le4N/L_0$, this yields the desired bound for
$(1+M)^{p-1-\sigma}$.

For completeness, $M<\infty$ implies $G_a\in\mathrm{Bloch}$ by
summing a geometric series for $G_a'$. Conversely, at $r=e^{-1/n}$,
retaining just $\lceil n/2\rceil\le m\le n$ gives
$(1-r^2)G_a'(r)\gtrsim n c_n$.

\subsection{Sufficiency for all weights}
We give the block estimate in detail because a decreasing sequence may
cross many levels in one short interval. Write $f_K=\Delta_K f$. The only
nonzero interactions have $N\ge K$. For $N<8K$, one has
\begin{equation}\label{close}
 \norm{\Delta_N\N f_K}_{H^p}\lesssim_p\norm{f_K}_{H^p}.
\end{equation}
This follows from \eqref{key}. We shall also use the argument of
Theorem~\ref{fewintervals}. For each shift $m=n-k$ the multiplier
$\rho_{m,k}=a_m/A_{m+k}$ decreases in $k$, so its norm on $I(K)$
is at most $C_p\rho_{m,K-1}$. On any $K$ consecutive shifts the
sum of $\rho_{m,K-1}$ is at most one.

Suppose $N\ge8K$. Only shifts in $J_N=[N/2,2N)\cap\mathbb Z$ can
contribute. Discard $m$ with $c_m=0$.
For every $L$ split $J_N\cap E_L$ into two parts. Keep $m$ in the
first part if $K\le L$ or $m+2K\in E_L$. The other shifts constitute
the second part. The first part $I$ for each $L$ is an interval.
Write $s_{N,L}=|J_N\cap E_L|$.

Lemma~\ref{mainpiece} applies to $I$. Indeed, monotonicity gives
$c_m\le1/L$ throughout $I+[0,2K]$ and bounds the variation there
by $1/L$. When $K>L$ the definition of the first part also ensures
$c_m>1/(2L)$ on that enlarged interval. In \eqref{mainbound} we
may therefore replace $|I|$ by $s_{N,L}$.

\begin{lemma}\label{edge}
For the union $U$ of the second parts over all $L$,
$\sum_{m\in U}\rho_{m,K-1}\lesssim1$, uniformly in $K,N$.
\end{lemma}
\begin{proof}
The union is empty if $K=1$. Otherwise $h=K/2$ is integral.
Every $m\in U$ has $c_m>1/K$ because $L<K$ and $K,L$ are dyadic.
If $c_{m+h}\le1/K$, these $m$ lie within $h$ places of the single
crossing of $1/K$, and the column bound following \eqref{close} applies.

For the other shifts group $m$ according to $m+h\in E_D$ with $D<K$.
For each fixed $D$ there are two possibilities.
If $m\in E_D$ then $m$ is in the last $2K$ places of $E_D$, since
$m+2K\notin E_D$. Otherwise $m$ lies among the $h$ indices immediately
before $E_D$. We use the part of the interval where
$c_{m+i}\ge c_{m+h}$. For $K\ge4$ put $h'=K/4$. Then
\[
 \rho_{m,K-1}\le \rho_{m,h'-1}
        \prod_{i=h'}^{h}(1-c_{m+i})
       \le \rho_{m,h'-1}e^{-K/(8D)} .
\]
The two intervals above are covered by at most ten intervals of
length $h'$. Summing $10e^{-K/(8D)}$ over dyadic $D<K$ gives an
absolute bound. When $K=2$ only $D=1$ occurs and the two intervals
themselves give the bound.
\end{proof}

The contribution of $U$ is bounded by $C_p\norm{f_K}_{H^p}$ for
each $N,K$, as in \eqref{close}. After normalization this is controlled
by convolution on the dyadic indices against $(K/N)^{\sigma/p}$,
$K\le N$. Put $x_K=K^{-\sigma/p}\norm{f_K}_{H^p}$ and $p'=p/(p-1)$.
By Lemma~\ref{mainpiece} and the uniform bound for $\Delta_N$, the remaining
contribution to $N^{-\sigma/p}\norm{\Delta_N\N f}_{H^p}$ is at most a constant
times
\begin{equation}\label{sumlevels}
 \sum_{K\le N/8} (K/N)^{(\sigma-p+1)/p}
  \sum_{L\in\dy}
   \left(\frac{s_{N,L}}{N}\right)^{1/p'} \varphi(K/L)x_K,
    \qquad \varphi(t)=t e^{-t/8}.
\end{equation}
If $\sigma>p-1$, the sum of $\varphi(K/L)$ over dyadic $L$ is bounded
and $s_{N,L}\le2N$. The remaining geometric convolution is summable.

When $0<\sigma<p-1$ assume $M<\infty$. If $s_{N,L}>0$, then
$m\ge N/2$ and $c_m>1/(2L)$ at some index $m$. Hence
$L\ge N/(4(1+M))$. Since $\varphi(t)\le t$ and its dyadic sum
is bounded, the inner sum of factors multiplying $x_K$ in
\eqref{sumlevels} is at most $C\min\{1,(1+M)K/N\}$. Put
$b=(p-1-\sigma)/p\in(0,1)$. Writing $N/K=2^h$ and splitting at
$2^h=1+M$ gives
\[
  \sum_{h\ge0} 2^{hb}\min\{1,(1+M)2^{-h}\}
        \lesssim_{p,\alpha}(1+M)^b .
\]
Young's inequality and \eqref{blocks} now give the required upper
bound for $\normop$.
Let $\sigma=p-1$ and assume $\mathcal P(c)<\infty$. The terms with $L>N$ give
at most $C\sum_{K\le N/8}(K/N)x_K$. For $L\le N$ write
$y_L=\sum_K\varphi(K/L)x_K$, so $\norm y_{\ell^p}\lesssim\norm x_{\ell^p}$.
H\"older in $L$ and $\sum_L s_{N,L}\le2N$ give
\[
 \left(\sum_{L\le N}(s_{N,L}/N)^{1/p'}y_L\right)^p
     \lesssim_p\sum_{\substack{L\le N\\s_{N,L}>0}} y_L^p .
\]
For each $L$, at most $C(1+\mathcal P(c))$ dyadic $N\ge L$ satisfy
$s_{N,L}>0$. Indeed $E_L$ is an interval, so these $N$ lie between
$\max(L,u_L/2)$ and $2v_L$, and \eqref{plateau} controls their
number by a constant times one plus the positive part of the logarithm of
the endpoint ratio. Summing in $N$ gives at most
$C_p(1+\mathcal P(c))\norm x_{\ell^p}^p$. Applying \eqref{blocks} completes the
norm estimate and the proof of Theorem~\ref{mono}.

\section*{Methodology}
For the writing and preparation of this article, the authors used the large language models ChatGPT and Claude, including for proofreading and bibliographical research. The authors remain fully responsible for the content of the paper and adhere to the principles of the “Leiden Declaration on Artificial Intelligence and Mathematics.”

\section*{Declaration of generative AI and AI-assisted technologies in the manuscript preparation process}
During the preparation of this work, the author used ChatGPT (OpenAI) and Claude (Anthropic) to assist in checking mathematical arguments and improving the clarity and presentation of the manuscript. After using these tools, the author reviewed and edited the content as needed and takes full responsibility for the content of the published article.

\end{document}